\documentclass[12pt,a4paper,reqno]{amsart}

\usepackage[margin=1in]{geometry}
\usepackage[T1]{fontenc}
\usepackage{lmodern}
\usepackage{microtype}
\usepackage{amsmath,amssymb,amsthm,mathtools}
\usepackage{xcolor}
\usepackage{graphicx}
\usepackage{tikz}
\usepackage{booktabs,array}

\usetikzlibrary{
    braids,
    arrows.meta,
    calc,
    positioning,
    decorations.markings
}

\usepackage{hyperref}
\usepackage[noabbrev]{cleveref}

\hypersetup{
    colorlinks=true,
    linkcolor=blue!60!black,
    citecolor=blue!60!black,
    urlcolor=blue!60!black
}

\numberwithin{equation}{section}

\newtheorem{theorem}{Theorem}[section]
\newtheorem{lemma}[theorem]{Lemma}
\newtheorem{conjecture}[theorem]{Conjecture}
\newtheorem{proposition}[theorem]{Proposition}
\newtheorem{corollary}[theorem]{Corollary}

\theoremstyle{definition}

\theoremstyle{remark}
\newtheorem{remark}[theorem]{Remark}

\begin{document}

\title{Unknotting the $(2,1)$-Cable of the Figure-Eight Knot by $4$-Moves}

\author{Danish Ali}

\address{School of Mathematical Sciences, Dalian University of Technology, Dalian, China}



\begin{abstract}
Nakanishi's $4$-move conjecture asserts that every knot can be transformed into the unknot by a finite sequence of $4$-moves and Reidemeister moves. In 1999, Askitas proposed the $(2,1)$-cable of the figure-eight knot as a possible counterexample to this conjecture. We settle this case by exhibiting an explicit diagrammatic reduction of the cable to the unknot using nineteen $4$-moves. As a consequence, we establish that every $(2,q)$-cable of the figure-eight knot with $q$ odd is $4$-move equivalent to the unknot and obtain an explicit upper bound for its $4$-move unknotting number.
\end{abstract}

\maketitle

\section{Introduction}
The study of unknotting operations has been an important subject in knot theory. An \(n\)-move is a local transformation of a link diagram in which two strands are replaced by two strands with \(n\) consecutive half-twists, or conversely. In particular, a \(4\)-move consists of introducing or removing four consecutive half-twists between two strands. Two links \(L_1\) and \(L_2\) are said to be \(4\)-move equivalent, denoted by \(L_1\sim_4 L_2\), if one can be transformed into the other by a finite sequence of \(4\)-moves and Reidemeister moves. The problem of determining for which positive integers $n$ the $n$-move is an unknotting operation has received considerable attention. In the formulation allowing reduction to the unknot or an unlink, it is known that $1$-moves and $2$-moves are unknotting operations, whereas $3$-moves and $n$-moves for $n\geq5$ are not \cite[Theorem~1.1]{BrittenhamHermillerTodd2013}. Thus, the \(4\)-move is the only unresolved case among these elementary \(n\)-moves. In 1979, Nakanishi formulated the following conjecture concerning the $4$-move equivalence of knots.

\begin{conjecture}\label{conj:nakanishi}
Every knot $K\subset S^3$ is $4$-move equivalent to the unknot $U$, that is,
\[
K\sim_4 U.
\]
\end{conjecture}

This conjecture, commonly known as Nakanishi's $4$-move conjecture, has motivated extensive investigations into the equivalence classes of knots under $4$-moves \cite{Przytycki2002Skein,DabkowskiEtAl2011,Ali2023Gordian,Przytycki2016}. The conjecture has been verified for several important classes of knots, including \(2\)-bridge knots, \(2\)-algebraic knots, closed \(3\)-braid knots, and all knots with at most twelve crossings \cite{Przytycki2002Skein, DabkowskiEtAl2011, Przytycki2016}. Nevertheless, its validity for arbitrary knots remains an open problem.

An important development in the search for possible counterexamples arose from the study of cable knots. In particular, the \((2,1)\)-cable of the trefoil knot was considered a possible counterexample to the Nakanishi conjecture. In 1999, however, Askitas demonstrated that this knot is \(4\)-move equivalent to the unknot by providing an explicit sequence of local transformations \cite{Askitas1999Note}. In a subsequent paper, Askitas established a tangle version of his unknotting construction and obtained further consequences concerning \(2\)-cables of connected sums of right-handed and left-handed trefoil knots \cite{Askitas1999Tangles}. In particular, his results show that these cable knots are \(4\)-move equivalent to the unknot. Thus, the \((2,1)\)-cable of the trefoil does not provide a counterexample to the Nakanishi conjecture.

Following the resolution of the trefoil cable problem, Askitas proposed the \((2,1)\)-cable of the figure-eight knot as a possible counterexample to the Nakanishi conjecture. This knot, denoted by \(C_{2,1}(4_1)\), has a diagram with seventeen crossings and was regarded as one of the simplest potential counterexamples to the conjecture. Przytycki~\cite{Przytycki2002Skein,Przytycki2016} and, more recently, by Bakshi et al.~\cite{Bakshi2025} discussed the \(C_{2,1}(4_1)\) as a possible counterexample. In particular, Przytycki explicitly identified \(C_{2,1}(4_1)\) as a particularly important unresolved example. Consequently, the question of whether
\[
C_{2,1}(4_1)\sim_4 U
\]
became a natural problem in the study of \(4\)-move unknotting.

Alongside diagrammatic approaches, algebraic methods have also been developed to investigate $4$-move equivalence. Dabkowski and Sahi introduced a group-theoretic invariant $R_4(L)$, obtained as a quotient of the fundamental group of the link complement, which is preserved under ambient isotopy and $4$-moves \cite{DabkowskiSahi2007}. Since $R_4(U)\cong\mathbb{Z}$, a knot $K$ satisfying $R_4(K)\not\cong\mathbb{Z}$ would provide a counterexample to Nakanishi's conjecture. Subsequently, Brittenham et al. introduced a quotient invariant $S_4(K)$ and developed computational techniques for investigating $R_4(K)$ \cite{BrittenhamHermillerTodd2013}. Of particular relevance to the present work is their computation for the candidate proposed by Askitas, which yields
\[
S_4\bigl(C_{2,1}(4_1)\bigr)\cong\mathbb{Z}/2\mathbb{Z}
\qquad\text{and}\qquad
R_4\bigl(C_{2,1}(4_1)\bigr)\cong\mathbb{Z}.
\]
Thus, the Dabkowski--Sahi invariant fails to distinguish this cable from the unknot. The existence of a sequence of $4$-moves transforming the cable into the unknot remained to be established.

More recently, Askitas proved that every knot $K$ is $4$-move equivalent to a knot $K'$ with trivial Alexander polynomial \cite{Askitas2026}. In other words,
\[
K\sim_4 K'
\qquad\text{and}\qquad
\Delta_{K'}(t)=1.
\]
This result reduces Nakanishi's conjecture to the class of knots with trivial Alexander polynomial. The problem of establishing $4$-move equivalence to the unknot for knots in this class remains open. In the same work, Askitas identified the $C_{2,1}(4_1)$ knot as an outstanding candidate for a counterexample to the conjecture.

In the present paper, we give a diagrammatic reduction of $C_{2,1}(4_1)$ to the unknot and count the $4$-moves in the reduction. Consequently, the \(C_{2,1}(4_1)\) knot does not provide a counterexample to the Nakanishi \(4\)-move conjecture. This result resolves one of the historically significant candidate examples in the study of \(4\)-move equivalence. For a knot $K$, let $u_4(K)$ denote the minimum number of $4$-moves required to transform $K$ into the unknot, allowing arbitrary Reidemeister moves and planar isotopies. If no such sequence exists, we set $u_4(K)=\infty$. The main result of this paper is the following.

\begin{theorem}
\label{main}
The $(2,1)$-cable of the figure-eight knot can be transformed into the unknot by nineteen $4$-moves together with Reidemeister moves. In particular,
\[
C_{2,1}(4_1)\sim_4 U
\qquad\text{and}\qquad
u_4\bigl(C_{2,1}(4_1)\bigr)\leq19.
\]
\end{theorem}

To establish the main result, we first need an explicit diagrammatic representation of the \(C_{2,1}(4_1)\) knot. The choice of the initial diagram plays an important role in our construction, as it provides the starting point for the entire sequence of local transformations. In next section, we construct this diagram using the ordinary closure of a six-strand braid and justify that it represents the desired cable knot. We then present an equivalent orthogonal diagram, which allows us to illustrate the successive transformations clearly and facilitates the direct verification of our diagrammatic proof.

\section{The initial diagram and local transformations}\label{sec:initial-diagram}

We begin with the standard representation of the figure-eight knot $4_1$ as the closure of the three-strand braid
\[
    \alpha=(\sigma_1\sigma_2^{-1})^2
=\sigma_1\sigma_2^{-1}\sigma_1\sigma_2^{-1}
\]
Throughout this paper, braid words are read from top to bottom, with the left strand passing over the right strand at a positive crossing. We denote by $C_{2,q}(K)$ the $(2,q)$-cable of a knot $K$, represented by a simple closed curve on the boundary of a tubular neighbourhood of $K$ belonging to the homology class $2\lambda+q\mu$, where $\lambda$ and $\mu$ denote the preferred longitude and the positive meridian of $K$, respectively. Here $q$ is an odd integer.

Replacing each strand of $\alpha$ by two parallel strands in the projection plane gives a six-strand braid. Under this construction, each crossing of the original diagram is replaced by four crossings. More precisely, the positive generator $\sigma_1$ and the negative generator $\sigma_2^{-1}$ of $B_3$ are replaced, respectively, by the following elements of $B_6$:
\[
A=\sigma_2\sigma_1\sigma_3\sigma_2 \qquad \text{and} \qquad B=\sigma_4^{-1}\sigma_5^{-1}\sigma_3^{-1}\sigma_4^{-1}
\]
Introducing one additional positive half-twist between the first two strands, we obtain the six-strand braid
\begin{equation}
\label{eq:initial-braid}
    \beta=(AB)^2\sigma_1.
\end{equation}

\begin{proposition}
\label{prop:initial-diagram}
The ordinary closure of the braid $\beta$ defined in \eqref{eq:initial-braid} represents the $(2,1)$-cable of the figure-eight knot and admits a diagram with seventeen crossings.
\end{proposition}

\begin{proof}
Consider the standard four-crossing diagram of the figure-eight knot obtained by taking the closure of $\alpha$. Replacing each strand by two parallel strands in the projection plane yields the blackboard two-parallel of $4_1$. At each positive crossing of the original diagram, the two strands belonging to the overpassing pair pass over both strands belonging to the underpassing pair. Reading the resulting four crossings from top to bottom gives the braid $\sigma_2\sigma_1\sigma_3\sigma_2$. Similarly, each negative crossing gives the braid $\sigma_4^{-1}\sigma_5^{-1}\sigma_3^{-1}\sigma_4^{-1}$. Consequently, the blackboard two-parallel of the figure-eight knot is represented by the closure of $(AB)^2$.

Let $K_1$ and $K_2$ denote the two components of the blackboard parallel, oriented consistently with the original knot. Each crossing of the original diagram contributes exactly two crossings between $K_1$ and $K_2$, both having the sign of the original crossing. Since the standard diagram of the figure-eight knot has two positive and two negative crossings, we obtain
\[
\operatorname{lk}(K_1,K_2)
=\frac{1}{2}(2-2+2-2)=0.
\]
Consequently, the blackboard framing agrees with the preferred zero-framing of the figure-eight knot.

The additional positive half-twist $\sigma_1$ interchanges the two parallel strands and joins the two components into a single component. With respect to the preferred framing, the resulting curve winds twice in the longitudinal direction and once in the positive meridional direction. It therefore represents the homology class $2\lambda+\mu$. Hence,
\[
    \widehat{\beta}
    =\widehat{(AB)^2\sigma_1}
    \cong C_{2,1}(4_1).
\]
Finally, each of the four crossings of the original diagram
gives rise to four crossings, and the additional half-twist
contributes one further crossing. The resulting diagram
therefore has
\[
    4\cdot 4+1=17
\]
crossings, as required.
\end{proof}

\begin{figure}
\begin{center}
\begin{minipage}{.4\linewidth}\centering
\begin{tikzpicture}[x=6mm,y=4.4mm,line width=.8pt,font=\scriptsize]

\tikzset{
  braid/every strand/.style={line width=1.5pt},
  braid/strand 1/.style={blue!75!black},
  braid/strand 2/.style={blue!75!black},
  braid/strand 3/.style={red!75!black},
  braid/strand 4/.style={red!75!black},
  braid/strand 5/.style={green!50!black},
  braid/strand 6/.style={green!50!black}
}
\pic[
    braid/.cd,
    number of strands=6,
    width=7mm,
    crossing height=4mm,
    gap=0.2
  ] (cable) {braid={
    s_2 s_1 s_3 s_2 s_4^{-1} s_5^{-1} s_3^{-1} s_4^{-1}
    s_2 s_1 s_3 s_2 s_4^{-1} s_5^{-1} s_3^{-1} s_4^{-1}
    s_1
  }};

  \foreach \i in {1,...,6} {
    \pgfmathsetlengthmacro{\offset}{(7-\i)*3mm}
    \coordinate (upper-\i) at ([yshift=\offset]cable-\i-s);
    \coordinate (lower-\i) at ([yshift=-\offset]cable-rev-\i-e);

    \draw[gray!65!black, line width=1pt, rounded corners=5pt]
      (cable-rev-\i-e) -- (lower-\i)
      -- ([xshift=\offset]cable-6-s |- lower-\i)
      -- ([xshift=\offset]cable-6-s |- upper-\i)
      -- (upper-\i) -- (cable-\i-s);
  }

  \foreach \i in {1,...,6} {
    \node[anchor=south east, inner sep=2pt, font=\scriptsize]
      at (cable-\i-s) {\i};
  }

  \foreach \j [evaluate=\j as \previous using int(\j-1)] in {1,...,17} {
    \coordinate (row-\j)
      at ($(cable-1-\previous)!0.5!(cable-1-\j)$);
    \node[left=1pt, font=\scriptsize]
      at (cable-1-s |- row-\j) {\j};
  }
\end{tikzpicture}
\end{minipage}\hfill
\begin{minipage}{.55\linewidth}\centering
\definecolor{DzeroInk}{HTML}{132E46}
\definecolor{DzeroMark}{HTML}{00796F}
\begin{tikzpicture}[x=1.1mm,y=1.2mm,
  line width=1.45pt,draw=DzeroInk,line cap=round,line join=round]
\begin{scope}[rounded corners=2.4mm]
\draw (32.1,43) -- (48,43) -- (48,69) -- (69,69) -- (69,22) -- (36,22) -- (36,15.1);
\draw (36,12.9) -- (36,4) -- (16,4) -- (16,6.9);
\draw (16,9.1) -- (16,14) -- (21,14) -- (21,52) -- (29.9,52);
\draw (32.1,52) -- (46.9,52);
\draw (49.1,52) -- (53,52) -- (53,38) -- (22.1,38);
\draw (19.9,38) -- (16,38) -- (16,62.9);
\draw (16,65.1) -- (16,77) -- (77,77) -- (77,14) -- (31,14) -- (31,24.9);
\draw (31,27.1) -- (31,36.9);
\draw (31,39.1) -- (31,73) -- (73,73) -- (73,18) -- (41,18) -- (41,15.1);
\draw (41,12.9) -- (41,0) -- (5,0) -- (5,6.9);
\draw (5,9.1) -- (5,64) -- (29.9,64);
\draw (32.1,64) -- (46.9,64);
\draw (49.1,64) -- (65,64) -- (65,26) -- (22.1,26);
\draw (19.9,26) -- (6.1,26);
\draw (3.9,26) -- (0,26) -- (0,8) -- (26,8) -- (26,24.9);
\draw (26,27.1) -- (26,36.9);
\draw (26,39.1) -- (26,43) -- (29.9,43);
\end{scope}
\foreach \k/\X/\Y in {
  1/31/52,
  2/48/52,
  3/31/64,
  4/48/64,
  5/41/13.5,
  6/5/8,
  7/36/13.5,
  8/16/8,
  9/31/26,
  10/31/38,
  11/25/26,
  12/25/38,
  13/20/26,
  14/5/26,
  15/20/38,
  16/16/64,
  17/31/43}{
  \node[anchor=south west,inner sep=0pt,
        xshift=1.5mm,yshift=1.1mm,
        font=\sffamily\small,text=DzeroInk] at (\X,\Y) {\k};
}
\fill[DzeroMark] (38,43) circle[radius=1.03mm];
\node[above=1.2mm,text=DzeroMark,inner sep=1pt] at (38,43) {$b$};
\fill[DzeroMark] (45,43) -- (41.8,44.1) -- (41.8,41.9) -- cycle;
\end{tikzpicture}
\end{minipage}
\end{center}
\caption{The closure of $\beta$ (left) and the corresponding diagram of $C_{2,1}(4_1)$ (right)}
\label{BAC}
\end{figure}
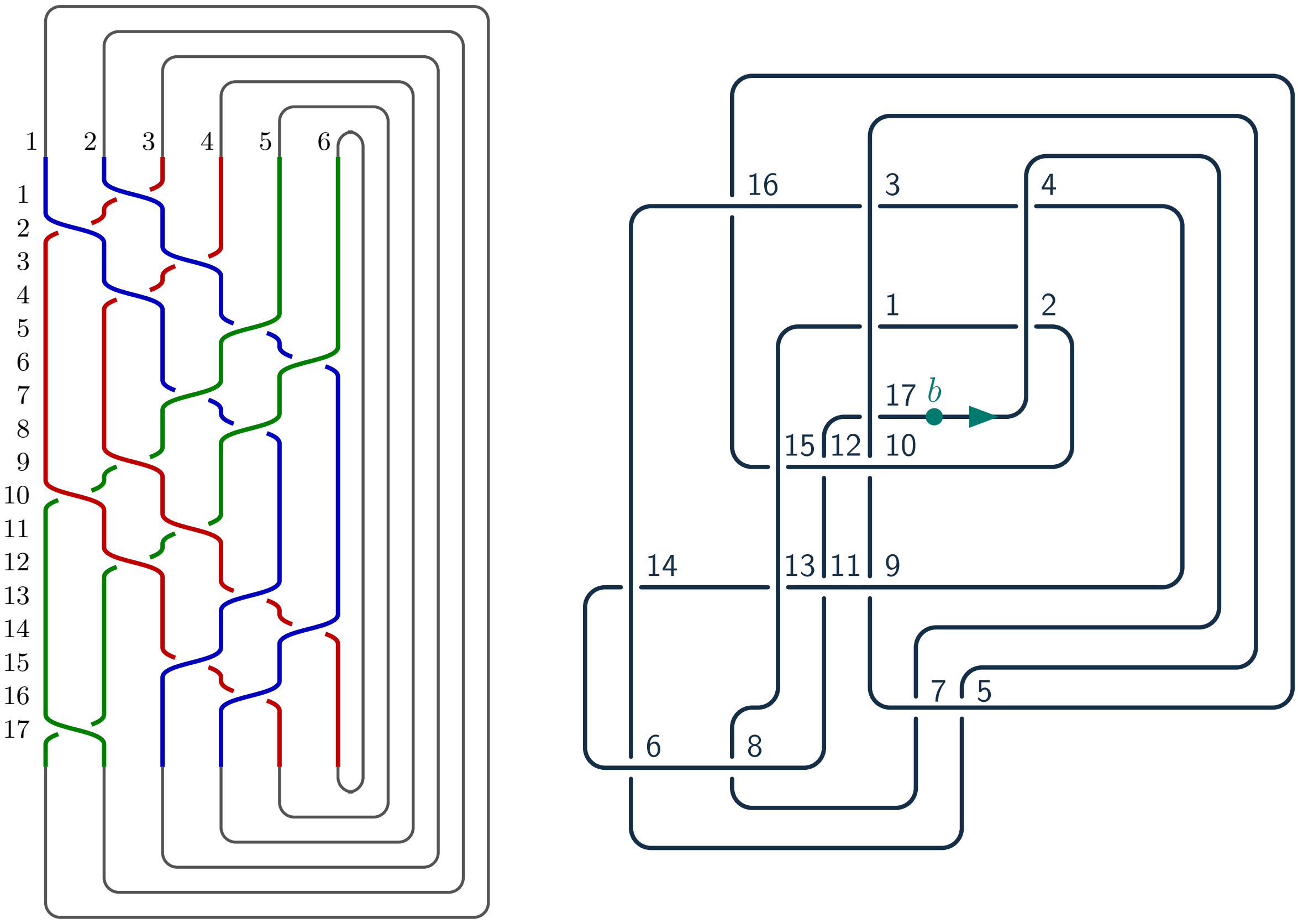

The ordinary closure of $\beta$ is illustrated on the left of \Cref{BAC}, where each lower endpoint is connected to the corresponding upper endpoint without introducing any additional crossings. For the subsequent diagrammatic construction, we redraw $\widehat{\beta}$ in the orthogonal form shown on the right of \Cref{BAC}. The numbering of the crossings is inherited from the braid diagram. In the orthogonal diagram, choose a base point $b$ on the arc extending from the underpass at crossing $17$ to the overpass at crossing $2$. Starting at $b$ and proceeding in the direction indicated by the arrow, we first pass over crossings $2$ and $4$, under crossings $7$ and $8$, and then over crossings $13$ and $15$. This agrees precisely with the traversal of the strand beginning at the first upper position of $\beta$. Continuing in the same manner, we encounter the remaining crossings in the same order and with the same overpassing and underpassing information as in the closed braid.

Thus, the two diagrams in \Cref{BAC} represent the same oriented knot diagram up to an orientation-preserving redrawing on the projection sphere. In particular, the orthogonal representation introduces no additional crossings and requires no crossing changes or $4$-moves. We therefore take this as a initial diagram of $C_{2,1}(4_1)$ for the diagrammatic proof of our main result.

Having established the initial diagram of $C_{2,1}(4_1)$, we now describe the local transformations used in our construction. The study of unknotting operations through local diagrammatic transformations has received considerable attention \cite{Ali2023Hmove,Ali2025Diagonal}. In our construction, the $4$-move occurs in several distinct forms, each obtained by combining a single $4$-move with Reidemeister moves of type~II. For convenience, we introduce a uniform notation for these transformations.

\begin{figure}[htbp]
\centering
\begingroup

\newcommand{\strandcolors}[2]{%
  \colorlet{strandA}{#1}%
  \colorlet{strandB}{#2}%
}

\newcommand{\twistpic}[2]{%
  \vcenter{\hbox{%
    \begin{tikzpicture}[line width=1.5pt]
      \tikzset{
        braid/every strand/.style={line width=1.5pt},
        braid/strand 1/.style={draw=strandA},
        braid/strand 2/.style={draw=strandB}
      }
      \pic[
        braid/.cd,
        number of strands=2,
        width=7mm,
        crossing height=8mm,
        gap=0.2,
        border height=1mm
      ] (#1) {braid={#2}};
    \end{tikzpicture}%
  }}%
}

\strandcolors{blue!75!black}{red!75!black}%
$\twistpic{FoneIn}{s_1}
\;\mathrel{\underset{\mathrm{F}_3}
{\overset{\mathrm{F}_1}{\rightleftarrows}}}\;
\twistpic{FoneOut}{s_1^{-1} s_1^{-1} s_1^{-1}}$
\hspace{1cm}
\strandcolors{teal!80!black}{orange!85!black}%
$\twistpic{FtwoIn}{s_1 s_1}
\;\overset{\mathrm{F}_2}{\longleftrightarrow}\;
\twistpic{FtwoOut}{s_1^{-1} s_1^{-1}}$
\hspace{1cm}
\strandcolors{violet}{green!50!black}%
$\twistpic{FfourIn}{s_1 s_1 s_1 s_1}
\;\overset{\mathrm{F}_4}{\longleftrightarrow}\;
\vcenter{\hbox{%
  \begin{tikzpicture}[line width=1.5pt]
    \draw[strandA] (0,0) -- (0,-34mm);
    \draw[strandB] (7mm,0) -- (7mm,-34mm);
  \end{tikzpicture}%
}}$

\endgroup
\caption{Diagrammatic variants of the $4$-move}
\label{fig:four-move-variants}
\end{figure}
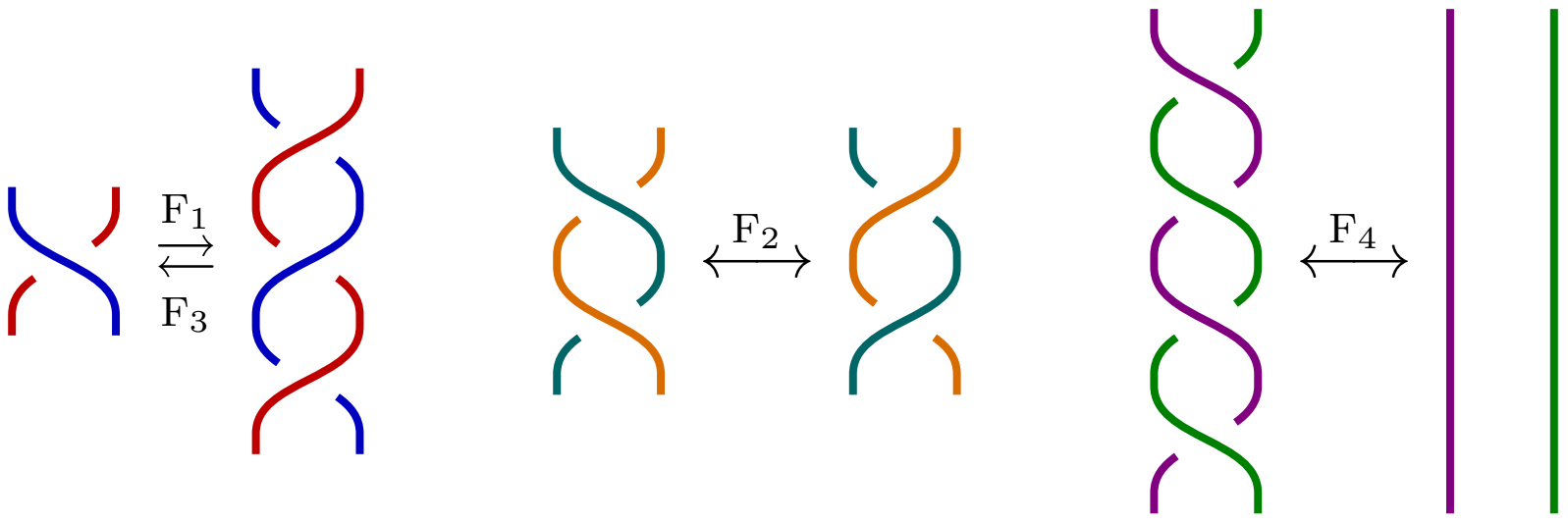

Let $T_m$ denote the two-strand tangle represented by the braid $\sigma_1^m$, where $m\in\mathbb{Z}$ and $T_0$ is the trivial two-strand tangle. For $h\in\{-1,1\}$, we introduce the following local transformations:
\[
\begin{aligned}
    \mathrm{F}_1&\colon T_h\longrightarrow T_{-3h},\\
    \mathrm{F}_2&\colon T_{2h}\longleftrightarrow T_{-2h},\\
    \mathrm{F}_3&\colon T_{3h}\longrightarrow T_{-h},\\
    \mathrm{F}_4&\colon T_{4h}\longleftrightarrow T_0.
\end{aligned}
\]
Observe that $\mathrm{F}_1$ and $\mathrm{F}_3$ are mutually inverse upon reversing the handedness. Thus, all four transformations are represented by the three pairs of tangles illustrated in \Cref{fig:four-move-variants}, together with their mirror images. The product $T_mT_n$ denotes the vertical concatenation of the two tangles, obtained by placing $T_m$ above $T_n$. All local replacements are performed relative to the four boundary points of the supporting disk.

\begin{lemma}
\label{lem:four-move-variants}
Each transformation $\mathrm{F}_r$, $1\leq r\leq4$, can be realized by a single $4$-move together with Reidemeister moves.
\end{lemma}

\begin{proof}
For $1\leq r\leq3$, introduce four half-twists of the opposite handedness adjacent to $T_{rh}$ and cancel $r$ pairs of crossings by Reidemeister moves of type~II. This gives
\[
T_{rh}
\xrightarrow{\quad 4\text{-move}\quad}
T_{rh}T_{-4h}
\xrightarrow{\quad r\,\mathrm{R}_{\mathrm{II}}\quad}
T_{(r-4)h}.
\]
The transformation $\mathrm{F}_4$ is precisely the standard $4$-move. The argument applies to either relative orientation of the two strands.
\end{proof}

\begin{figure}[htbp]
\centering
\begingroup

\definecolor{passInk}{HTML}{132E46}
\definecolor{passRed}{HTML}{C34221}
\definecolor{passPoint}{HTML}{00796F}

\newcommand{\fixedknot}{%

\draw (30.1,62) -- (42.9,62);

\draw (45.1,62) -- (61,62) -- (61,25)
-- (22.1,25);

\draw (19.9,25) -- (6.1,25);

\draw (3.9,25) -- (0,25) -- (0,8)
-- (25,8) -- (25,23.9);

\draw (25,26.1) -- (25,35.9);

\draw (25,38.1) -- (25,41) -- (27.9,41);

\draw (30.1,41) -- (44,41) -- (44,66);

\draw (16,13) -- (21,13) -- (21,50)
-- (27.9,50);

\draw (30.1,50) -- (42.9,50);

\draw (45.1,50) -- (49,50) -- (49,37)
-- (22.1,37);

\draw (19.9,37) -- (16,37) -- (16,60.9);

\draw (16,63.1) -- (16,74) -- (73,74)
-- (73,13) -- (29,13) -- (29,23.9);

\draw (29,26.1) -- (29,35.9);

\draw (29,38.1) -- (29,70) -- (69,70)
-- (69,17) -- (37,17) -- (37,14.1);

\draw (37,11.9) -- (37,0) -- (5,0)
-- (5,6.9);

\draw (5,9.1) -- (5,62) -- (27.9,62);

}

\newcommand{\passpoints}{%

\fill[passPoint] (44,66) circle[radius=1.1];

\node[
    text=passPoint,
    left=1.5pt,
    inner sep=0pt,
    font=\small
] at (44,66) {$A$};

\fill[passPoint] (16,13) circle[radius=1.1];

\node[
    text=passPoint,
    above=2pt,
    inner sep=0pt,
    font=\small
] at (16,13) {$B$};

}

\resizebox{.95\linewidth}{!}{%
\begin{tikzpicture}[
    x=.75mm,
    y=.75mm,
    draw=passInk,
    line width=1.15pt,
    line cap=round,
    line join=round
]


\begin{scope}[rounded corners=1.3mm]

\fixedknot

\draw[passRed,line width=1.5pt]
(44,66) -- (65,66) -- (65,21)
-- (33,21) -- (33,14.1);

\draw[passRed,line width=1.5pt]
(33,11.9) -- (33,4) -- (16,4)
-- (16,6.9);

\draw[passRed,line width=1.5pt]
(16,9.1) -- (16,13);

\passpoints

\node[
    text=passRed,
    left=1pt,
    font=\large
] at (66.5,45) {$\gamma$};

\end{scope}

\node[font=\large] at (36.5,-7) {$D_0$};


\node[font=\Large] at (89,39.5)
{$\overset{\mathrm{P}}{\longleftrightarrow}$};


\begin{scope}[shift={(105,0)}]

\begin{scope}[rounded corners=1.3mm]

\fixedknot

\draw[passRed,line width=1.5pt]
(44,66) -- (44,68.9);

\draw[passRed,line width=1.5pt]
(44,71.1) -- (44,72.9);

\draw[passRed,line width=1.5pt]
(44,75.1) -- (44,79) -- (11,79)
-- (11,63.1);

\draw[passRed,line width=1.5pt]
(11,60.9) -- (11,26.1);

\draw[passRed,line width=1.5pt]
(11,23.9) -- (11,13) -- (16,13);

\passpoints

\node[
    text=passRed,
    above=1pt,
    font=\large
] at (28,79) {$\gamma'$};

\end{scope}

\node[font=\large] at (36.5,-7) {$D_1$};

\end{scope}

\end{tikzpicture}%
}

\endgroup

\caption{A pass isotopy $\mathrm{P}$ transforming $D_0$ into $D_1$. The underpassing arc $\gamma$ is replaced by the underpassing arc $\gamma'$ while keeping the endpoints $A$ and $B$ fixed.}
\label{fig:pass-isotopy}
\end{figure}
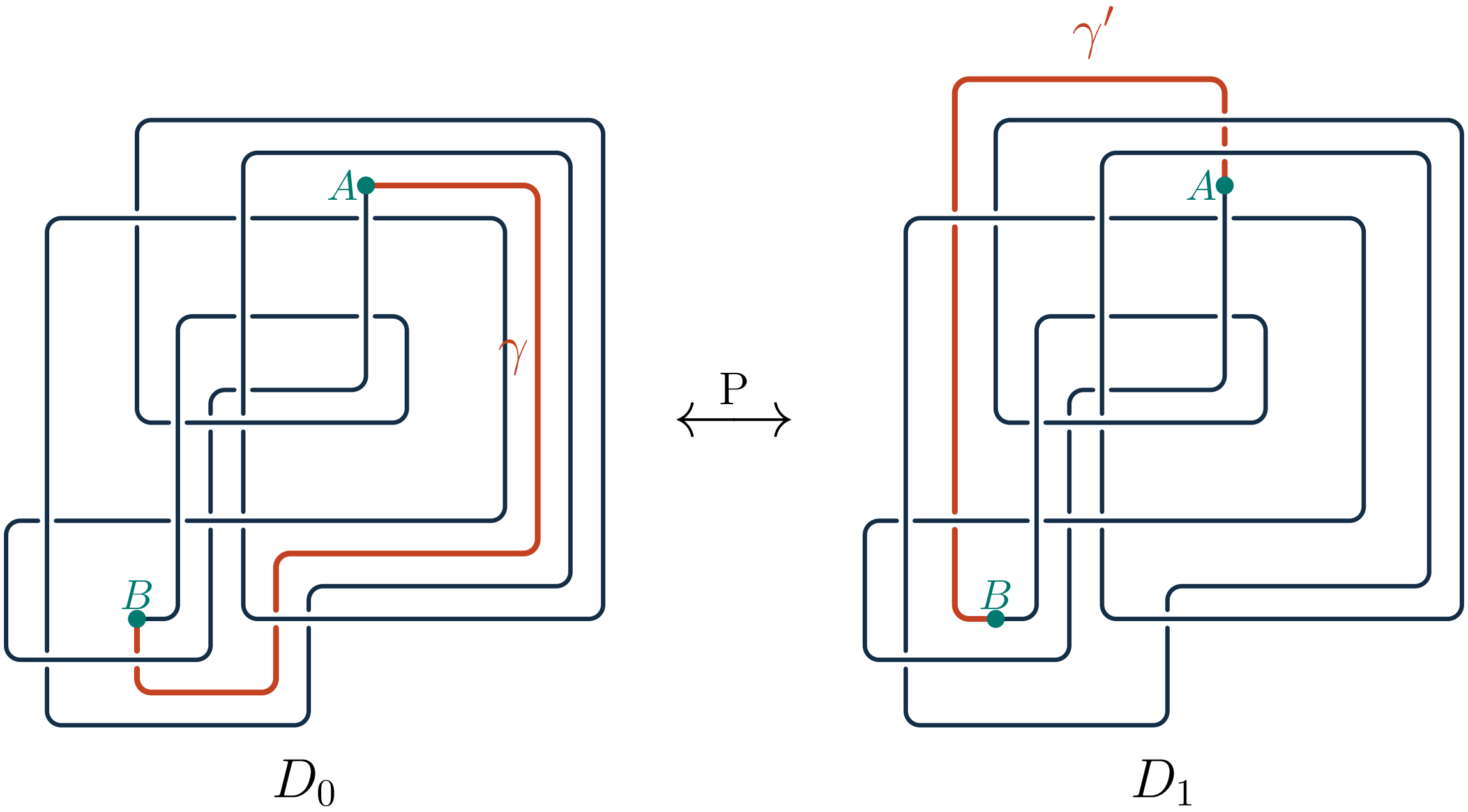

We shall also use a pass isotopy, denoted by $\mathrm{P}$. Let $\gamma$ be a simple subarc of a knot diagram with distinct regular endpoints $A$ and $B$. If $\gamma$ passes entirely over (respectively, under) the remaining diagram, then it may be replaced by another simple arc $\gamma'$ with the same endpoints, provided that $\gamma'$ also passes entirely over (respectively, under) the remaining diagram. An example of such a transformation is illustrated in \Cref{fig:pass-isotopy}.

In \Cref{fig:pass-isotopy}, the arc $\gamma$ passes under two strands, whereas its replacement $\gamma'$ passes under four strands. Although the number of crossings increases from seventeen to nineteen, the ambient isotopy class of the knot remains unchanged. Indeed, the interior of $\gamma$ can be lowered below the remaining diagram, deformed into $\gamma'$ while keeping its endpoints fixed, and subsequently raised to the desired position. The analogous argument applies to an overpassing arc. A Reidemeister move of type~III is a particular case of a pass isotopy in which an overpassing or underpassing arc slides across a single crossing.

\section{Proof of the Main Theorem}
\label{sec:main-proof}

\begin{proof}[Proof of \Cref{main}]
Let $D_0$ be the seventeen-crossing diagram of $C_{2,1}(4_1)$ constructed in \Cref{sec:initial-diagram}. Using the local transformations we obtain the following sequence of diagrams
\[
D_0\longrightarrow D_1\longrightarrow\cdots\longrightarrow D_{50}\longrightarrow D_{51}.
\]
The diagrams are arranged from left to right and from top to bottom. For each $1\leq i\leq51$, the symbol accompanying $D_i$ specifies the transformation applied to $D_{i-1}$. The affected portion of the resulting diagram is highlighted in red. Planar isotopies are implicitly allowed throughout the sequence.

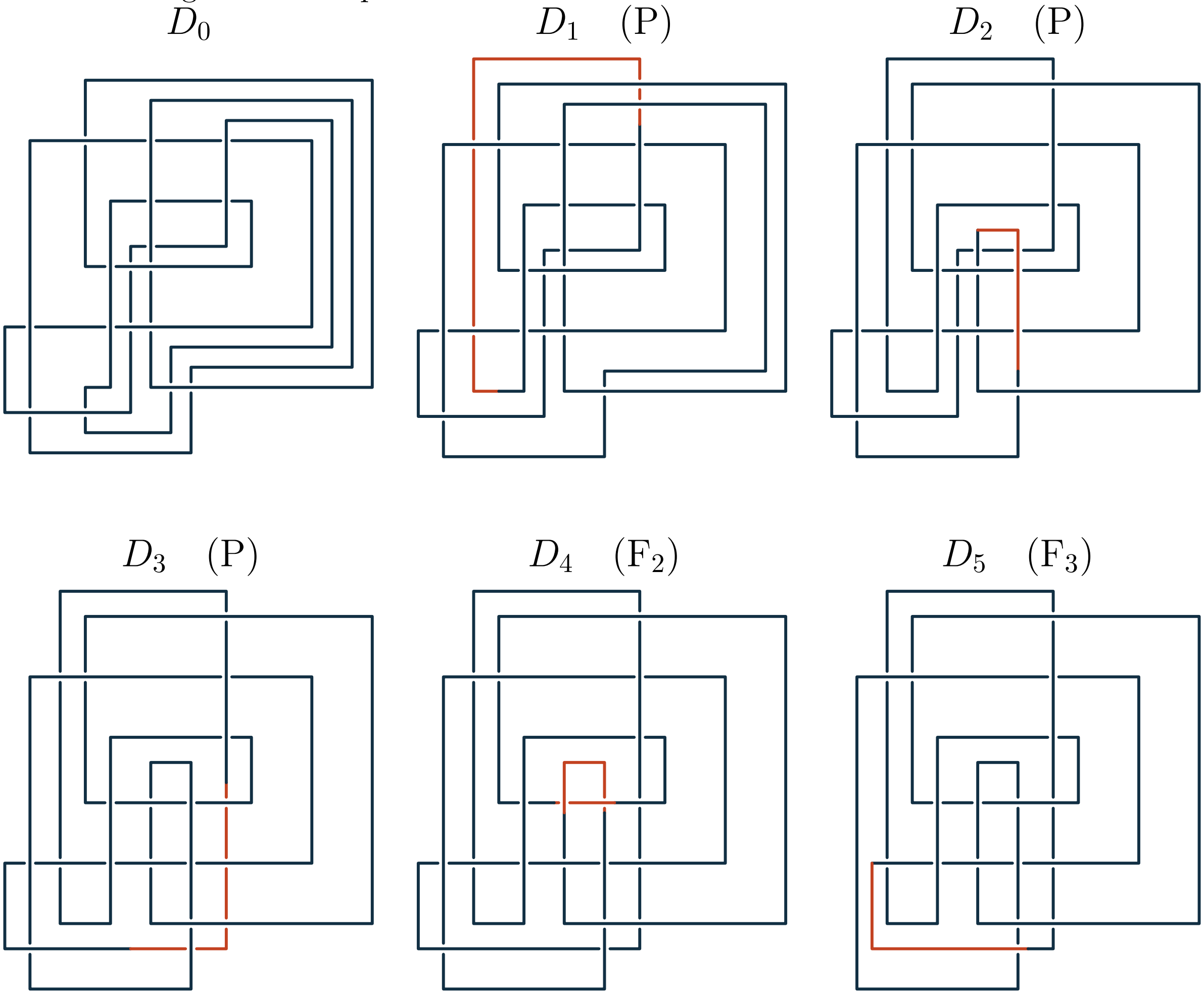
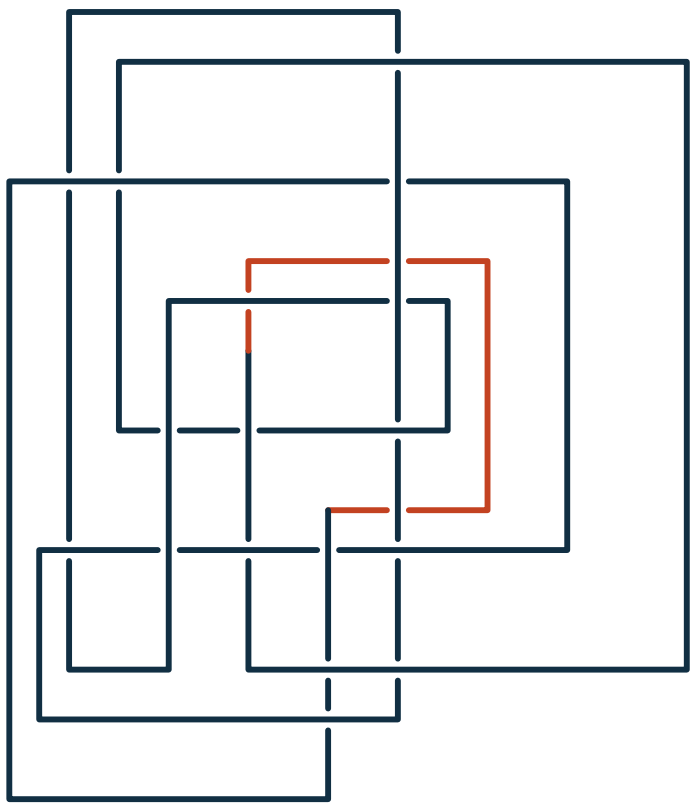
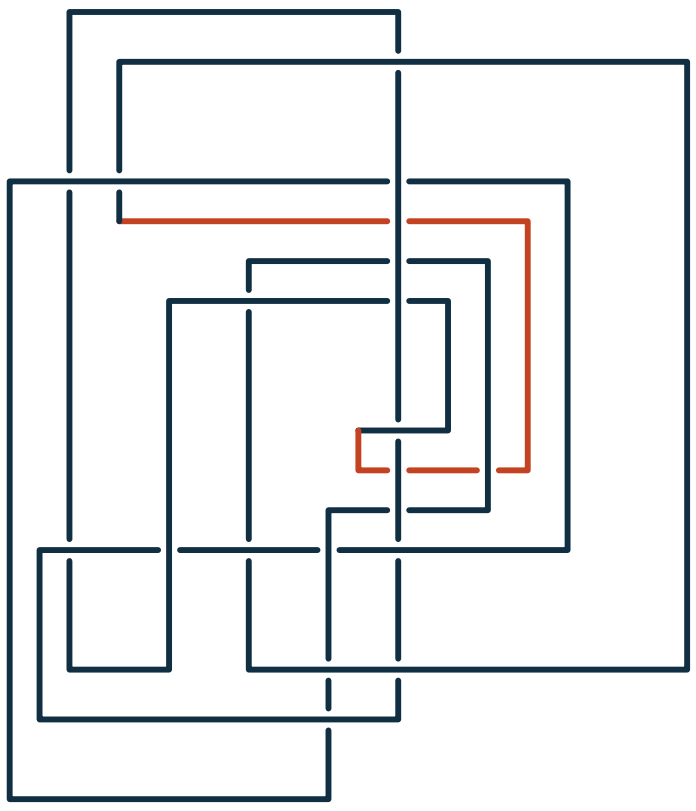
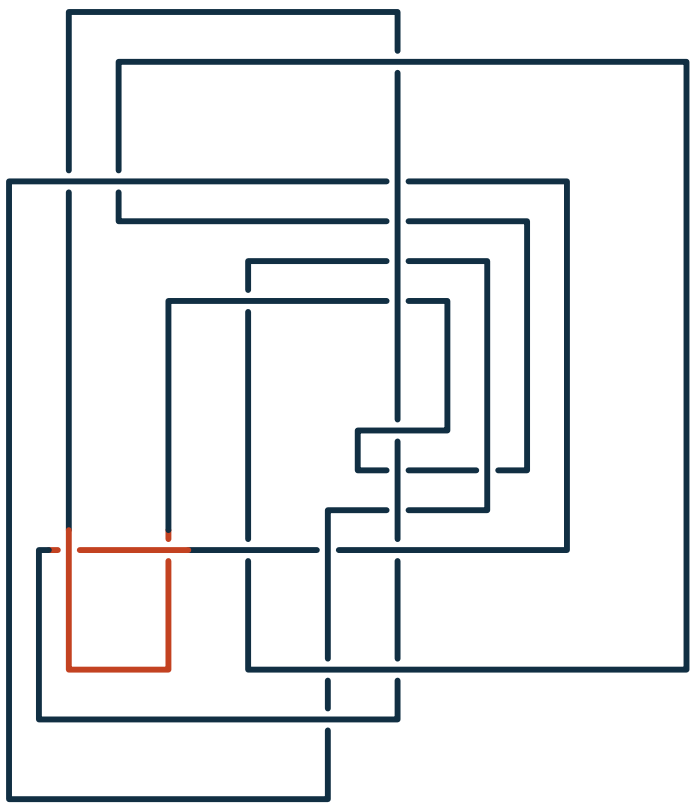
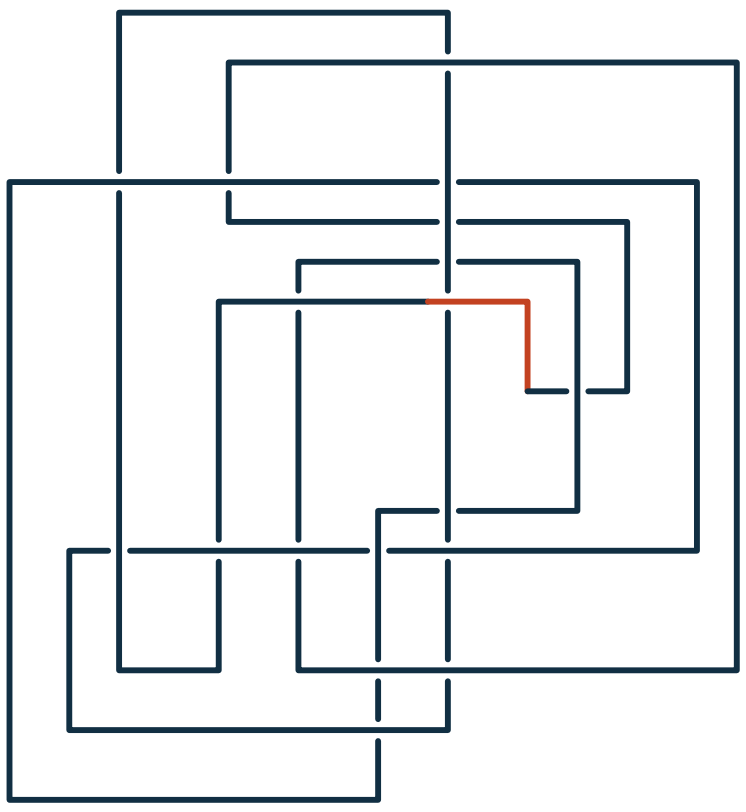
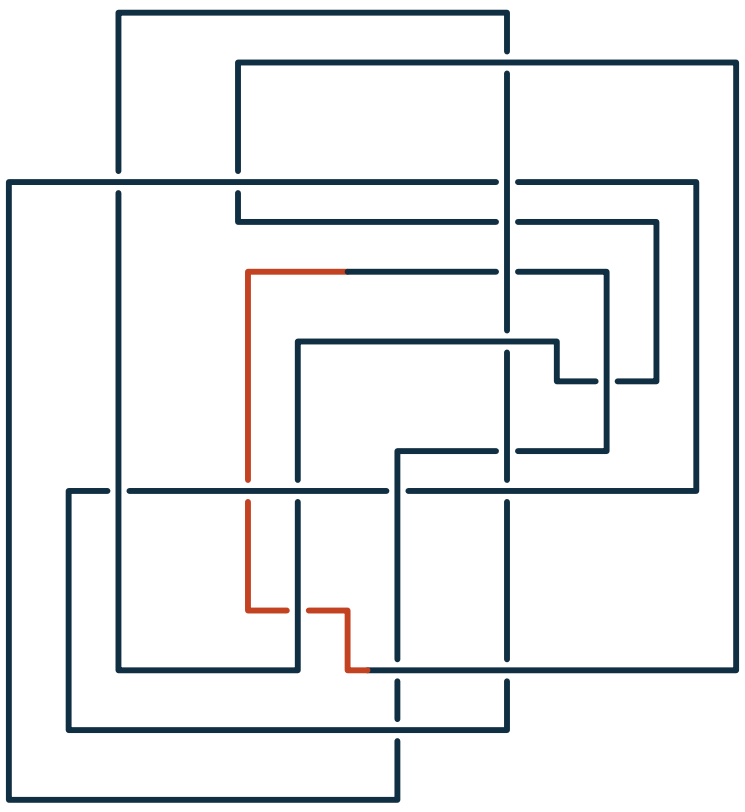
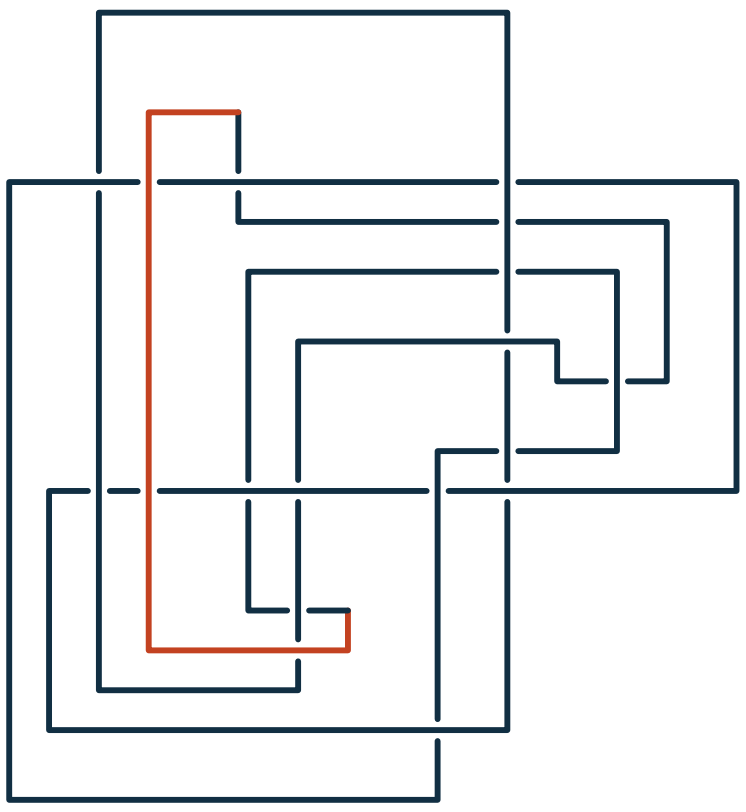
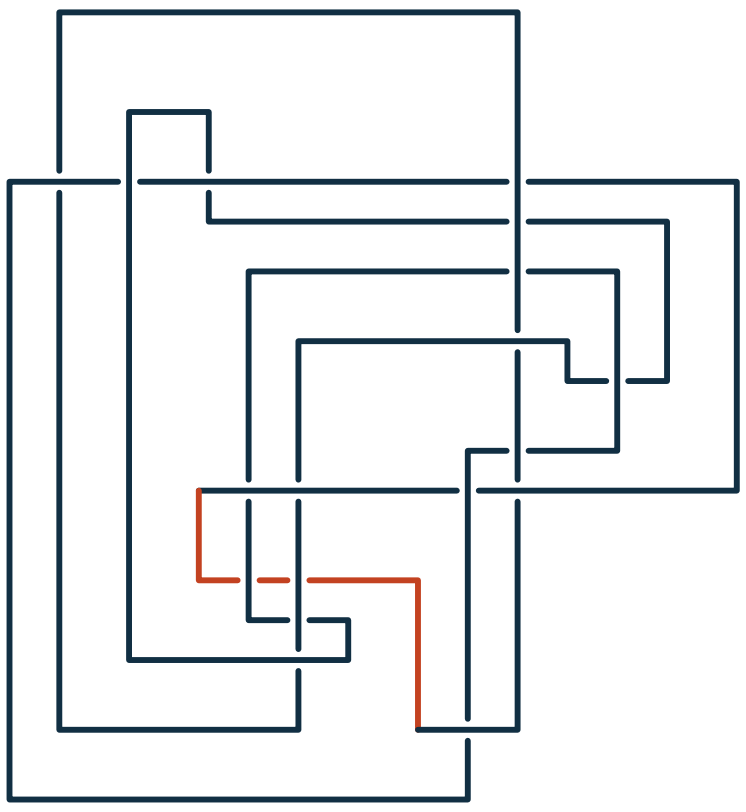
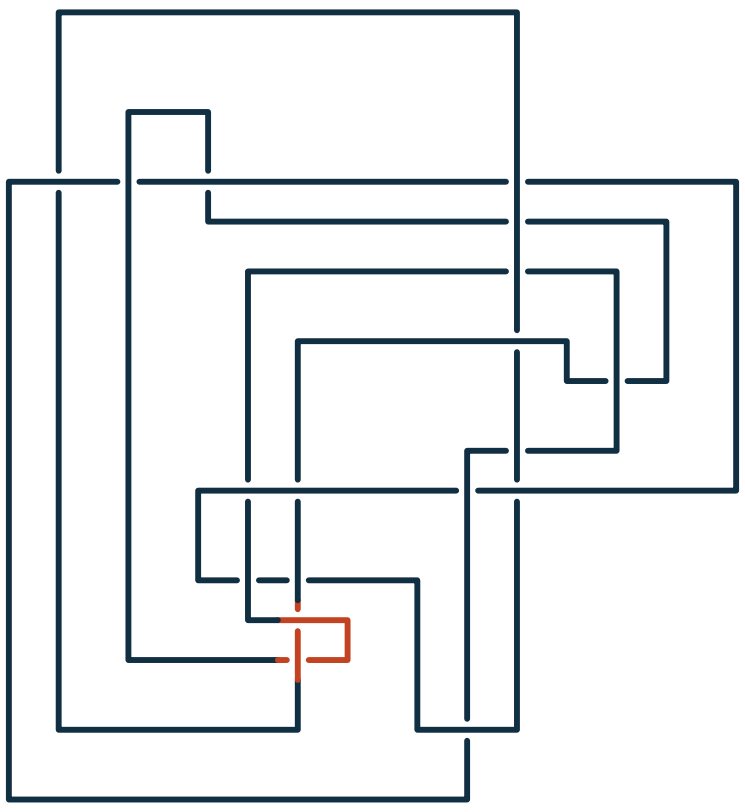
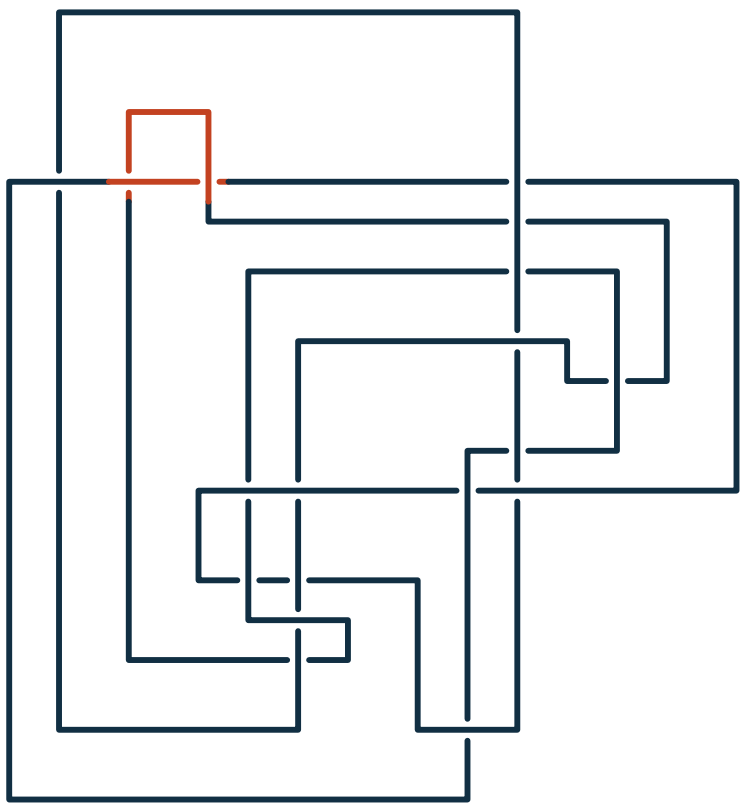
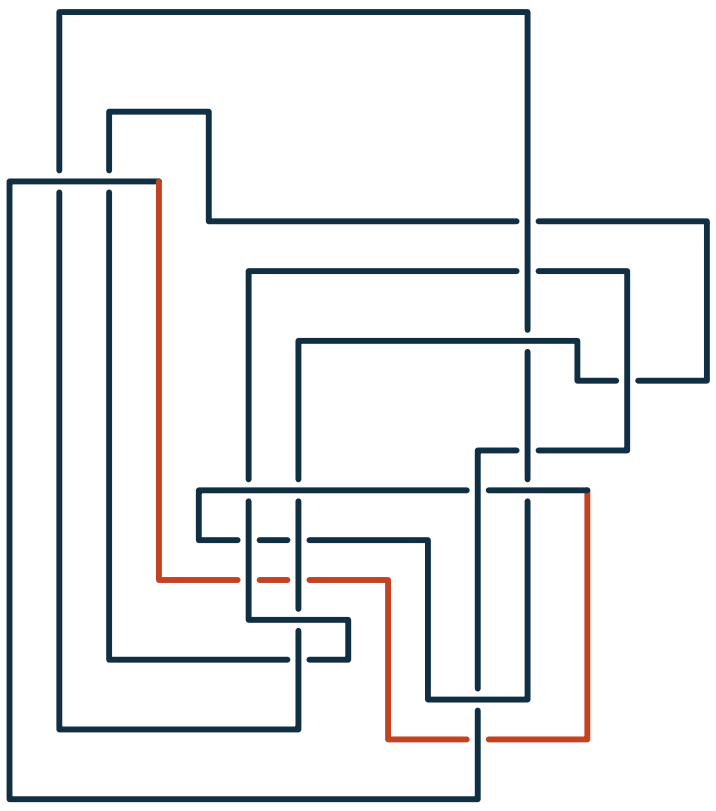
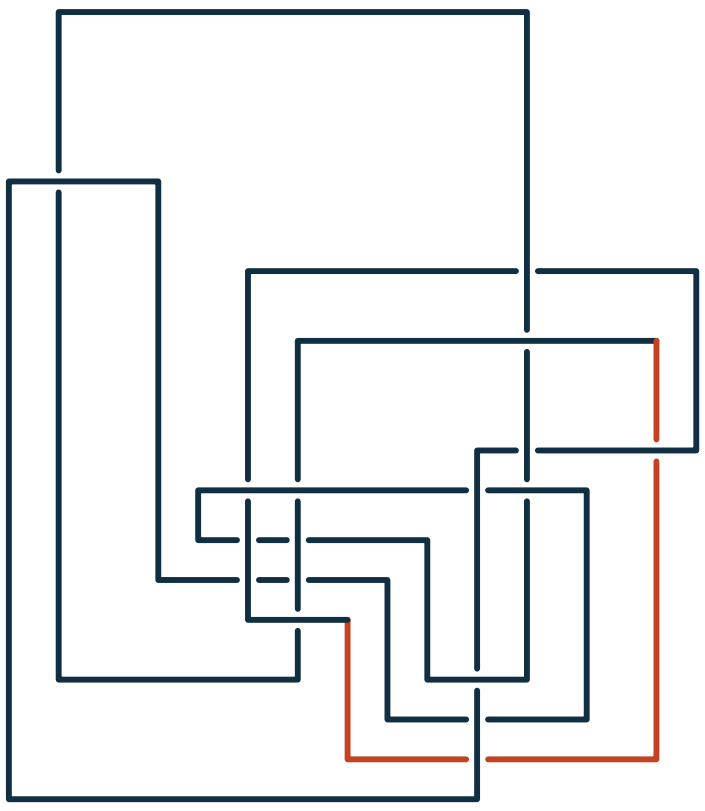
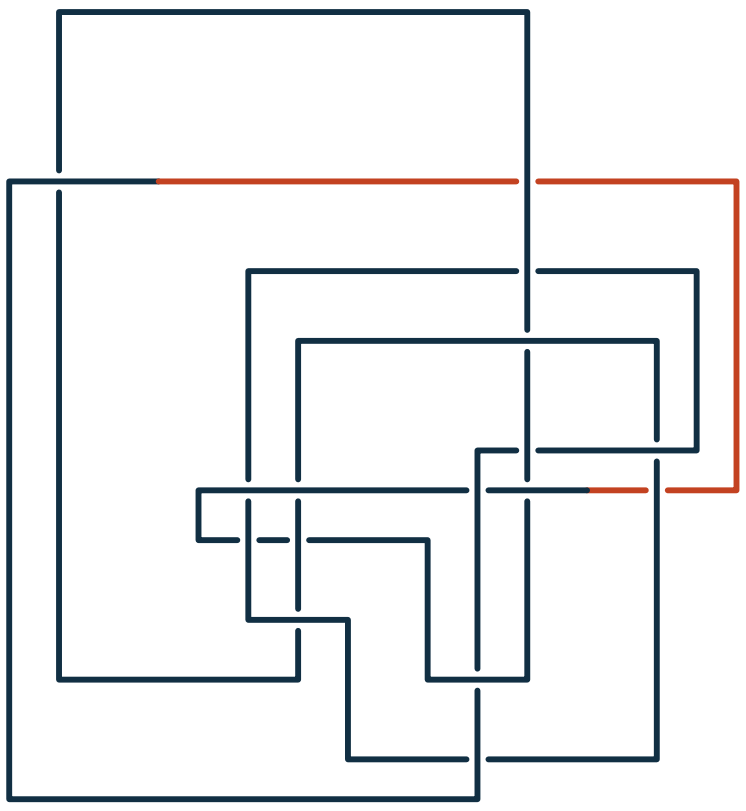
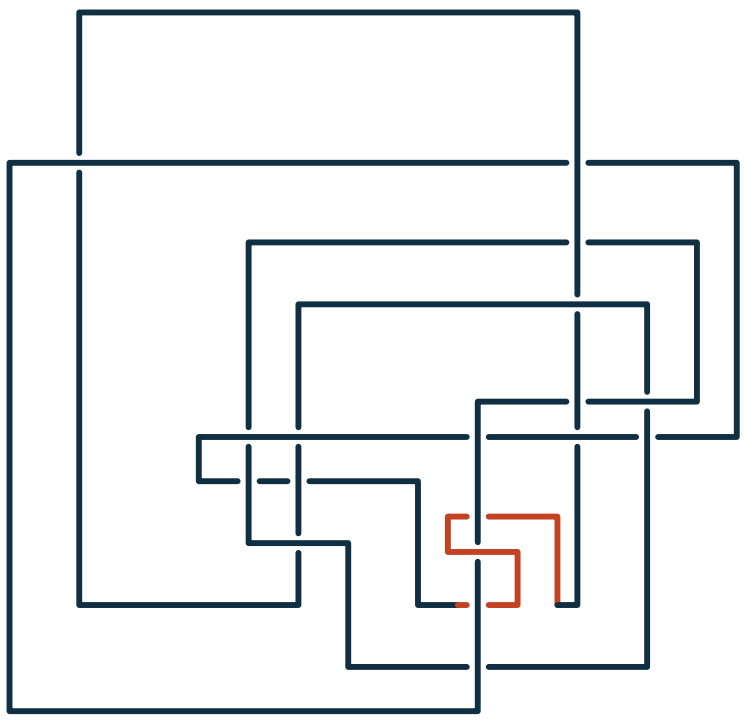
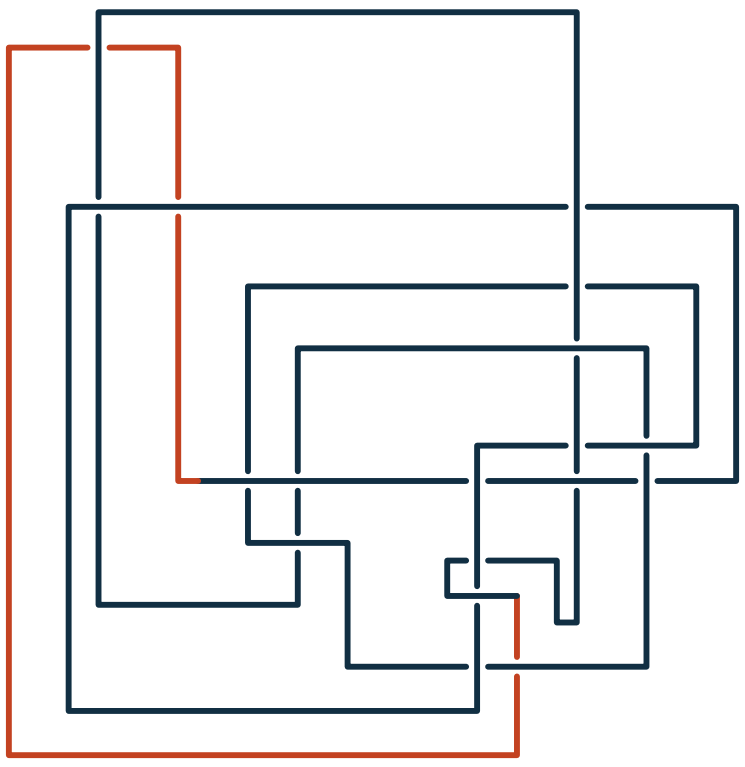
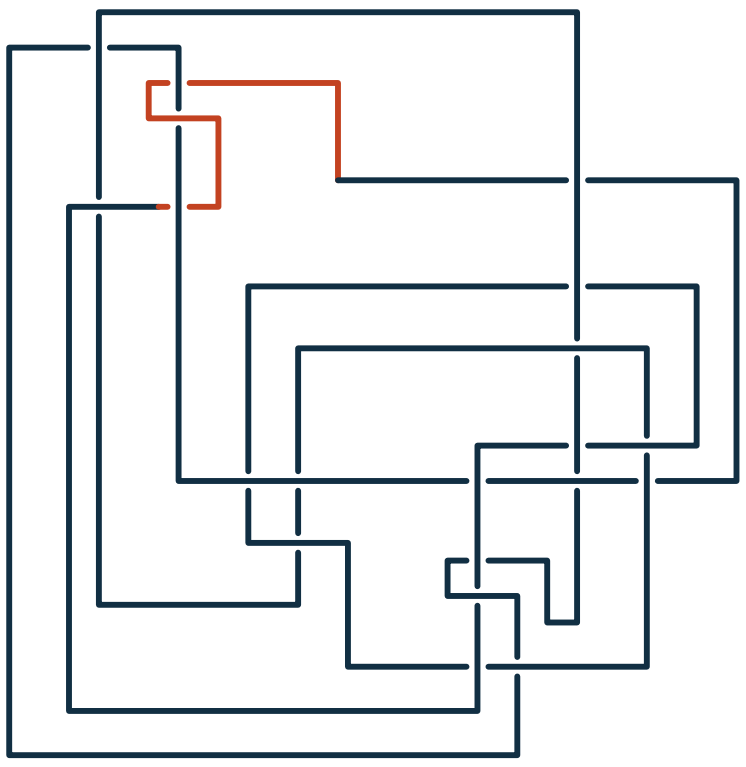
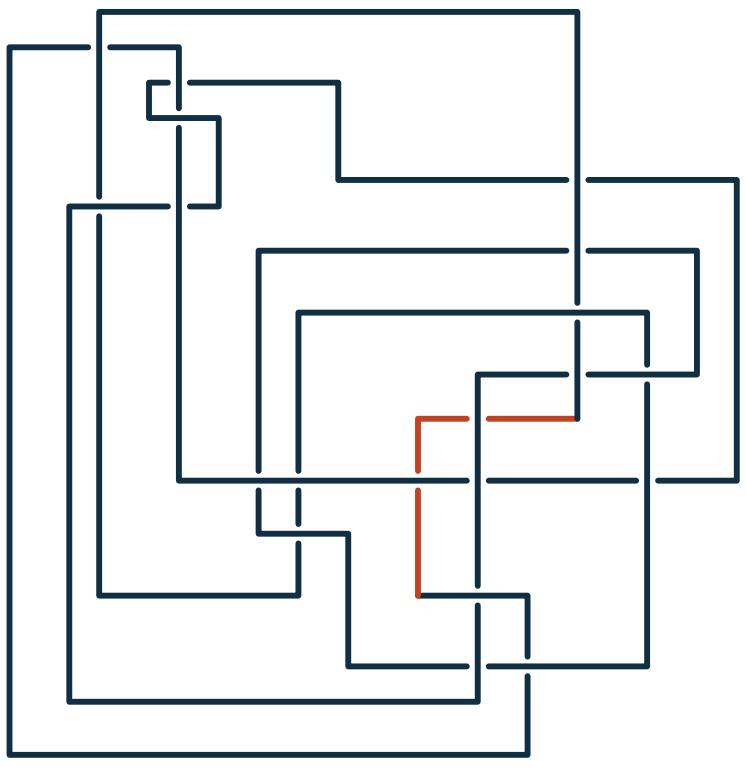
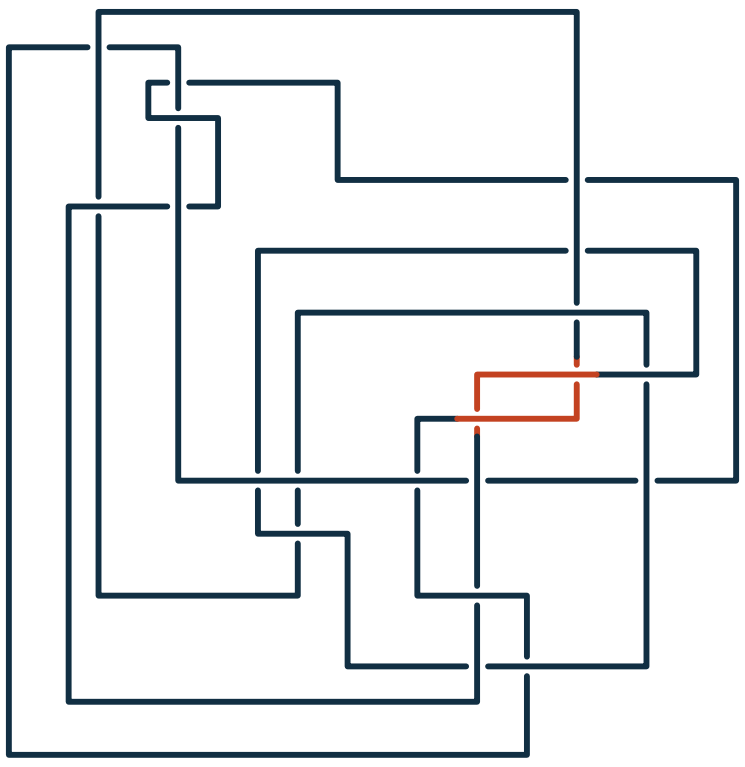
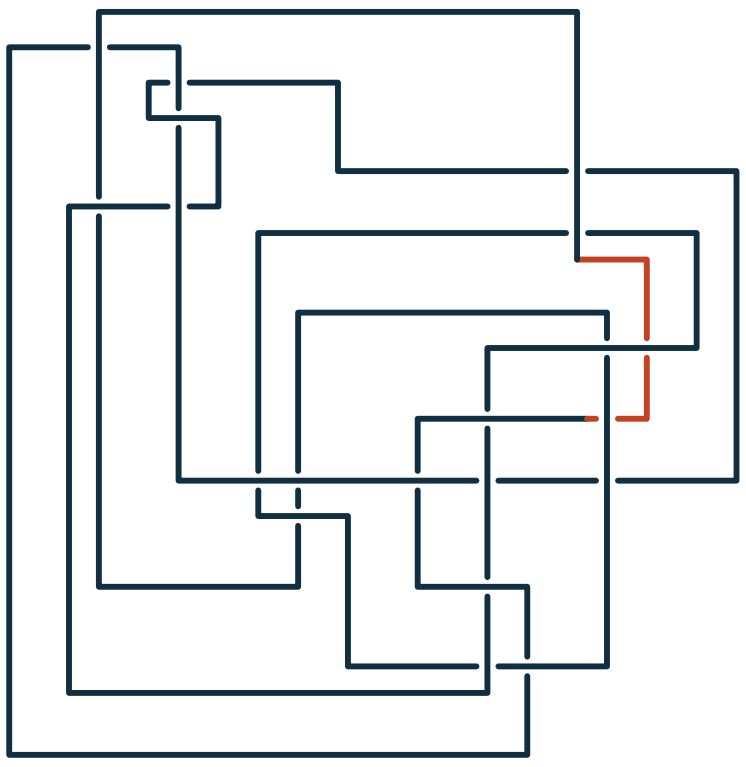
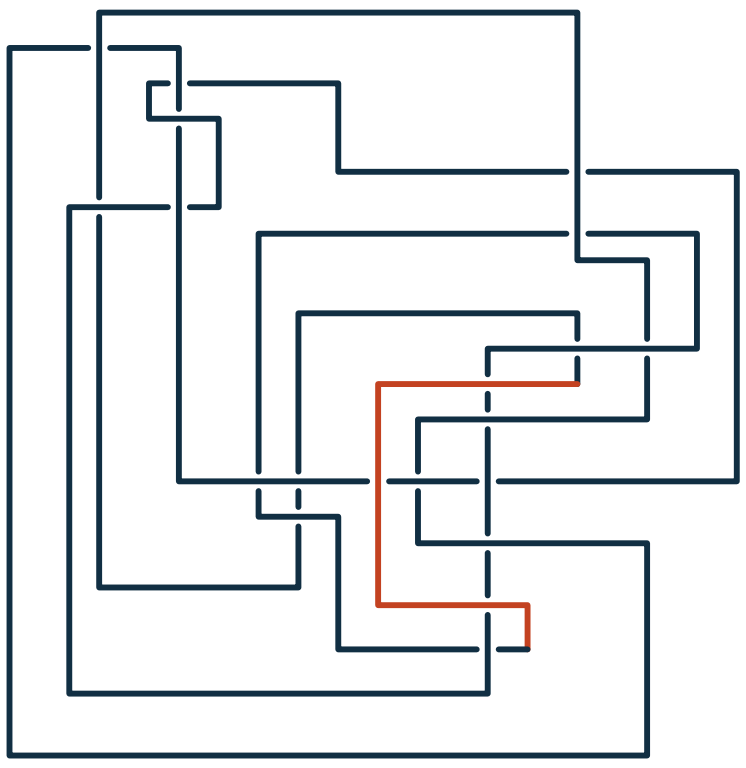
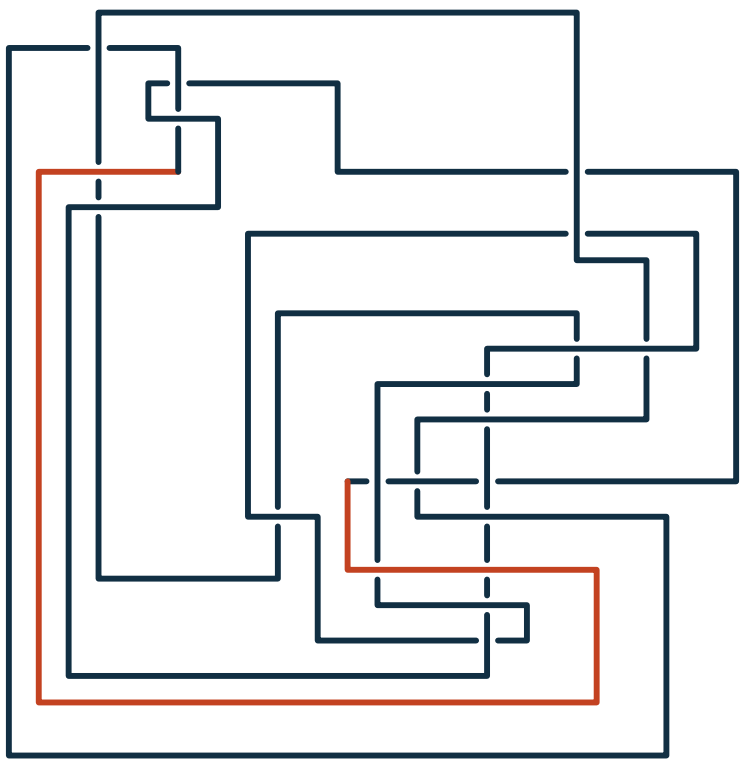
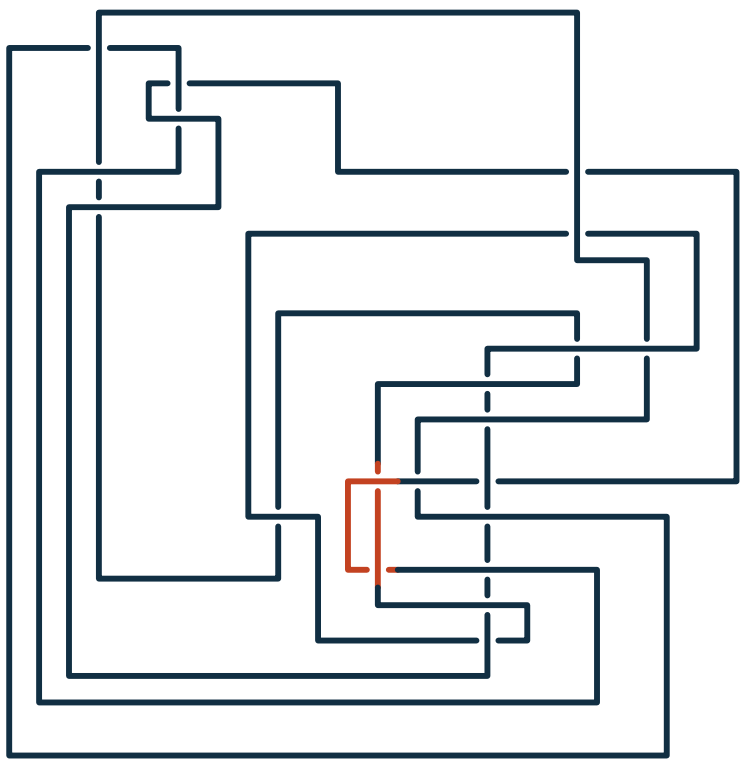
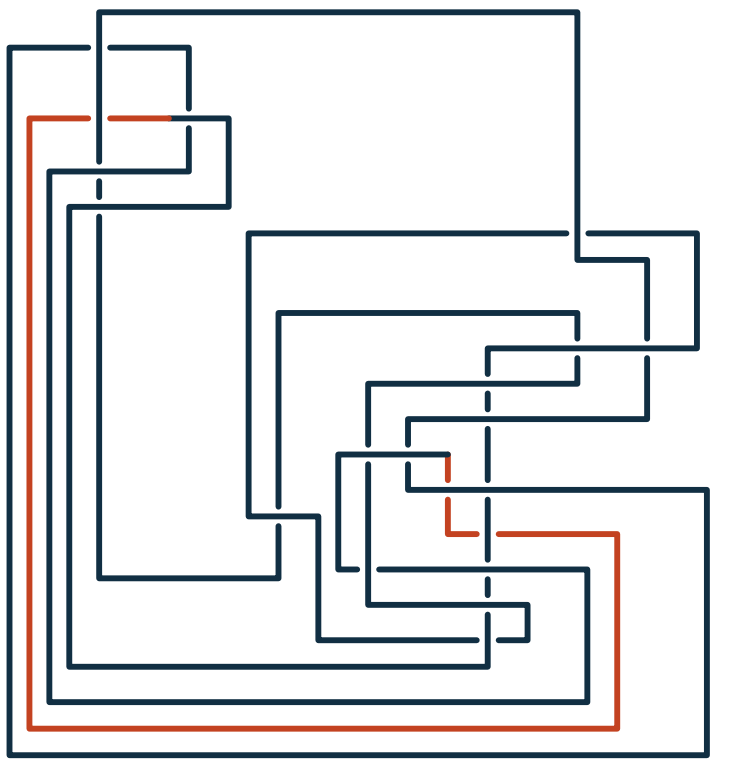
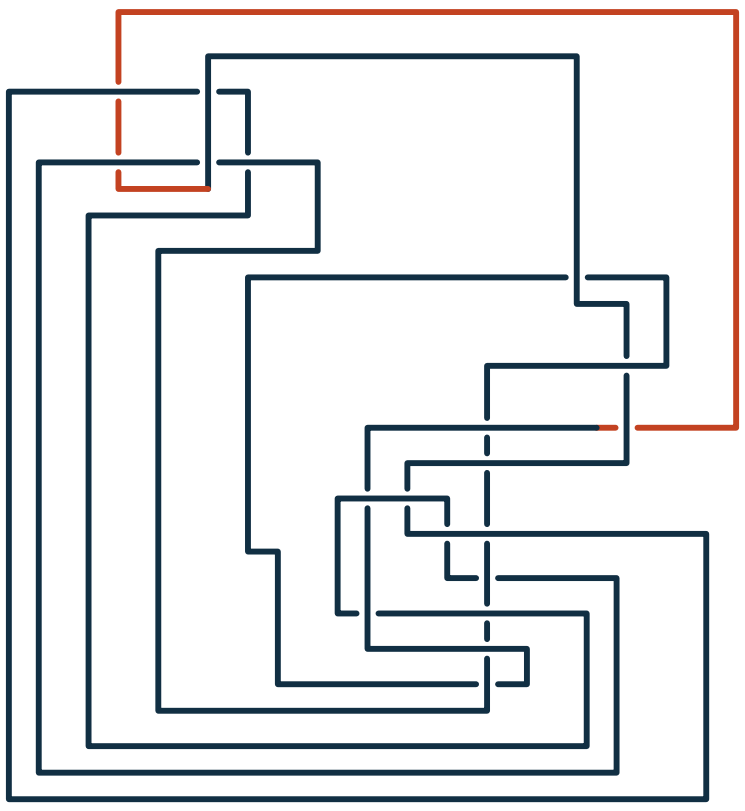
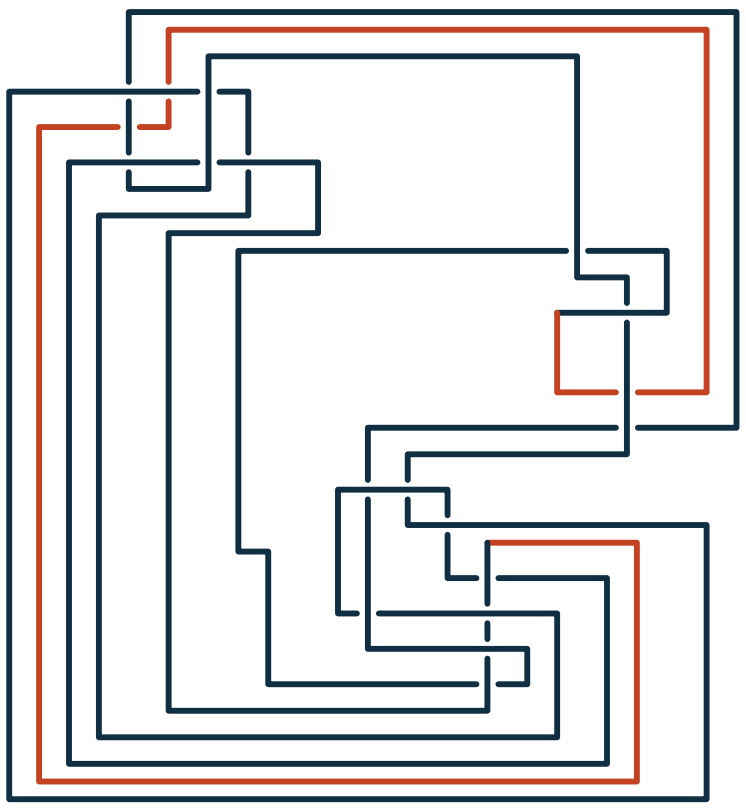
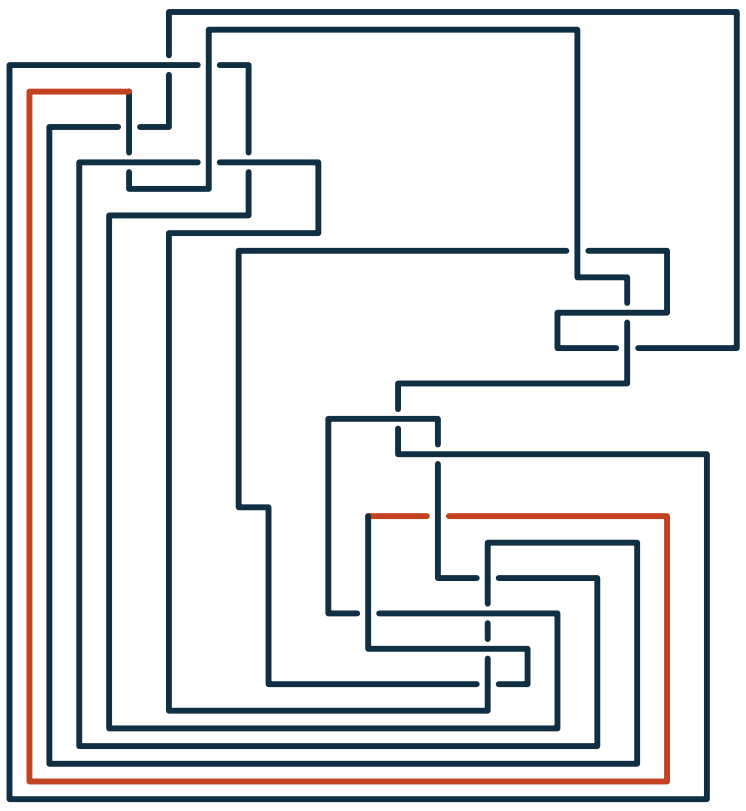
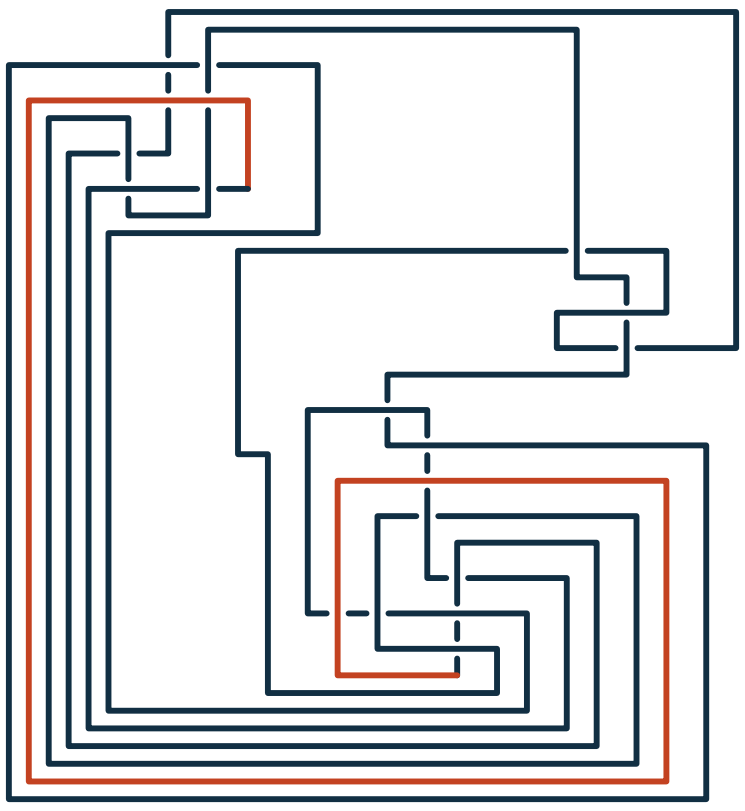
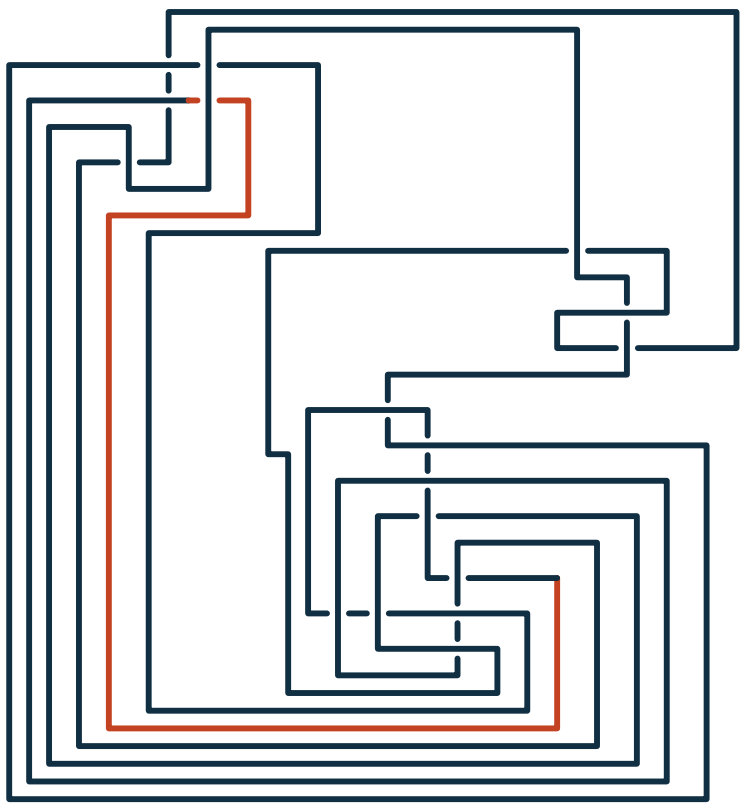
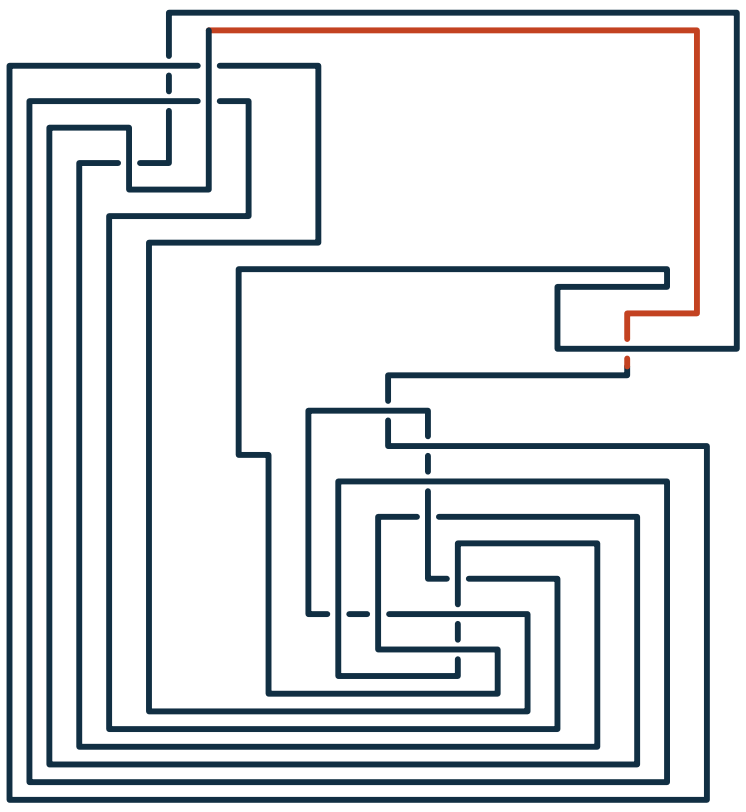
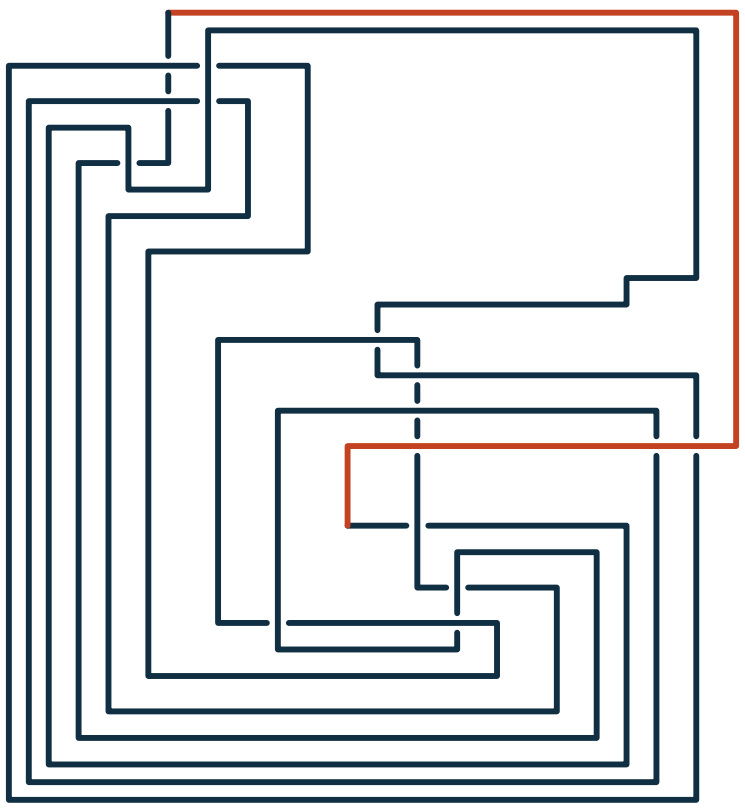
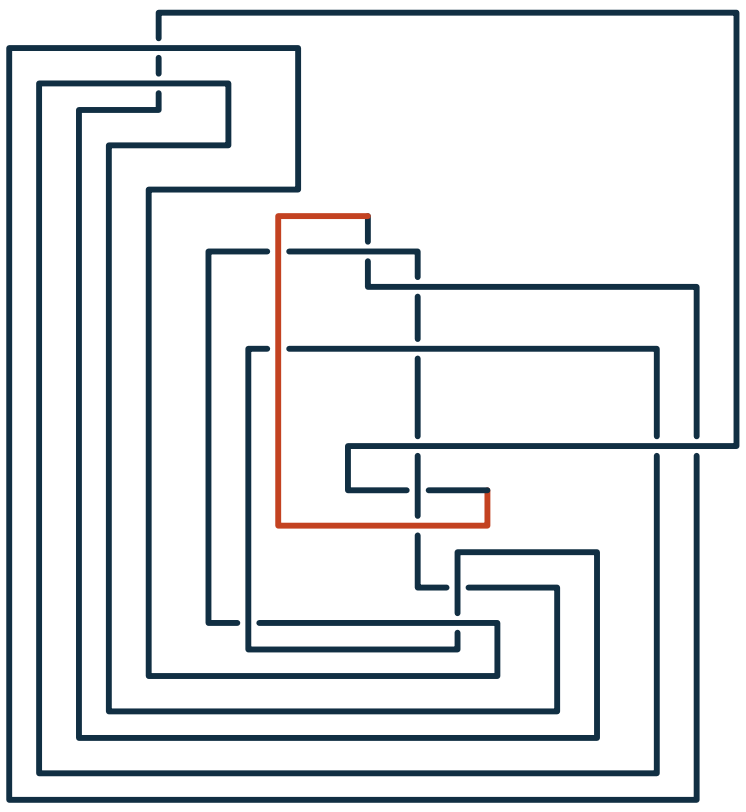
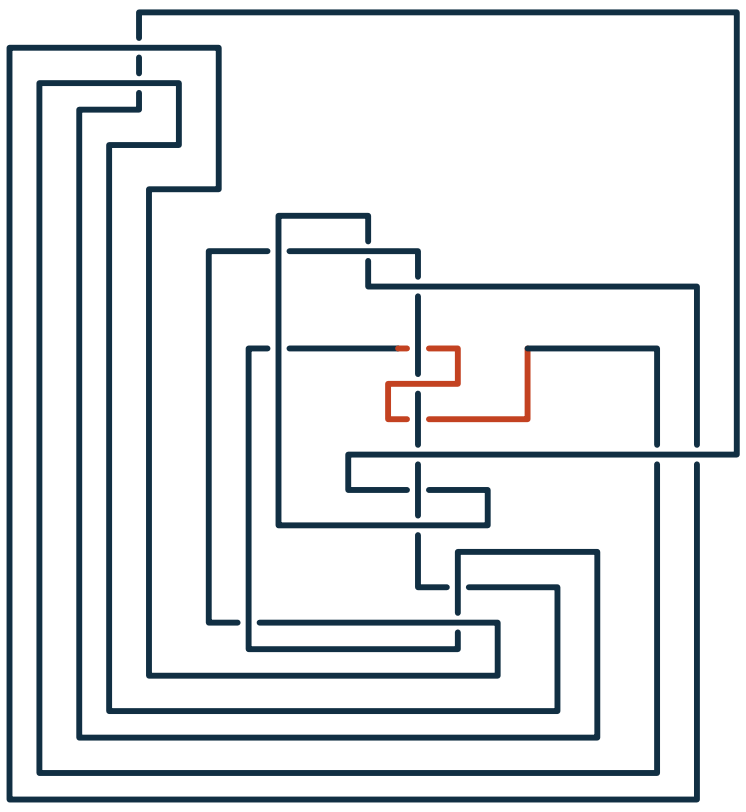
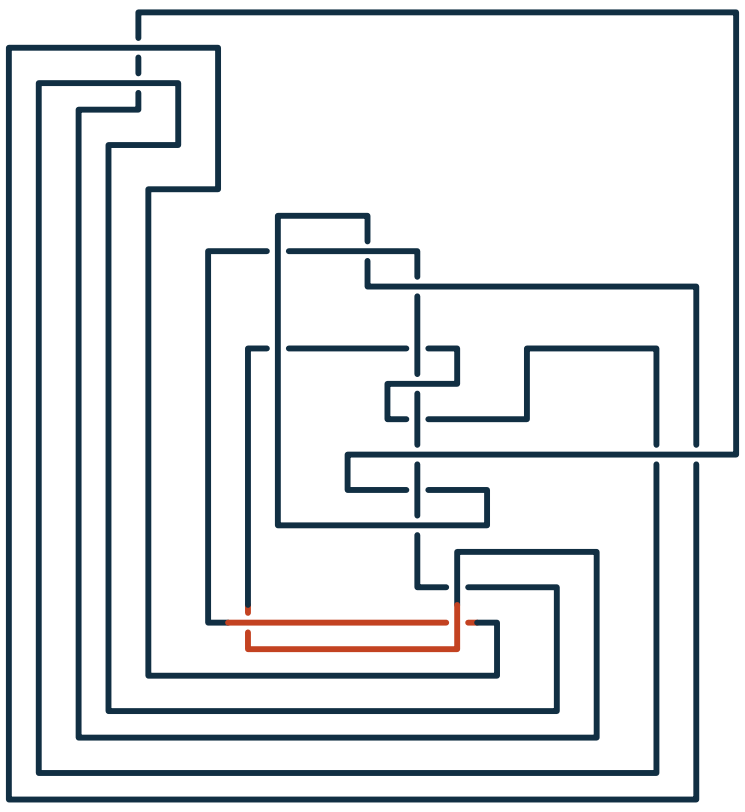
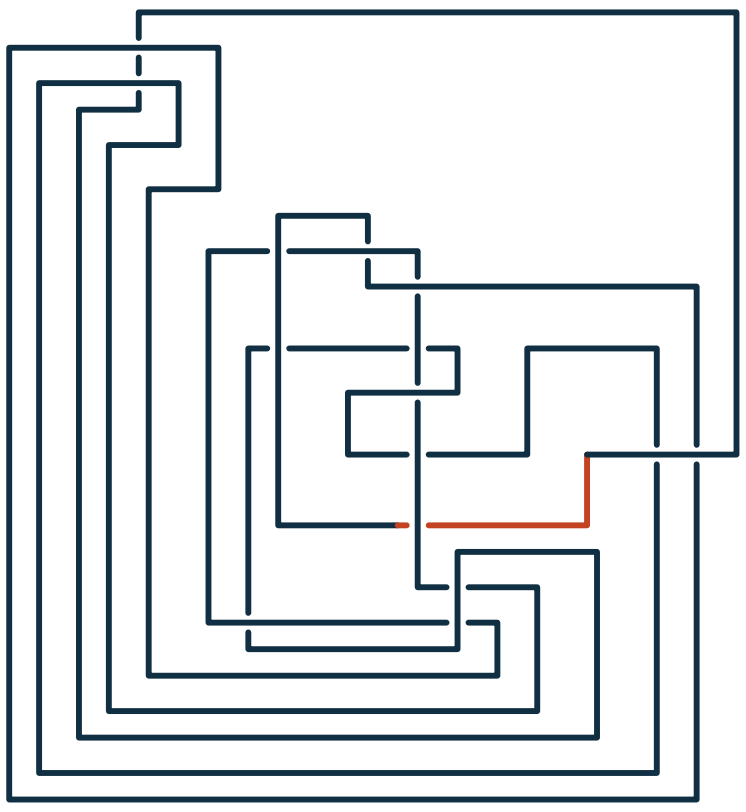
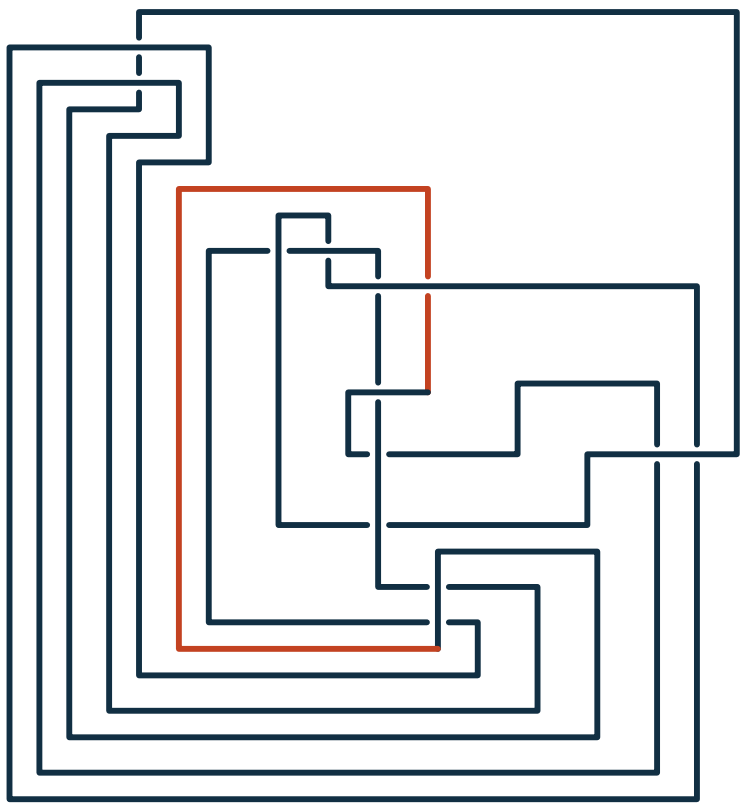
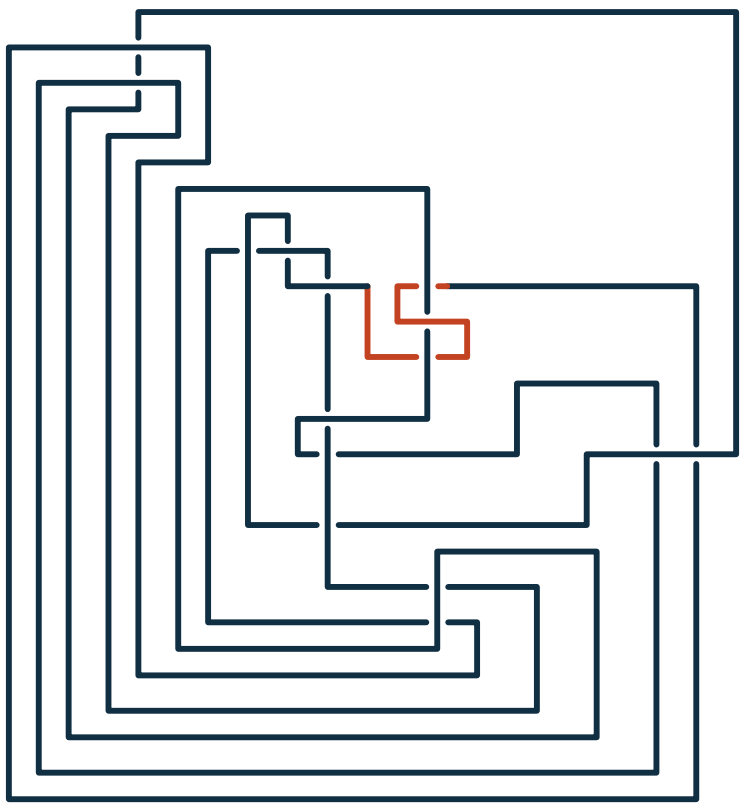
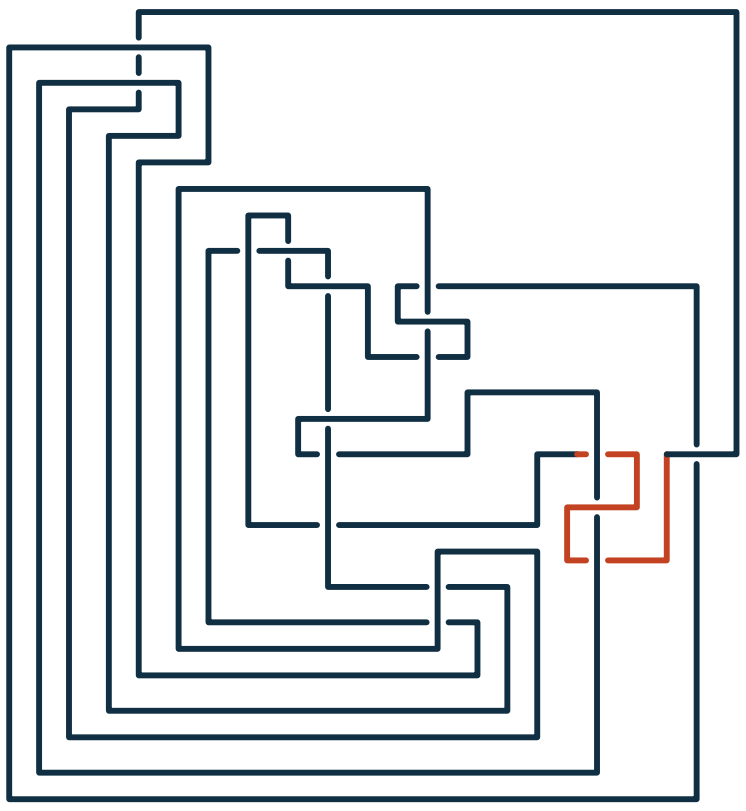
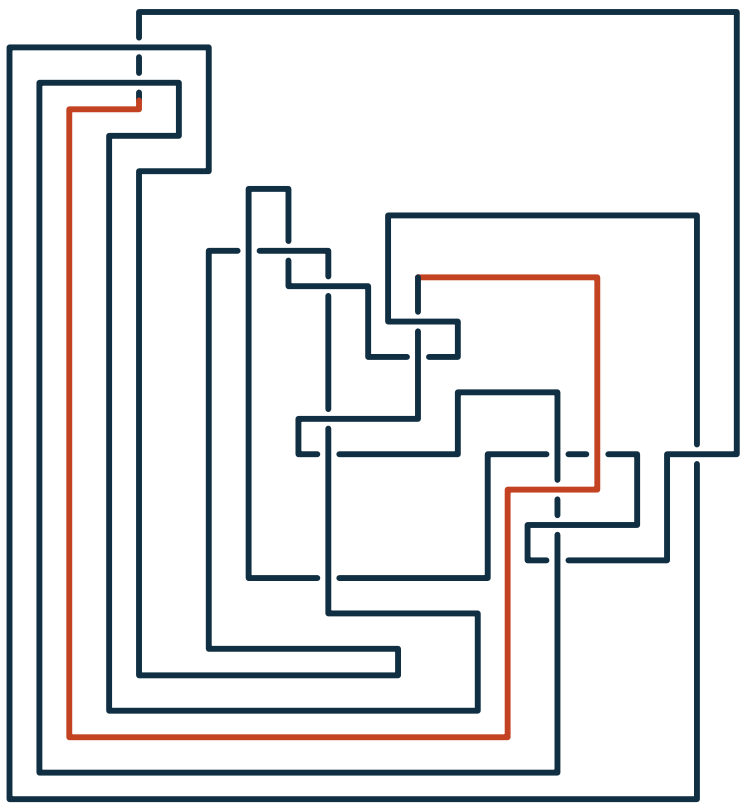
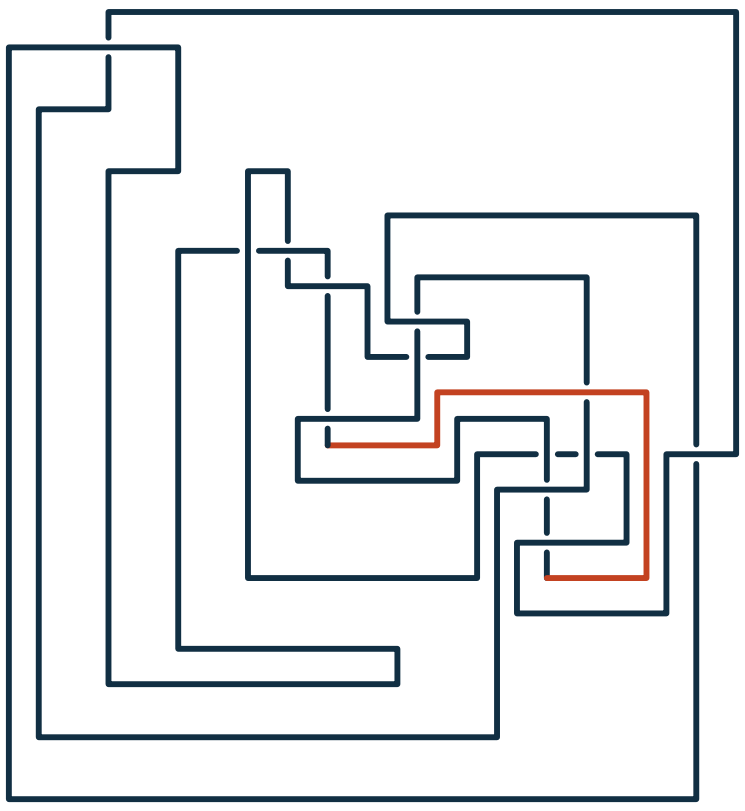
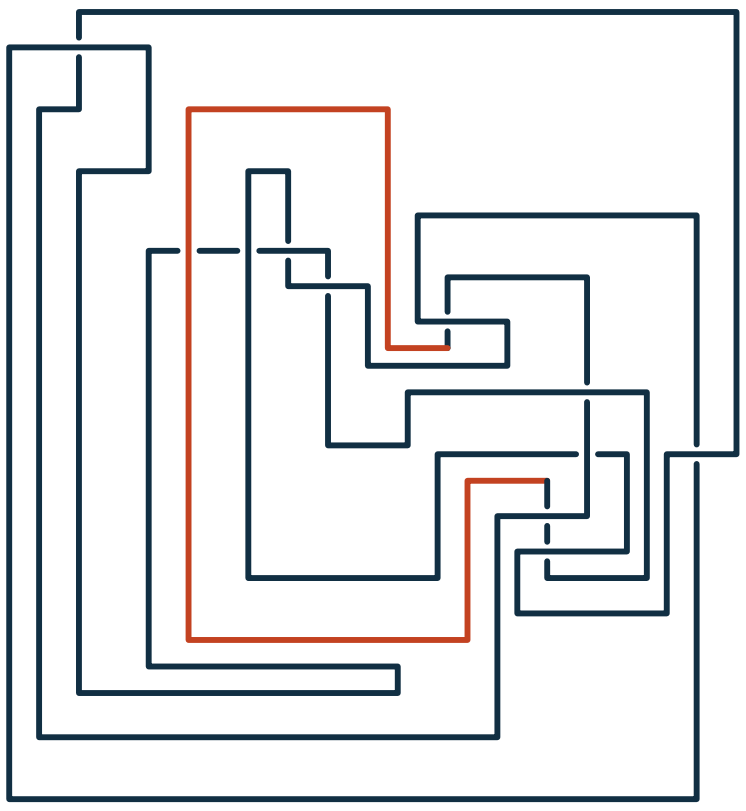
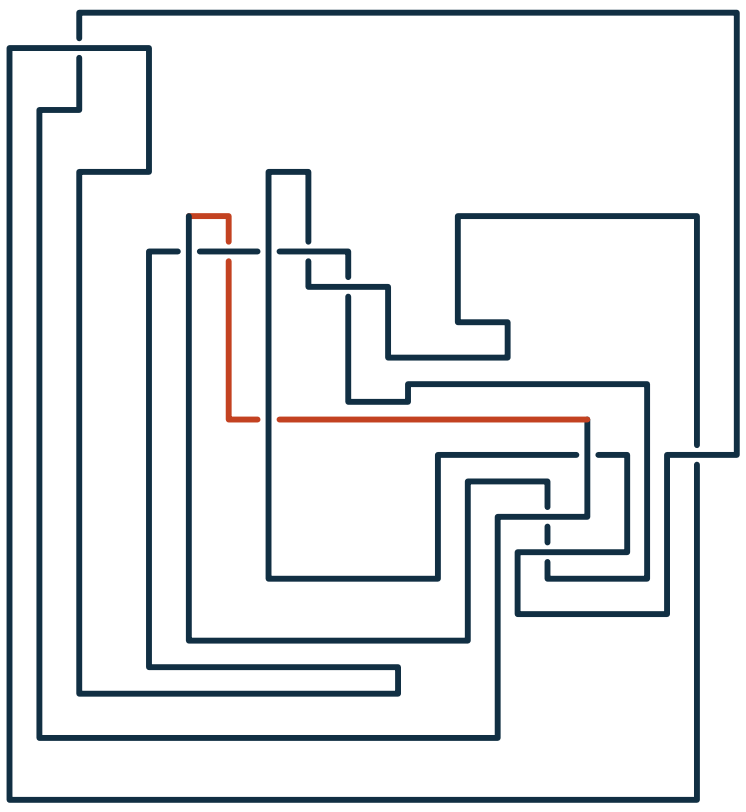
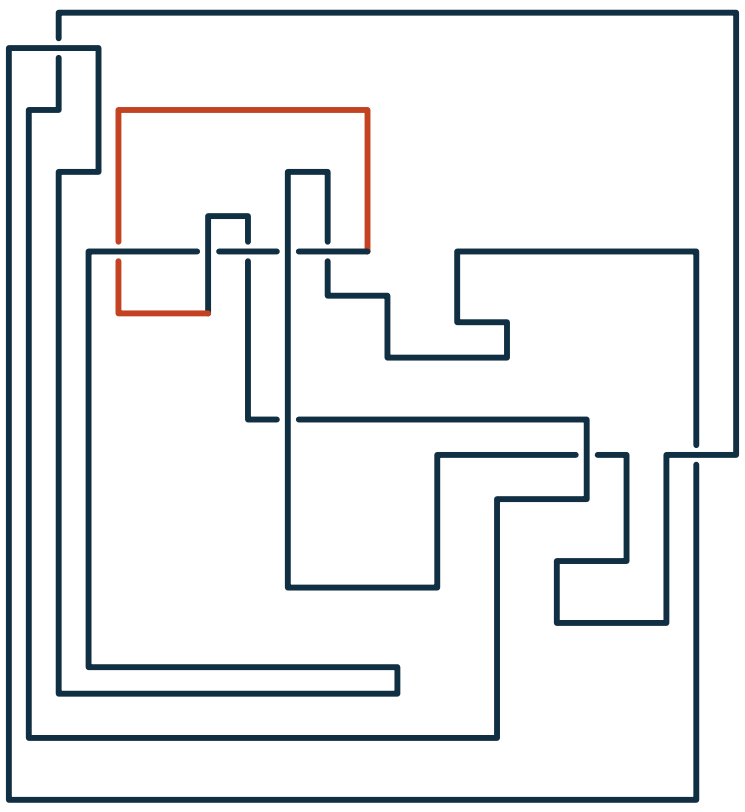
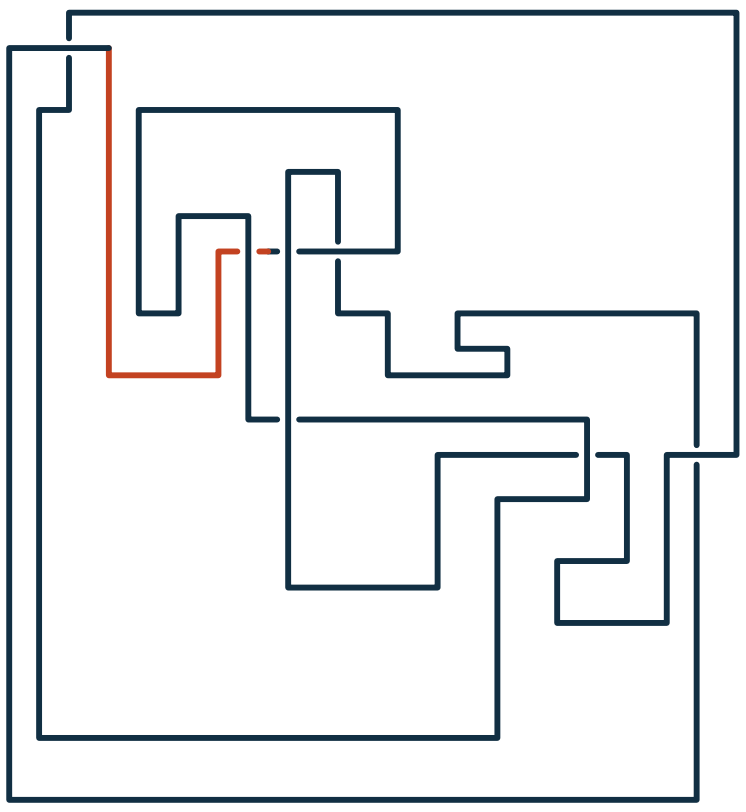
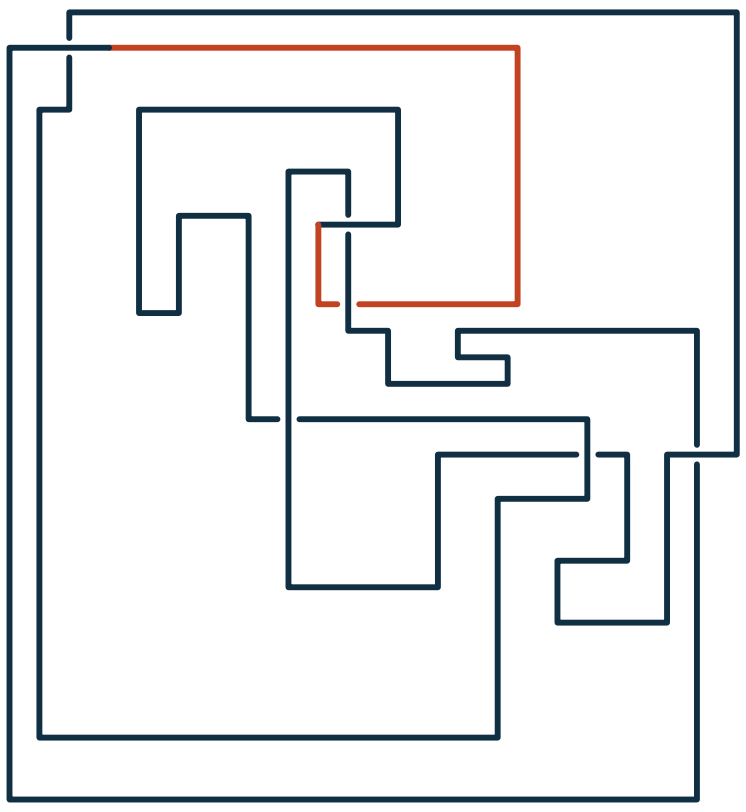
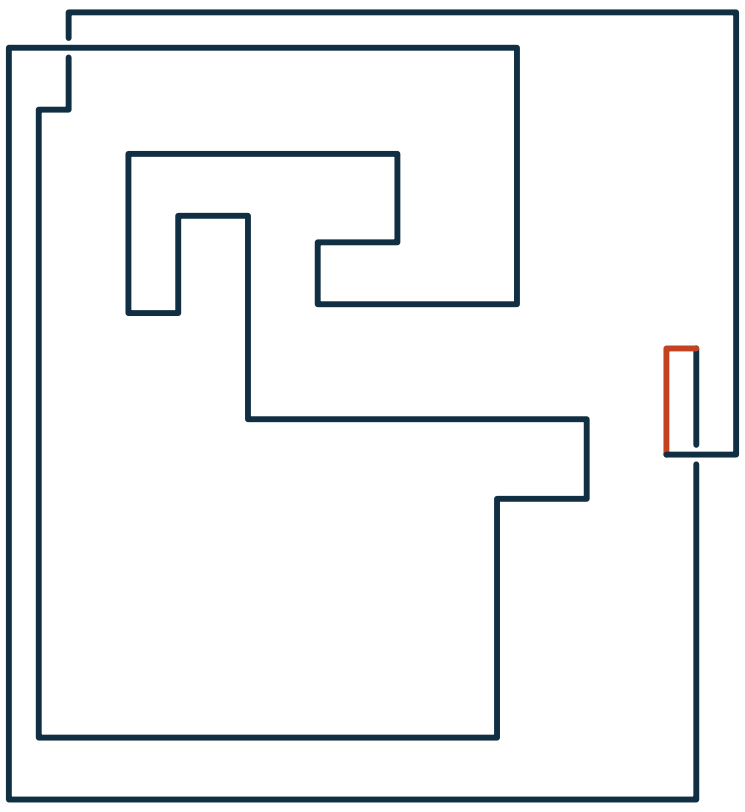
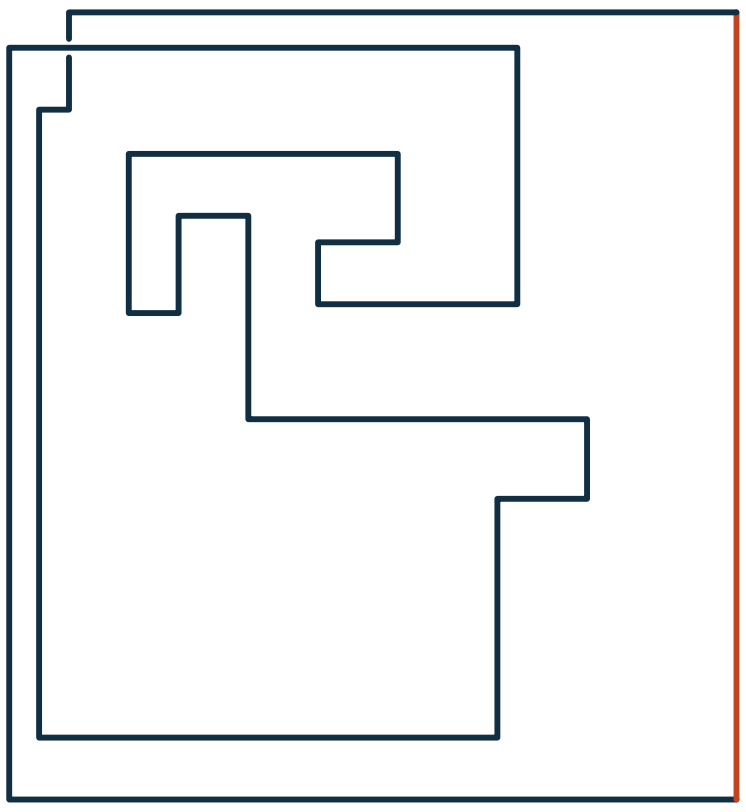
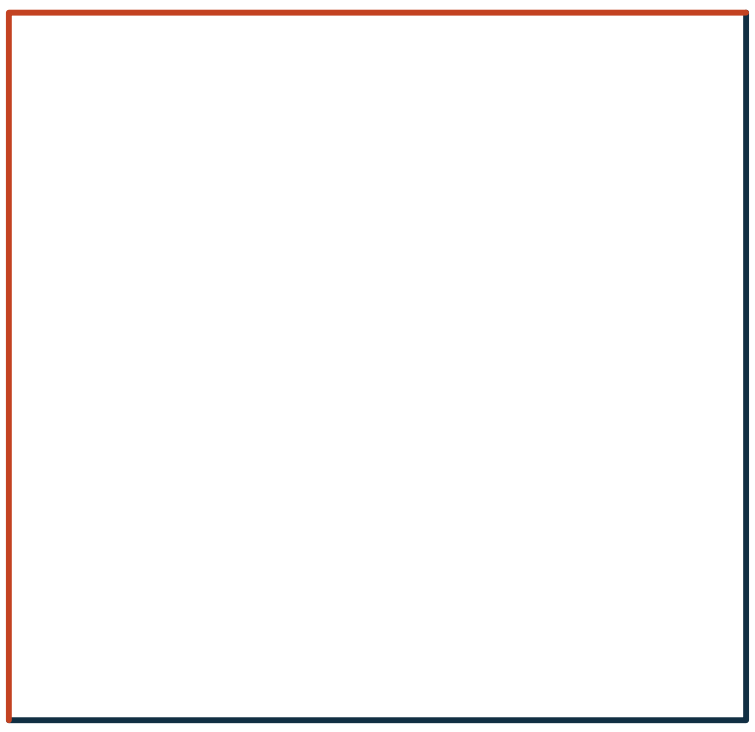
\begingroup
\centering\setlength{\parindent}{0pt}\setlength{\parskip}{0pt}
\definecolor{kcInk}{HTML}{112F43}
\definecolor{kcMove}{HTML}{C34221}
\newcommand{\kcPanel}[4]{\begin{minipage}[t]{.32\linewidth}\centering
{\large $D_{#1}\ifnum#1>0\relax\quad ( #2 )\fi$}\par\vspace{1mm}
\resizebox{.97\linewidth}{!}{\begin{tikzpicture}[x=.5mm,y=.5mm,draw=kcInk,line width=.84pt,line cap=round,line join=round]
\path[use as bounding box] #3;
#4
\end{tikzpicture}}\end{minipage}}

\kcPanel{0}{}{(-1,-1) rectangle (74,80)}{%
\draw (30.1,62) -- (42.9,62);
\draw (45.1,62) -- (61,62) -- (61,25) -- (22.1,25);
\draw (19.9,25) -- (6.1,25);
\draw (3.9,25) -- (0,25) -- (0,8) -- (25,8) -- (25,23.9);
\draw (25,26.1) -- (25,35.9);
\draw (25,38.1) -- (25,41) -- (27.9,41);
\draw (30.1,41) -- (44,41) -- (44,66) -- (65,66) -- (65,21) -- (33,21) -- (33,14.1);
\draw (33,11.9) -- (33,4) -- (16,4) -- (16,6.9);
\draw (16,9.1) -- (16,13) -- (21,13) -- (21,50) -- (27.9,50);
\draw (30.1,50) -- (42.9,50);
\draw (45.1,50) -- (49,50) -- (49,37) -- (22.1,37);
\draw (19.9,37) -- (16,37) -- (16,60.9);
\draw (16,63.1) -- (16,74) -- (73,74) -- (73,13) -- (29,13) -- (29,23.9);
\draw (29,26.1) -- (29,35.9);
\draw (29,38.1) -- (29,70) -- (69,70) -- (69,17) -- (37,17) -- (37,14.1);
\draw (37,11.9) -- (37,0) -- (5,0) -- (5,6.9);
\draw (5,9.1) -- (5,62) -- (27.9,62);
}\hfill%
\kcPanel{1}{\mathrm{P}}{(-1,-1) rectangle (74,80)}{%
\draw (30.1,62) -- (42.9,62);
\draw (45.1,62) -- (61,62) -- (61,25) -- (22.1,25);
\draw (19.9,25) -- (6.1,25);
\draw (3.9,25) -- (0,25) -- (0,8) -- (25,8) -- (25,23.9);
\draw (25,26.1) -- (25,35.9);
\draw (25,38.1) -- (25,41) -- (27.9,41);
\draw (30.1,41) -- (44,41) -- (44,66);
\draw[kcMove] (44,66) -- (44,68.9);
\draw[kcMove] (44,71.1) -- (44,72.9);
\draw[kcMove] (44,75.1) -- (44,79) -- (11,79) -- (11,63.1);
\draw[kcMove] (11,60.9) -- (11,26.1);
\draw[kcMove] (11,23.9) -- (11,13) -- (16,13);
\draw (16,13) -- (21,13) -- (21,50) -- (27.9,50);
\draw (30.1,50) -- (42.9,50);
\draw (45.1,50) -- (49,50) -- (49,37) -- (22.1,37);
\draw (19.9,37) -- (16,37) -- (16,60.9);
\draw (16,63.1) -- (16,74) -- (73,74) -- (73,13) -- (29,13) -- (29,23.9);
\draw (29,26.1) -- (29,35.9);
\draw (29,38.1) -- (29,70) -- (69,70) -- (69,17) -- (37,17) -- (37,14.1);
\draw (37,11.9) -- (37,0) -- (5,0) -- (5,6.9);
\draw (5,9.1) -- (5,62) -- (27.9,62);
}\hfill%
\kcPanel{2}{\mathrm{P}}{(-1,-1) rectangle (74,80)}{%
\draw (45.1,62) -- (61,62) -- (61,25) -- (38.1,25);
\draw (35.9,25) -- (22.1,25);
\draw (19.9,25) -- (6.1,25);
\draw (3.9,25) -- (0,25) -- (0,8) -- (25,8) -- (25,23.9);
\draw (25,26.1) -- (25,35.9);
\draw (25,38.1) -- (25,41) -- (27.9,41);
\draw (30.1,41) -- (35.9,41);
\draw (38.1,41) -- (44,41) -- (44,72.9);
\draw (44,75.1) -- (44,79) -- (11,79) -- (11,63.1);
\draw (11,60.9) -- (11,26.1);
\draw (11,23.9) -- (11,13) -- (21,13) -- (21,50) -- (42.9,50);
\draw (45.1,50) -- (49,50) -- (49,37) -- (38.1,37);
\draw (35.9,37) -- (22.1,37);
\draw (19.9,37) -- (16,37) -- (16,60.9);
\draw (16,63.1) -- (16,74) -- (73,74) -- (73,13) -- (29,13) -- (29,23.9);
\draw (29,26.1) -- (29,35.9);
\draw (29,38.1) -- (29,45);
\draw[kcMove] (29,45) -- (37,45) -- (37,17);
\draw (37,17) -- (37,14.1);
\draw (37,11.9) -- (37,0) -- (5,0) -- (5,6.9);
\draw (5,9.1) -- (5,62) -- (42.9,62);
}\par\vfill
\kcPanel{3}{\mathrm{P}}{(-1,-1) rectangle (74,80)}{%
\draw (45.1,62) -- (61,62) -- (61,25) -- (38.1,25);
\draw (35.9,25) -- (22.1,25);
\draw (19.9,25) -- (6.1,25);
\draw (3.9,25) -- (0,25) -- (0,8) -- (25,8);
\draw[kcMove] (25,8) -- (35.9,8);
\draw[kcMove] (38.1,8) -- (44,8) -- (44,11.9);
\draw[kcMove] (44,14.1) -- (44,23.9);
\draw[kcMove] (44,26.1) -- (44,35.9);
\draw[kcMove] (44,38.1) -- (44,41);
\draw (44,41) -- (44,72.9);
\draw (44,75.1) -- (44,79) -- (11,79) -- (11,63.1);
\draw (11,60.9) -- (11,26.1);
\draw (11,23.9) -- (11,13) -- (21,13) -- (21,50) -- (42.9,50);
\draw (45.1,50) -- (49,50) -- (49,37) -- (38.1,37);
\draw (35.9,37) -- (22.1,37);
\draw (19.9,37) -- (16,37) -- (16,60.9);
\draw (16,63.1) -- (16,74) -- (73,74) -- (73,13) -- (29,13) -- (29,23.9);
\draw (29,26.1) -- (29,35.9);
\draw (29,38.1) -- (29,45) -- (37,45) -- (37,14.1);
\draw (37,11.9) -- (37,0) -- (5,0) -- (5,6.9);
\draw (5,9.1) -- (5,62) -- (42.9,62);
}\hfill%
\kcPanel{4}{\mathrm{F}_2}{(-1,-1) rectangle (74,80)}{%
\draw (45.1,62) -- (61,62) -- (61,25) -- (38.1,25);
\draw (35.9,25) -- (22.1,25);
\draw (19.9,25) -- (6.1,25);
\draw (3.9,25) -- (0,25) -- (0,8) -- (35.9,8);
\draw (38.1,8) -- (44,8) -- (44,11.9);
\draw (44,14.1) -- (44,23.9);
\draw (44,26.1) -- (44,35.9);
\draw (44,38.1) -- (44,72.9);
\draw (44,75.1) -- (44,79) -- (11,79) -- (11,63.1);
\draw (11,60.9) -- (11,26.1);
\draw (11,23.9) -- (11,13) -- (21,13) -- (21,50) -- (42.9,50);
\draw (45.1,50) -- (49,50) -- (49,37) -- (39,37);
\draw[kcMove] (39,37) -- (30.1,37);
\draw[kcMove] (27.9,37) -- (27,37);
\draw (27,37) -- (22.1,37);
\draw (19.9,37) -- (16,37) -- (16,60.9);
\draw (16,63.1) -- (16,74) -- (73,74) -- (73,13) -- (29,13) -- (29,23.9);
\draw (29,26.1) -- (29,35);
\draw[kcMove] (29,35) -- (29,45) -- (37,45) -- (37,38.1);
\draw[kcMove] (37,35.9) -- (37,35);
\draw (37,35) -- (37,14.1);
\draw (37,11.9) -- (37,0) -- (5,0) -- (5,6.9);
\draw (5,9.1) -- (5,62) -- (42.9,62);
}\hfill%
\kcPanel{5}{\mathrm{F}_3}{(-1,-1) rectangle (74,80)}{%
\draw (45.1,62) -- (61,62) -- (61,25) -- (38.1,25);
\draw (35.9,25) -- (22.1,25);
\draw (19.9,25) -- (8,25);
\draw[kcMove] (8,25) -- (8,8) -- (39,8);
\draw (39,8) -- (44,8) -- (44,11.9);
\draw (44,14.1) -- (44,23.9);
\draw (44,26.1) -- (44,35.9);
\draw (44,38.1) -- (44,72.9);
\draw (44,75.1) -- (44,79) -- (11,79) -- (11,63.1);
\draw (11,60.9) -- (11,26.1);
\draw (11,23.9) -- (11,13) -- (21,13) -- (21,50) -- (42.9,50);
\draw (45.1,50) -- (49,50) -- (49,37) -- (30.1,37);
\draw (27.9,37) -- (22.1,37);
\draw (19.9,37) -- (16,37) -- (16,60.9);
\draw (16,63.1) -- (16,74) -- (73,74) -- (73,13) -- (29,13) -- (29,23.9);
\draw (29,26.1) -- (29,45) -- (37,45) -- (37,38.1);
\draw (37,35.9) -- (37,14.1);
\draw (37,11.9) -- (37,9.1);
\draw (37,6.9) -- (37,0) -- (5,0) -- (5,62) -- (42.9,62);
}\par\vfill
\kcPanel{6}{\mathrm{P}}{(-1,-1) rectangle (74,80)}{%
\draw (45.1,62) -- (61,62) -- (61,25) -- (38.1,25);
\draw (35.9,25) -- (22.1,25);
\draw (19.9,25) -- (8,25) -- (8,8) -- (44,8) -- (44,11.9);
\draw (44,14.1) -- (44,23.9);
\draw (44,26.1) -- (44,35.9);
\draw (44,38.1) -- (44,72.9);
\draw (44,75.1) -- (44,79) -- (11,79) -- (11,63.1);
\draw (11,60.9) -- (11,26.1);
\draw (11,23.9) -- (11,13) -- (21,13) -- (21,50) -- (42.9,50);
\draw (45.1,50) -- (49,50) -- (49,37) -- (30.1,37);
\draw (27.9,37) -- (22.1,37);
\draw (19.9,37) -- (16,37) -- (16,60.9);
\draw (16,63.1) -- (16,74) -- (73,74) -- (73,13) -- (29,13) -- (29,23.9);
\draw (29,26.1) -- (29,45);
\draw[kcMove] (29,45) -- (29,48.9);
\draw[kcMove] (29,51.1) -- (29,54) -- (42.9,54);
\draw[kcMove] (45.1,54) -- (53,54) -- (53,29) -- (45.1,29);
\draw[kcMove] (42.9,29) -- (37,29);
\draw (37,29) -- (37,14.1);
\draw (37,11.9) -- (37,9.1);
\draw (37,6.9) -- (37,0) -- (5,0) -- (5,62) -- (42.9,62);
}\hfill%
\kcPanel{7}{\mathrm{P}}{(-1,-1) rectangle (74,80)}{%
\draw (45.1,62) -- (61,62) -- (61,25) -- (38.1,25);
\draw (35.9,25) -- (22.1,25);
\draw (19.9,25) -- (8,25) -- (8,8) -- (44,8) -- (44,11.9);
\draw (44,14.1) -- (44,23.9);
\draw (44,26.1) -- (44,35.9);
\draw (44,38.1) -- (44,72.9);
\draw (44,75.1) -- (44,79) -- (11,79) -- (11,63.1);
\draw (11,60.9) -- (11,26.1);
\draw (11,23.9) -- (11,13) -- (21,13) -- (21,50) -- (42.9,50);
\draw (45.1,50) -- (49,50) -- (49,37) -- (40,37);
\draw[kcMove] (40,37) -- (40,33) -- (42.9,33);
\draw[kcMove] (45.1,33) -- (51.9,33);
\draw[kcMove] (54.1,33) -- (57,33) -- (57,58) -- (45.1,58);
\draw[kcMove] (42.9,58) -- (16,58);
\draw (16,58) -- (16,60.9);
\draw (16,63.1) -- (16,74) -- (73,74) -- (73,13) -- (29,13) -- (29,23.9);
\draw (29,26.1) -- (29,48.9);
\draw (29,51.1) -- (29,54) -- (42.9,54);
\draw (45.1,54) -- (53,54) -- (53,29) -- (45.1,29);
\draw (42.9,29) -- (37,29) -- (37,14.1);
\draw (37,11.9) -- (37,9.1);
\draw (37,6.9) -- (37,0) -- (5,0) -- (5,62) -- (42.9,62);
}\hfill%
\kcPanel{8}{\mathrm{F}_2}{(-1,-1) rectangle (74,80)}{%
\draw (45.1,62) -- (61,62) -- (61,25) -- (38.1,25);
\draw (35.9,25) -- (23,25);
\draw[kcMove] (23,25) -- (12.1,25);
\draw[kcMove] (9.9,25) -- (9,25);
\draw (9,25) -- (8,25) -- (8,8) -- (44,8) -- (44,11.9);
\draw (44,14.1) -- (44,23.9);
\draw (44,26.1) -- (44,35.9);
\draw (44,38.1) -- (44,72.9);
\draw (44,75.1) -- (44,79) -- (11,79) -- (11,63.1);
\draw (11,60.9) -- (11,27);
\draw[kcMove] (11,27) -- (11,13) -- (21,13) -- (21,23.9);
\draw[kcMove] (21,26.1) -- (21,27);
\draw (21,27) -- (21,50) -- (42.9,50);
\draw (45.1,50) -- (49,50) -- (49,37) -- (40,37) -- (40,33) -- (42.9,33);
\draw (45.1,33) -- (51.9,33);
\draw (54.1,33) -- (57,33) -- (57,58) -- (45.1,58);
\draw (42.9,58) -- (16,58) -- (16,60.9);
\draw (16,63.1) -- (16,74) -- (73,74) -- (73,13) -- (29,13) -- (29,23.9);
\draw (29,26.1) -- (29,48.9);
\draw (29,51.1) -- (29,54) -- (42.9,54);
\draw (45.1,54) -- (53,54) -- (53,29) -- (45.1,29);
\draw (42.9,29) -- (37,29) -- (37,14.1);
\draw (37,11.9) -- (37,9.1);
\draw (37,6.9) -- (37,0) -- (5,0) -- (5,62) -- (42.9,62);
}\par\vfill
\kcPanel{9}{\mathrm{F}_3}{(-1,-1) rectangle (74,80)}{%
\draw (42.9,58) -- (22,58) -- (22,60.9);
\draw (22,63.1) -- (22,74) -- (73,74) -- (73,13) -- (29,13) -- (29,23.9);
\draw (29,26.1) -- (29,48.9);
\draw (29,51.1) -- (29,54) -- (42.9,54);
\draw (45.1,54) -- (57,54) -- (57,29) -- (45.1,29);
\draw (42.9,29) -- (37,29) -- (37,14.1);
\draw (37,11.9) -- (37,8.1);
\draw (37,5.9) -- (37,0) -- (0,0) -- (0,62) -- (42.9,62);
\draw (45.1,62) -- (69,62) -- (69,25) -- (38.1,25);
\draw (35.9,25) -- (12.1,25);
\draw (9.9,25) -- (6,25) -- (6,7) -- (44,7) -- (44,11.9);
\draw (44,14.1) -- (44,23.9);
\draw (44,26.1) -- (44,48.9);
\draw (44,51.1) -- (44,72.9);
\draw (44,75.1) -- (44,79) -- (11,79) -- (11,63.1);
\draw (11,60.9) -- (11,13) -- (21,13) -- (21,23.9);
\draw (21,26.1) -- (21,50) -- (42,50);
\draw[kcMove] (42,50) -- (52,50) -- (52,41);
\draw (52,41) -- (55.9,41);
\draw (58.1,41) -- (62,41) -- (62,58) -- (45.1,58);
}\hfill%
\kcPanel{10}{\mathrm{III}}{(-1,-1) rectangle (74,80)}{%
\draw (48.9,35) -- (39,35) -- (39,14.1);
\draw (39,11.9) -- (39,8.1);
\draw (39,5.9) -- (39,0) -- (0,0) -- (0,62) -- (48.9,62);
\draw (51.1,62) -- (69,62) -- (69,31) -- (40.1,31);
\draw (37.9,31) -- (12.1,31);
\draw (9.9,31) -- (6,31) -- (6,7) -- (50,7) -- (50,11.9);
\draw (50,14.1) -- (50,29.9);
\draw (50,32.1) -- (50,44.9);
\draw (50,47.1) -- (50,72.9);
\draw (50,75.1) -- (50,79) -- (11,79) -- (11,63.1);
\draw (11,60.9) -- (11,13) -- (29,13) -- (29,29.9);
\draw (29,32.1) -- (29,46) -- (55,46) -- (55,42) -- (58.9,42);
\draw (61.1,42) -- (65,42) -- (65,58) -- (51.1,58);
\draw (48.9,58) -- (23,58) -- (23,60.9);
\draw (23,63.1) -- (23,74) -- (73,74) -- (73,13) -- (36,13);
\draw[kcMove] (36,13) -- (34,13) -- (34,19) -- (30.1,19);
\draw[kcMove] (27.9,19) -- (24,19) -- (24,29.9);
\draw[kcMove] (24,32.1) -- (24,53) -- (34,53);
\draw (34,53) -- (48.9,53);
\draw (51.1,53) -- (60,53) -- (60,35) -- (51.1,35);
}\hfill%
\kcPanel{11}{\mathrm{P}}{(-1,-1) rectangle (74,80)}{%
\draw (24,32.1) -- (24,53) -- (48.9,53);
\draw (51.1,53) -- (61,53) -- (61,35) -- (51.1,35);
\draw (48.9,35) -- (43,35) -- (43,8.1);
\draw (43,5.9) -- (43,0) -- (0,0) -- (0,62) -- (12.9,62);
\draw (15.1,62) -- (48.9,62);
\draw (51.1,62) -- (73,62) -- (73,31) -- (44.1,31);
\draw (41.9,31) -- (15.1,31);
\draw (12.9,31) -- (10.1,31);
\draw (7.9,31) -- (4,31) -- (4,7) -- (50,7) -- (50,29.9);
\draw (50,32.1) -- (50,44.9);
\draw (50,47.1) -- (50,79) -- (9,79) -- (9,63.1);
\draw (9,60.9) -- (9,11) -- (29,11) -- (29,13.9);
\draw (29,16.1) -- (29,29.9);
\draw (29,32.1) -- (29,46) -- (55,46) -- (55,42) -- (59.9,42);
\draw (62.1,42) -- (66,42) -- (66,58) -- (51.1,58);
\draw (48.9,58) -- (23,58) -- (23,60.9);
\draw (23,63.1) -- (23,69);
\draw[kcMove] (23,69) -- (14,69) -- (14,15) -- (34,15) -- (34,19);
\draw (34,19) -- (30.1,19);
\draw (27.9,19) -- (24,19) -- (24,29.9);
}\par\vfill
\kcPanel{12}{\mathrm{P}}{(-1,-1) rectangle (74,80)}{%
\draw (51,32.1) -- (51,44.9);
\draw (51,47.1) -- (51,79) -- (5,79) -- (5,63.1);
\draw (5,60.9) -- (5,7) -- (29,7) -- (29,12.9);
\draw (29,15.1) -- (29,29.9);
\draw (29,32.1) -- (29,46) -- (56,46) -- (56,42) -- (59.9,42);
\draw (62.1,42) -- (66,42) -- (66,58) -- (52.1,58);
\draw (49.9,58) -- (20,58) -- (20,60.9);
\draw (20,63.1) -- (20,69) -- (12,69) -- (12,14) -- (34,14) -- (34,18) -- (30.1,18);
\draw (27.9,18) -- (24,18) -- (24,29.9);
\draw (24,32.1) -- (24,53) -- (49.9,53);
\draw (52.1,53) -- (61,53) -- (61,35) -- (52.1,35);
\draw (49.9,35) -- (46,35) -- (46,8.1);
\draw (46,5.9) -- (46,0) -- (0,0) -- (0,62) -- (10.9,62);
\draw (13.1,62) -- (49.9,62);
\draw (52.1,62) -- (73,62) -- (73,31) -- (47.1,31);
\draw (44.9,31) -- (19,31);
\draw[kcMove] (19,31) -- (19,22) -- (22.9,22);
\draw[kcMove] (25.1,22) -- (27.9,22);
\draw[kcMove] (30.1,22) -- (41,22) -- (41,7);
\draw (41,7) -- (51,7) -- (51,29.9);
}\hfill%
\kcPanel{13}{\mathrm{F}_2}{(-1,-1) rectangle (74,80)}{%
\draw (51,32.1) -- (51,44.9);
\draw (51,47.1) -- (51,79) -- (5,79) -- (5,63.1);
\draw (5,60.9) -- (5,7) -- (29,7) -- (29,12);
\draw[kcMove] (29,12) -- (29,16.9);
\draw[kcMove] (29,19.1) -- (29,20);
\draw (29,20) -- (29,29.9);
\draw (29,32.1) -- (29,46) -- (56,46) -- (56,42) -- (59.9,42);
\draw (62.1,42) -- (66,42) -- (66,58) -- (52.1,58);
\draw (49.9,58) -- (20,58) -- (20,60.9);
\draw (20,63.1) -- (20,69) -- (12,69) -- (12,14) -- (27,14);
\draw[kcMove] (27,14) -- (27.9,14);
\draw[kcMove] (30.1,14) -- (34,14) -- (34,18) -- (27,18);
\draw (27,18) -- (24,18) -- (24,29.9);
\draw (24,32.1) -- (24,53) -- (49.9,53);
\draw (52.1,53) -- (61,53) -- (61,35) -- (52.1,35);
\draw (49.9,35) -- (46,35) -- (46,8.1);
\draw (46,5.9) -- (46,0) -- (0,0) -- (0,62) -- (10.9,62);
\draw (13.1,62) -- (49.9,62);
\draw (52.1,62) -- (73,62) -- (73,31) -- (47.1,31);
\draw (44.9,31) -- (19,31) -- (19,22) -- (22.9,22);
\draw (25.1,22) -- (27.9,22);
\draw (30.1,22) -- (41,22) -- (41,7) -- (51,7) -- (51,29.9);
}\hfill%
\kcPanel{14}{\mathrm{F}_2}{(-1,-1) rectangle (74,80)}{%
\draw (51,32.1) -- (51,44.9);
\draw (51,47.1) -- (51,79) -- (5,79) -- (5,63.1);
\draw (5,60.9) -- (5,7) -- (29,7) -- (29,16.9);
\draw (29,19.1) -- (29,29.9);
\draw (29,32.1) -- (29,46) -- (56,46) -- (56,42) -- (59.9,42);
\draw (62.1,42) -- (66,42) -- (66,58) -- (52.1,58);
\draw (49.9,58) -- (20,58) -- (20,60);
\draw[kcMove] (20,60) -- (20,69) -- (12,69) -- (12,63.1);
\draw[kcMove] (12,60.9) -- (12,60);
\draw (12,60) -- (12,14) -- (27.9,14);
\draw (30.1,14) -- (34,14) -- (34,18) -- (24,18) -- (24,29.9);
\draw (24,32.1) -- (24,53) -- (49.9,53);
\draw (52.1,53) -- (61,53) -- (61,35) -- (52.1,35);
\draw (49.9,35) -- (46,35) -- (46,8.1);
\draw (46,5.9) -- (46,0) -- (0,0) -- (0,62) -- (10,62);
\draw[kcMove] (10,62) -- (18.9,62);
\draw[kcMove] (21.1,62) -- (22,62);
\draw (22,62) -- (49.9,62);
\draw (52.1,62) -- (73,62) -- (73,31) -- (47.1,31);
\draw (44.9,31) -- (19,31) -- (19,22) -- (22.9,22);
\draw (25.1,22) -- (27.9,22);
\draw (30.1,22) -- (41,22) -- (41,7) -- (51,7) -- (51,29.9);
}\par\vfill
\kcPanel{15}{\mathrm{P}}{(-1,-1) rectangle (74,80)}{%
\draw (25.1,26) -- (27.9,26);
\draw (30.1,26) -- (42,26) -- (42,10) -- (52,10) -- (52,29.9);
\draw (52,32.1) -- (52,44.9);
\draw (52,47.1) -- (52,79) -- (5,79) -- (5,63.1);
\draw (5,60.9) -- (5,7) -- (29,7) -- (29,16.9);
\draw (29,19.1) -- (29,29.9);
\draw (29,32.1) -- (29,46) -- (57,46) -- (57,42) -- (60.9,42);
\draw (63.1,42) -- (70,42) -- (70,58) -- (53.1,58);
\draw (50.9,58) -- (20,58) -- (20,69) -- (10,69) -- (10,63.1);
\draw (10,60.9) -- (10,14) -- (27.9,14);
\draw (30.1,14) -- (34,14) -- (34,18) -- (24,18) -- (24,29.9);
\draw (24,32.1) -- (24,53) -- (50.9,53);
\draw (53.1,53) -- (62,53) -- (62,35) -- (53.1,35);
\draw (50.9,35) -- (47,35) -- (47,11.1);
\draw (47,8.9) -- (47,0) -- (0,0) -- (0,62) -- (15,62);
\draw[kcMove] (15,62) -- (15,22) -- (22.9,22);
\draw[kcMove] (25.1,22) -- (27.9,22);
\draw[kcMove] (30.1,22) -- (38,22) -- (38,6) -- (45.9,6);
\draw[kcMove] (48.1,6) -- (58,6) -- (58,31);
\draw (58,31) -- (48.1,31);
\draw (45.9,31) -- (19,31) -- (19,26) -- (22.9,26);
}\hfill%
\kcPanel{16}{\mathrm{P}}{(-1,-1) rectangle (74,80)}{%
\draw (24,32.1) -- (24,53) -- (50.9,53);
\draw (53.1,53) -- (69,53) -- (69,35) -- (53.1,35);
\draw (50.9,35) -- (47,35) -- (47,13.1);
\draw (47,10.9) -- (47,0) -- (0,0) -- (0,62) -- (15,62) -- (15,22) -- (22.9,22);
\draw (25.1,22) -- (27.9,22);
\draw (30.1,22) -- (38,22) -- (38,8) -- (45.9,8);
\draw (48.1,8) -- (58,8) -- (58,31) -- (48.1,31);
\draw (45.9,31) -- (19,31) -- (19,26) -- (22.9,26);
\draw (25.1,26) -- (27.9,26);
\draw (30.1,26) -- (42,26) -- (42,12) -- (52,12) -- (52,29.9);
\draw (52,32.1) -- (52,44.9);
\draw (52,47.1) -- (52,79) -- (5,79) -- (5,63.1);
\draw (5,60.9) -- (5,12) -- (29,12) -- (29,16.9);
\draw (29,19.1) -- (29,29.9);
\draw (29,32.1) -- (29,46) -- (65,46);
\draw[kcMove] (65,46) -- (65,36.1);
\draw[kcMove] (65,33.9) -- (65,4) -- (48.1,4);
\draw[kcMove] (45.9,4) -- (34,4) -- (34,18);
\draw (34,18) -- (24,18) -- (24,29.9);
}\hfill%
\kcPanel{17}{\mathrm{P}}{(-1,-1) rectangle (74,80)}{%
\draw (24,32.1) -- (24,53) -- (50.9,53);
\draw (53.1,53) -- (69,53) -- (69,35) -- (53.1,35);
\draw (50.9,35) -- (47,35) -- (47,13.1);
\draw (47,10.9) -- (47,0) -- (0,0) -- (0,62) -- (15,62);
\draw[kcMove] (15,62) -- (50.9,62);
\draw[kcMove] (53.1,62) -- (73,62) -- (73,31) -- (66.1,31);
\draw[kcMove] (63.9,31) -- (58,31);
\draw (58,31) -- (48.1,31);
\draw (45.9,31) -- (19,31) -- (19,26) -- (22.9,26);
\draw (25.1,26) -- (27.9,26);
\draw (30.1,26) -- (42,26) -- (42,12) -- (52,12) -- (52,29.9);
\draw (52,32.1) -- (52,44.9);
\draw (52,47.1) -- (52,79) -- (5,79) -- (5,63.1);
\draw (5,60.9) -- (5,12) -- (29,12) -- (29,16.9);
\draw (29,19.1) -- (29,29.9);
\draw (29,32.1) -- (29,46) -- (65,46) -- (65,36.1);
\draw (65,33.9) -- (65,4) -- (48.1,4);
\draw (45.9,4) -- (34,4) -- (34,18) -- (24,18) -- (24,29.9);
}\par\vfill
\kcPanel{18}{\mathrm{F}_1}{(-1,-1) rectangle (74,80)}{%
\begin{scope}[yscale=.88764]
\draw[kcMove] (48.1,22) -- (55,22) -- (55,12);
\draw (55,12) -- (57,12) -- (57,29.9);
\draw (57,32.1) -- (57,44.9);
\draw (57,47.1) -- (57,79) -- (7,79) -- (7,63.1);
\draw (7,60.9) -- (7,12) -- (29,12) -- (29,17.9);
\draw (29,20.1) -- (29,29.9);
\draw (29,32.1) -- (29,46) -- (64,46) -- (64,36.1);
\draw (64,33.9) -- (64,5) -- (48.1,5);
\draw (45.9,5) -- (34,5) -- (34,19) -- (24,19) -- (24,29.9);
\draw (24,32.1) -- (24,53) -- (55.9,53);
\draw (58.1,53) -- (69,53) -- (69,35) -- (58.1,35);
\draw (55.9,35) -- (47,35) -- (47,19.1);
\draw (47,16.9) -- (47,0) -- (0,0) -- (0,62) -- (55.9,62);
\draw (58.1,62) -- (73,62) -- (73,31) -- (65.1,31);
\draw (62.9,31) -- (48.1,31);
\draw (45.9,31) -- (19,31) -- (19,26) -- (22.9,26);
\draw (25.1,26) -- (27.9,26);
\draw (30.1,26) -- (41,26) -- (41,12) -- (45,12);
\draw[kcMove] (45,12) -- (45.9,12);
\draw[kcMove] (48.1,12) -- (51,12) -- (51,18) -- (44,18) -- (44,22) -- (45.9,22);
\end{scope}
}\hfill%
\kcPanel{19}{\mathrm{P}}{(-1,-1) rectangle (74,80)}{%
\begin{scope}[yscale=.88764]
\draw (48.1,22) -- (55,22) -- (55,15) -- (57,15) -- (57,29.9);
\draw (57,32.1) -- (57,44.9);
\draw (57,47.1) -- (57,84) -- (9,84) -- (9,63.1);
\draw (9,60.9) -- (9,17) -- (29,17) -- (29,22.9);
\draw (29,25.1) -- (29,29.9);
\draw (29,32.1) -- (29,46) -- (64,46) -- (64,36.1);
\draw (64,33.9) -- (64,10) -- (48.1,10);
\draw (45.9,10) -- (34,10) -- (34,24) -- (24,24) -- (24,29.9);
\draw (24,32.1) -- (24,53) -- (55.9,53);
\draw (58.1,53) -- (69,53) -- (69,35) -- (58.1,35);
\draw (55.9,35) -- (47,35) -- (47,19.1);
\draw (47,16.9) -- (47,5) -- (6,5) -- (6,62) -- (55.9,62);
\draw (58.1,62) -- (73,62) -- (73,31) -- (65.1,31);
\draw (62.9,31) -- (48.1,31);
\draw (45.9,31) -- (19,31);
\draw[kcMove] (19,31) -- (17,31) -- (17,60.9);
\draw[kcMove] (17,63.1) -- (17,80) -- (10.1,80);
\draw[kcMove] (7.9,80) -- (0,80) -- (0,0) -- (51,0) -- (51,8.9);
\draw[kcMove] (51,11.1) -- (51,18);
\draw (51,18) -- (44,18) -- (44,22) -- (45.9,22);
\end{scope}
}\hfill%
\kcPanel{20}{\mathrm{F}_1}{(-1,-1) rectangle (74,80)}{%
\begin{scope}[yscale=.88764]
\draw[kcMove] (18.1,76) -- (33,76) -- (33,65);
\draw (33,65) -- (55.9,65);
\draw (58.1,65) -- (73,65) -- (73,31) -- (65.1,31);
\draw (62.9,31) -- (48.1,31);
\draw (45.9,31) -- (17,31) -- (17,70.9);
\draw (17,73.1) -- (17,80) -- (10.1,80);
\draw (7.9,80) -- (0,80) -- (0,0) -- (51,0) -- (51,8.9);
\draw (51,11.1) -- (51,18) -- (44,18) -- (44,22) -- (45.9,22);
\draw (48.1,22) -- (54,22) -- (54,15) -- (57,15) -- (57,29.9);
\draw (57,32.1) -- (57,44.9);
\draw (57,47.1) -- (57,84) -- (9,84) -- (9,63.1);
\draw (9,60.9) -- (9,17) -- (29,17) -- (29,22.9);
\draw (29,25.1) -- (29,29.9);
\draw (29,32.1) -- (29,46) -- (64,46) -- (64,36.1);
\draw (64,33.9) -- (64,10) -- (48.1,10);
\draw (45.9,10) -- (34,10) -- (34,24) -- (24,24) -- (24,29.9);
\draw (24,32.1) -- (24,53) -- (55.9,53);
\draw (58.1,53) -- (69,53) -- (69,35) -- (58.1,35);
\draw (55.9,35) -- (47,35) -- (47,19.1);
\draw (47,16.9) -- (47,5) -- (6,5) -- (6,62) -- (15,62);
\draw[kcMove] (15,62) -- (15.9,62);
\draw[kcMove] (18.1,62) -- (21,62) -- (21,72) -- (14,72) -- (14,76) -- (15.9,76);
\end{scope}
}\par\vfill
\kcPanel{21}{\mathrm{III}}{(-1,-1) rectangle (74,80)}{%
\begin{scope}[yscale=.88764]
\draw (9,60.9) -- (9,18) -- (29,18) -- (29,23.9);
\draw (29,26.1) -- (29,29.9);
\draw (29,32.1) -- (29,50) -- (64,50) -- (64,44.1);
\draw (64,41.9) -- (64,10) -- (48.1,10);
\draw (45.9,10) -- (34,10) -- (34,25) -- (25,25) -- (25,29.9);
\draw (25,32.1) -- (25,57) -- (55.9,57);
\draw (58.1,57) -- (69,57) -- (69,43) -- (58.1,43);
\draw (55.9,43) -- (47,43) -- (47,19.1);
\draw (47,16.9) -- (47,6) -- (6,6) -- (6,62) -- (15.9,62);
\draw (18.1,62) -- (21,62) -- (21,72) -- (14,72) -- (14,76) -- (15.9,76);
\draw (18.1,76) -- (33,76) -- (33,65) -- (55.9,65);
\draw (58.1,65) -- (73,65) -- (73,31) -- (65.1,31);
\draw (62.9,31) -- (48.1,31);
\draw (45.9,31) -- (17,31) -- (17,70.9);
\draw (17,73.1) -- (17,80) -- (10.1,80);
\draw (7.9,80) -- (0,80) -- (0,0) -- (52,0) -- (52,8.9);
\draw (52,11.1) -- (52,18) -- (41,18);
\draw[kcMove] (41,18) -- (41,29.9);
\draw[kcMove] (41,32.1) -- (41,38) -- (45.9,38);
\draw[kcMove] (48.1,38) -- (57,38);
\draw (57,38) -- (57,48.9);
\draw (57,51.1) -- (57,84) -- (9,84) -- (9,63.1);
\end{scope}
}\hfill%
\kcPanel{22}{\mathrm{F}_2}{(-1,-1) rectangle (74,80)}{%
\begin{scope}[yscale=.88764]
\draw (9,60.9) -- (9,18) -- (29,18) -- (29,23.9);
\draw (29,26.1) -- (29,29.9);
\draw (29,32.1) -- (29,50) -- (64,50) -- (64,44.1);
\draw (64,41.9) -- (64,10) -- (48.1,10);
\draw (45.9,10) -- (34,10) -- (34,25) -- (25,25) -- (25,29.9);
\draw (25,32.1) -- (25,57) -- (55.9,57);
\draw (58.1,57) -- (69,57) -- (69,43) -- (59,43);
\draw[kcMove] (59,43) -- (47,43) -- (47,39.1);
\draw[kcMove] (47,36.9) -- (47,36);
\draw (47,36) -- (47,19.1);
\draw (47,16.9) -- (47,6) -- (6,6) -- (6,62) -- (15.9,62);
\draw (18.1,62) -- (21,62) -- (21,72) -- (14,72) -- (14,76) -- (15.9,76);
\draw (18.1,76) -- (33,76) -- (33,65) -- (55.9,65);
\draw (58.1,65) -- (73,65) -- (73,31) -- (65.1,31);
\draw (62.9,31) -- (48.1,31);
\draw (45.9,31) -- (17,31) -- (17,70.9);
\draw (17,73.1) -- (17,80) -- (10.1,80);
\draw (7.9,80) -- (0,80) -- (0,0) -- (52,0) -- (52,8.9);
\draw (52,11.1) -- (52,18) -- (41,18) -- (41,29.9);
\draw (41,32.1) -- (41,38) -- (45,38);
\draw[kcMove] (45,38) -- (57,38) -- (57,41.9);
\draw[kcMove] (57,44.1) -- (57,45);
\draw (57,45) -- (57,48.9);
\draw (57,51.1) -- (57,84) -- (9,84) -- (9,63.1);
\end{scope}
}\hfill%
\kcPanel{23}{\mathrm{III}}{(-1,-1) rectangle (74,80)}{%
\begin{scope}[yscale=.88764]
\draw (9,60.9) -- (9,19) -- (29,19) -- (29,25.9);
\draw (29,28.1) -- (29,29.9);
\draw (29,32.1) -- (29,50) -- (60,50) -- (60,47.1);
\draw (60,44.9) -- (60,10) -- (49.1,10);
\draw (46.9,10) -- (34,10) -- (34,27) -- (25,27) -- (25,29.9);
\draw (25,32.1) -- (25,59) -- (55.9,59);
\draw (58.1,59) -- (69,59) -- (69,46) -- (48,46) -- (48,39.1);
\draw (48,36.9) -- (48,20.1);
\draw (48,17.9) -- (48,7) -- (6,7) -- (6,62) -- (15.9,62);
\draw (18.1,62) -- (21,62) -- (21,72) -- (14,72) -- (14,76) -- (15.9,76);
\draw (18.1,76) -- (33,76) -- (33,66) -- (55.9,66);
\draw (58.1,66) -- (73,66) -- (73,31) -- (61.1,31);
\draw (58.9,31) -- (49.1,31);
\draw (46.9,31) -- (17,31) -- (17,70.9);
\draw (17,73.1) -- (17,80) -- (10.1,80);
\draw (7.9,80) -- (0,80) -- (0,0) -- (52,0) -- (52,8.9);
\draw (52,11.1) -- (52,19) -- (41,19) -- (41,29.9);
\draw (41,32.1) -- (41,38) -- (58,38);
\draw[kcMove] (58,38) -- (58.9,38);
\draw[kcMove] (61.1,38) -- (64,38) -- (64,44.9);
\draw[kcMove] (64,47.1) -- (64,56) -- (57,56);
\draw (57,56) -- (57,84) -- (9,84) -- (9,63.1);
\end{scope}
}\par\vfill
\kcPanel{24}{\mathrm{P}}{(-1,-1) rectangle (74,80)}{%
\begin{scope}[yscale=.88764]
\draw (25,32.1) -- (25,59) -- (55.9,59);
\draw (58.1,59) -- (69,59) -- (69,46) -- (48,46) -- (48,43.1);
\draw (48,40.9) -- (48,39.1);
\draw (48,36.9) -- (48,25.1);
\draw (48,22.9) -- (48,18.1);
\draw (48,15.9) -- (48,7) -- (6,7) -- (6,62) -- (15.9,62);
\draw (18.1,62) -- (21,62) -- (21,72) -- (14,72) -- (14,76) -- (15.9,76);
\draw (18.1,76) -- (33,76) -- (33,66) -- (55.9,66);
\draw (58.1,66) -- (73,66) -- (73,31) -- (49.1,31);
\draw (46.9,31) -- (38.1,31);
\draw (35.9,31) -- (17,31) -- (17,70.9);
\draw (17,73.1) -- (17,80) -- (10.1,80);
\draw (7.9,80) -- (0,80) -- (0,0) -- (64,0) -- (64,24) -- (41,24) -- (41,29.9);
\draw (41,32.1) -- (41,38) -- (64,38) -- (64,44.9);
\draw (64,47.1) -- (64,56) -- (57,56) -- (57,84) -- (9,84) -- (9,63.1);
\draw (9,60.9) -- (9,19) -- (29,19) -- (29,25.9);
\draw (29,28.1) -- (29,29.9);
\draw (29,32.1) -- (29,50) -- (57,50) -- (57,47.1);
\draw (57,44.9) -- (57,42);
\draw[kcMove] (57,42) -- (37,42) -- (37,17) -- (52,17) -- (52,12);
\draw (52,12) -- (49.1,12);
\draw (46.9,12) -- (33,12) -- (33,27) -- (25,27) -- (25,29.9);
\end{scope}
}\hfill%
\kcPanel{25}{\mathrm{P}}{(-1,-1) rectangle (74,80)}{%
\begin{scope}[yscale=.88764]
\draw (7.9,80) -- (0,80) -- (0,0) -- (66,0) -- (66,27) -- (41,27) -- (41,29.9);
\draw (41,32.1) -- (41,38) -- (64,38) -- (64,44.9);
\draw (64,47.1) -- (64,56) -- (57,56) -- (57,84) -- (9,84) -- (9,67.1);
\draw (9,64.9) -- (9,63.1);
\draw (9,60.9) -- (9,20) -- (27,20) -- (27,25.9);
\draw (27,28.1) -- (27,50) -- (57,50) -- (57,47.1);
\draw (57,44.9) -- (57,42) -- (37,42) -- (37,22.1);
\draw (37,19.9) -- (37,17) -- (52,17) -- (52,13) -- (49.1,13);
\draw (46.9,13) -- (31,13) -- (31,27) -- (24,27) -- (24,59) -- (55.9,59);
\draw (58.1,59) -- (69,59) -- (69,46) -- (48,46) -- (48,43.1);
\draw (48,40.9) -- (48,39.1);
\draw (48,36.9) -- (48,28.1);
\draw (48,25.9) -- (48,22.1);
\draw (48,19.9) -- (48,18.1);
\draw (48,15.9) -- (48,9) -- (6,9) -- (6,62) -- (21,62) -- (21,72) -- (14,72) -- (14,76) -- (15.9,76);
\draw (18.1,76) -- (33,76) -- (33,66) -- (55.9,66);
\draw (58.1,66) -- (73,66) -- (73,31) -- (49.1,31);
\draw (46.9,31) -- (38.1,31);
\draw (35.9,31) -- (34,31);
\draw[kcMove] (34,31) -- (34,21) -- (59,21) -- (59,6) -- (3,6) -- (3,66) -- (17,66);
\draw (17,66) -- (17,70.9);
\draw (17,73.1) -- (17,80) -- (10.1,80);
\end{scope}
}\hfill%
\kcPanel{26}{\mathrm{F}_2}{(-1,-1) rectangle (74,80)}{%
\begin{scope}[yscale=.88764]
\draw (7.9,80) -- (0,80) -- (0,0) -- (66,0) -- (66,27) -- (41,27) -- (41,29.9);
\draw (41,32.1) -- (41,38) -- (64,38) -- (64,44.9);
\draw (64,47.1) -- (64,56) -- (57,56) -- (57,84) -- (9,84) -- (9,67.1);
\draw (9,64.9) -- (9,63.1);
\draw (9,60.9) -- (9,20) -- (27,20) -- (27,25.9);
\draw (27,28.1) -- (27,50) -- (57,50) -- (57,47.1);
\draw (57,44.9) -- (57,42) -- (37,42) -- (37,33);
\draw[kcMove] (37,33) -- (37,32.1);
\draw[kcMove] (37,29.9) -- (37,19);
\draw (37,19) -- (37,17) -- (52,17) -- (52,13) -- (49.1,13);
\draw (46.9,13) -- (31,13) -- (31,27) -- (24,27) -- (24,59) -- (55.9,59);
\draw (58.1,59) -- (69,59) -- (69,46) -- (48,46) -- (48,43.1);
\draw (48,40.9) -- (48,39.1);
\draw (48,36.9) -- (48,28.1);
\draw (48,25.9) -- (48,22.1);
\draw (48,19.9) -- (48,18.1);
\draw (48,15.9) -- (48,9) -- (6,9) -- (6,62) -- (21,62) -- (21,72) -- (14,72) -- (14,76) -- (15.9,76);
\draw (18.1,76) -- (33,76) -- (33,66) -- (55.9,66);
\draw (58.1,66) -- (73,66) -- (73,31) -- (49.1,31);
\draw (46.9,31) -- (39,31);
\draw[kcMove] (39,31) -- (34,31) -- (34,21) -- (35.9,21);
\draw[kcMove] (38.1,21) -- (39,21);
\draw (39,21) -- (59,21) -- (59,6) -- (3,6) -- (3,66) -- (17,66) -- (17,70.9);
\draw (17,73.1) -- (17,80) -- (10.1,80);
\end{scope}
}\par\vfill
\kcPanel{27}{\mathrm{P}}{(-1,-1) rectangle (74,80)}{%
\begin{scope}[yscale=.88764]
\draw (37.1,21) -- (58,21) -- (58,6) -- (4,6) -- (4,66) -- (18,66) -- (18,70.9);
\draw (18,73.1) -- (18,80) -- (10.1,80);
\draw (7.9,80) -- (0,80) -- (0,0) -- (70,0) -- (70,30) -- (40,30) -- (40,32.9);
\draw (40,35.1) -- (40,38) -- (64,38) -- (64,44.9);
\draw (64,47.1) -- (64,56) -- (57,56) -- (57,84) -- (9,84) -- (9,67.1);
\draw (9,64.9) -- (9,63.1);
\draw (9,60.9) -- (9,20) -- (27,20) -- (27,25.9);
\draw (27,28.1) -- (27,50) -- (57,50) -- (57,47.1);
\draw (57,44.9) -- (57,42) -- (36,42) -- (36,35.1);
\draw (36,32.9) -- (36,17) -- (52,17) -- (52,13) -- (49.1,13);
\draw (46.9,13) -- (31,13) -- (31,27) -- (24,27) -- (24,59) -- (55.9,59);
\draw (58.1,59) -- (69,59) -- (69,46) -- (48,46) -- (48,43.1);
\draw (48,40.9) -- (48,39.1);
\draw (48,36.9) -- (48,31.1);
\draw (48,28.9) -- (48,22.1);
\draw (48,19.9) -- (48,18.1);
\draw (48,15.9) -- (48,10) -- (6,10) -- (6,62) -- (22,62) -- (22,72) -- (16,72);
\draw[kcMove] (16,72) -- (10.1,72);
\draw[kcMove] (7.9,72) -- (2,72) -- (2,3) -- (61,3) -- (61,25) -- (49.1,25);
\draw[kcMove] (46.9,25) -- (44,25) -- (44,28.9);
\draw[kcMove] (44,31.1) -- (44,34);
\draw (44,34) -- (33,34) -- (33,21) -- (34.9,21);
\end{scope}
}\hfill%
\kcPanel{28}{\mathrm{P}}{(-1,-1) rectangle (74,80)}{%
\begin{scope}[yscale=.88764]
\draw (36,32.9) -- (36,17) -- (52,17) -- (52,13) -- (49.1,13);
\draw (46.9,13) -- (27,13) -- (27,28) -- (24,28) -- (24,59) -- (55.9,59);
\draw (58.1,59) -- (66,59) -- (66,49) -- (48,49) -- (48,43.1);
\draw (48,40.9) -- (48,39.1);
\draw (48,36.9) -- (48,31.1);
\draw (48,28.9) -- (48,22.1);
\draw (48,19.9) -- (48,18.1);
\draw (48,15.9) -- (48,10) -- (15,10) -- (15,62) -- (31,62) -- (31,72) -- (21.1,72);
\draw (18.9,72) -- (3,72) -- (3,3) -- (61,3) -- (61,25) -- (49.1,25);
\draw (46.9,25) -- (44,25) -- (44,28.9);
\draw (44,31.1) -- (44,34) -- (33,34) -- (33,21) -- (34.9,21);
\draw (37.1,21) -- (58,21) -- (58,6) -- (8,6) -- (8,66) -- (24,66) -- (24,70.9);
\draw (24,73.1) -- (24,80) -- (21.1,80);
\draw (18.9,80) -- (0,80) -- (0,0) -- (70,0) -- (70,30) -- (40,30) -- (40,32.9);
\draw (40,35.1) -- (40,38) -- (62,38) -- (62,47.9);
\draw (62,50.1) -- (62,56) -- (57,56) -- (57,84) -- (20,84) -- (20,69);
\draw[kcMove] (20,69) -- (11,69) -- (11,70.9);
\draw[kcMove] (11,73.1) -- (11,78.9);
\draw[kcMove] (11,81.1) -- (11,89) -- (73,89) -- (73,42) -- (63.1,42);
\draw[kcMove] (60.9,42) -- (59,42);
\draw (59,42) -- (36,42) -- (36,35.1);
\end{scope}
}\hfill%
\kcPanel{29}{\mathrm{P}}{(-1,-1) rectangle (74,80)}{%
\begin{scope}[yscale=.88764]
\draw (18.9,72) -- (6,72) -- (6,4) -- (60,4) -- (60,25) -- (49.1,25);
\draw (46.9,25) -- (44,25) -- (44,29.9);
\draw (44,32.1) -- (44,35) -- (33,35) -- (33,21) -- (34.9,21);
\draw (37.1,21) -- (55,21) -- (55,7) -- (9,7) -- (9,66) -- (24,66) -- (24,70.9);
\draw (24,73.1) -- (24,80) -- (21.1,80);
\draw (18.9,80) -- (0,80) -- (0,0) -- (70,0) -- (70,31) -- (40,31) -- (40,33.9);
\draw (40,36.1) -- (40,39) -- (62,39) -- (62,53.9);
\draw (62,56.1) -- (62,59) -- (57,59) -- (57,84) -- (20,84) -- (20,69) -- (12,69) -- (12,70.9);
\draw (12,73.1) -- (12,78.9);
\draw (12,81.1) -- (12,89) -- (73,89) -- (73,42) -- (63.1,42);
\draw (60.9,42) -- (36,42) -- (36,36.1);
\draw (36,33.9) -- (36,17) -- (52,17) -- (52,13) -- (49.1,13);
\draw (46.9,13) -- (26,13) -- (26,28) -- (23,28) -- (23,62) -- (55.9,62);
\draw (58.1,62) -- (66,62) -- (66,55) -- (55,55);
\draw[kcMove] (55,55) -- (55,46) -- (60.9,46);
\draw[kcMove] (63.1,46) -- (70,46) -- (70,87) -- (16,87) -- (16,81.1);
\draw[kcMove] (16,78.9) -- (16,76) -- (13.1,76);
\draw[kcMove] (10.9,76) -- (3,76) -- (3,2) -- (63,2) -- (63,29) -- (48,29);
\draw (48,29) -- (48,22.1);
\draw (48,19.9) -- (48,18.1);
\draw (48,15.9) -- (48,10) -- (16,10) -- (16,64) -- (31,64) -- (31,72) -- (21.1,72);
\end{scope}
}\par\vfill
\kcPanel{30}{\mathrm{P}}{(-1,-1) rectangle (74,80)}{%
\begin{scope}[yscale=.88764]
\draw (46.9,13) -- (26,13) -- (26,33) -- (23,33) -- (23,62) -- (55.9,62);
\draw (58.1,62) -- (66,62) -- (66,55) -- (55,55) -- (55,51) -- (60.9,51);
\draw (63.1,51) -- (73,51) -- (73,89) -- (16,89) -- (16,84.1);
\draw (16,81.9) -- (16,76) -- (13.1,76);
\draw (10.9,76) -- (4,76) -- (4,4) -- (63,4) -- (63,29) -- (48,29) -- (48,22.1);
\draw (48,19.9) -- (48,18.1);
\draw (48,15.9) -- (48,10) -- (16,10) -- (16,64) -- (31,64) -- (31,72) -- (21.1,72);
\draw (18.9,72) -- (7,72) -- (7,6) -- (59,6) -- (59,25) -- (49.1,25);
\draw (46.9,25) -- (43,25) -- (43,37.9);
\draw (43,40.1) -- (43,43) -- (32,43) -- (32,21) -- (34.9,21);
\draw (37.1,21) -- (55,21) -- (55,8) -- (10,8) -- (10,66) -- (24,66) -- (24,70.9);
\draw (24,73.1) -- (24,83) -- (21.1,83);
\draw (18.9,83) -- (0,83) -- (0,0) -- (70,0) -- (70,39) -- (39,39) -- (39,41.9);
\draw (39,44.1) -- (39,47) -- (62,47) -- (62,53.9);
\draw (62,56.1) -- (62,59) -- (57,59) -- (57,87) -- (20,87) -- (20,69) -- (12,69) -- (12,70.9);
\draw (12,73.1) -- (12,80);
\draw[kcMove] (12,80) -- (2,80) -- (2,2) -- (66,2) -- (66,32) -- (44.1,32);
\draw[kcMove] (41.9,32) -- (36,32);
\draw (36,32) -- (36,17) -- (52,17) -- (52,13) -- (49.1,13);
\end{scope}
}\hfill%
\kcPanel{31}{\mathrm{P}}{(-1,-1) rectangle (74,80)}{%
\begin{scope}[yscale=.88764]
\draw (43.9,25) -- (42,25) -- (42,34.9);
\draw (42,37.1) -- (42,38.9);
\draw (42,41.1) -- (42,44) -- (30,44) -- (30,21) -- (31.9,21);
\draw (34.1,21) -- (35.9,21);
\draw (38.1,21) -- (52,21) -- (52,10) -- (10,10) -- (10,64) -- (31,64) -- (31,83) -- (21.1,83);
\draw (18.9,83) -- (0,83) -- (0,0) -- (70,0) -- (70,40) -- (38,40) -- (38,42.9);
\draw (38,45.1) -- (38,48) -- (62,48) -- (62,53.9);
\draw (62,56.1) -- (62,59) -- (57,59) -- (57,87) -- (20,87) -- (20,80.1);
\draw (20,77.9) -- (20,66) -- (12,66) -- (12,67.9);
\draw (12,70.1) -- (12,77) -- (4,77) -- (4,4) -- (63,4) -- (63,32) -- (43.1,32);
\draw (40.9,32) -- (37,32) -- (37,17) -- (49,17) -- (49,12) -- (26,12) -- (26,39) -- (23,39) -- (23,62) -- (55.9,62);
\draw (58.1,62) -- (66,62) -- (66,55) -- (55,55) -- (55,51) -- (60.9,51);
\draw (63.1,51) -- (73,51) -- (73,89) -- (16,89) -- (16,84.1);
\draw (16,81.9) -- (16,80.1);
\draw (16,77.9) -- (16,73) -- (13.1,73);
\draw (10.9,73) -- (6,73) -- (6,6) -- (59,6) -- (59,29) -- (45,29) -- (45,22.1);
\draw (45,19.9) -- (45,18.1);
\draw (45,15.9) -- (45,14);
\draw[kcMove] (45,14) -- (33,14) -- (33,36) -- (66,36) -- (66,2) -- (2,2) -- (2,79) -- (24,79) -- (24,69);
\draw (24,69) -- (21.1,69);
\draw (18.9,69) -- (8,69) -- (8,8) -- (56,8) -- (56,25) -- (46.1,25);
\end{scope}
}\hfill%
\kcPanel{32}{\mathrm{F}_3}{(-1,-1) rectangle (74,80)}{%
\begin{scope}[yscale=.88764]
\draw (42,37.1) -- (42,38.9);
\draw (42,41.1) -- (42,44) -- (30,44) -- (30,21) -- (31.9,21);
\draw (34.1,21) -- (35.9,21);
\draw (38.1,21) -- (52,21) -- (52,10) -- (14,10) -- (14,64) -- (31,64) -- (31,83) -- (21.1,83);
\draw (18.9,83) -- (0,83) -- (0,0) -- (70,0) -- (70,40) -- (38,40) -- (38,42.9);
\draw (38,45.1) -- (38,48) -- (62,48) -- (62,53.9);
\draw (62,56.1) -- (62,59) -- (57,59) -- (57,87) -- (20,87) -- (20,69) -- (12,69) -- (12,76) -- (4,76) -- (4,4) -- (63,4) -- (63,32) -- (43.1,32);
\draw (40.9,32) -- (37,32) -- (37,17) -- (49,17) -- (49,12) -- (28,12) -- (28,39) -- (26,39) -- (26,62) -- (55.9,62);
\draw (58.1,62) -- (66,62) -- (66,55) -- (55,55) -- (55,51) -- (60.9,51);
\draw (63.1,51) -- (73,51) -- (73,89) -- (16,89) -- (16,84.1);
\draw (16,81.9) -- (16,80.1);
\draw (16,77.9) -- (16,72) -- (13.1,72);
\draw (10.9,72) -- (7,72) -- (7,6) -- (59,6) -- (59,29) -- (45,29) -- (45,22.1);
\draw (45,19.9) -- (45,18.1);
\draw (45,15.9) -- (45,14) -- (33,14) -- (33,36) -- (66,36) -- (66,2) -- (2,2) -- (2,79) -- (18,79);
\draw[kcMove] (18,79) -- (18.9,79);
\draw[kcMove] (21.1,79) -- (24,79) -- (24,66) -- (10,66) -- (10,8) -- (55,8) -- (55,25);
\draw (55,25) -- (46.1,25);
\draw (43.9,25) -- (42,25) -- (42,34.9);
\end{scope}
}\par\vfill
\kcPanel{33}{\mathrm{F}_3}{(-1,-1) rectangle (74,80)}{%
\begin{scope}[yscale=.88764]
\draw (40.9,32) -- (37,32) -- (37,17) -- (49,17) -- (49,12) -- (26,12) -- (26,39) -- (23,39) -- (23,60) -- (66,60) -- (66,58) -- (55,58) -- (55,51) -- (73,51) -- (73,89) -- (16,89) -- (16,84.1);
\draw (16,81.9) -- (16,80.1);
\draw (16,77.9) -- (16,72) -- (13.1,72);
\draw (10.9,72) -- (7,72) -- (7,6) -- (59,6) -- (59,29) -- (45,29) -- (45,22.1);
\draw (45,19.9) -- (45,18.1);
\draw (45,15.9) -- (45,14) -- (33,14) -- (33,36) -- (66,36) -- (66,2) -- (2,2) -- (2,79) -- (18.9,79);
\draw (21.1,79) -- (24,79) -- (24,66) -- (10,66) -- (10,8) -- (55,8) -- (55,25) -- (46.1,25);
\draw (43.9,25) -- (42,25) -- (42,34.9);
\draw (42,37.1) -- (42,38.9);
\draw (42,41.1) -- (42,44) -- (30,44) -- (30,21) -- (31.9,21);
\draw (34.1,21) -- (35.9,21);
\draw (38.1,21) -- (52,21) -- (52,10) -- (14,10) -- (14,63) -- (31,63) -- (31,83) -- (21.1,83);
\draw (18.9,83) -- (0,83) -- (0,0) -- (70,0) -- (70,40) -- (38,40) -- (38,42.9);
\draw (38,45.1) -- (38,48) -- (62,48) -- (62,49);
\draw[kcMove] (62,49) -- (62,49.9);
\draw[kcMove] (62,52.1) -- (62,55) -- (69,55) -- (69,87) -- (20,87);
\draw (20,87) -- (20,69) -- (12,69) -- (12,76) -- (4,76) -- (4,4) -- (63,4) -- (63,32) -- (43.1,32);
\end{scope}
}\hfill%
\kcPanel{34}{\mathrm{P}}{(-1,-1) rectangle (74,80)}{%
\begin{scope}[yscale=.88764]
\draw (10.9,72) -- (7,72) -- (7,7) -- (59,7) -- (59,28) -- (45,28) -- (45,21.1);
\draw (45,18.9) -- (45,17) -- (27,17) -- (27,44) -- (65,44) -- (65,41.1);
\draw (65,38.9) -- (65,2) -- (2,2) -- (2,79) -- (18.9,79);
\draw (21.1,79) -- (24,79) -- (24,66) -- (10,66) -- (10,10) -- (55,10) -- (55,24) -- (46.1,24);
\draw (43.9,24) -- (41,24) -- (41,38.9);
\draw (41,41.1) -- (41,42.9);
\draw (41,45.1) -- (41,46.9);
\draw (41,49.1) -- (41,52) -- (21,52) -- (21,20) -- (25.9,20);
\draw (28.1,20) -- (49,20) -- (49,14) -- (14,14) -- (14,62) -- (30,62) -- (30,83) -- (21.1,83);
\draw (18.9,83) -- (0,83) -- (0,0) -- (69,0) -- (69,38.9);
\draw (69,41.1) -- (69,48) -- (37,48) -- (37,50.9);
\draw (37,53.1) -- (37,56) -- (62,56) -- (62,59) -- (69,59) -- (69,87) -- (20,87) -- (20,69) -- (12,69) -- (12,76) -- (4,76) -- (4,4) -- (62,4) -- (62,31) -- (42.1,31);
\draw (39.9,31) -- (34,31);
\draw[kcMove] (34,31) -- (34,40) -- (73,40) -- (73,89) -- (16,89);
\draw (16,89) -- (16,84.1);
\draw (16,81.9) -- (16,80.1);
\draw (16,77.9) -- (16,72) -- (13.1,72);
\end{scope}
}\hfill%
\kcPanel{35}{\mathrm{P}}{(-1,-1) rectangle (74,80)}{%
\begin{scope}[yscale=.88764]
\draw (15,83.9) -- (15,82.1);
\draw (15,79.9) -- (15,78) -- (7,78) -- (7,7) -- (59,7) -- (59,28) -- (45,28) -- (45,21.1);
\draw (45,18.9) -- (45,17) -- (24,17) -- (24,51) -- (25.9,51);
\draw (28.1,51) -- (65,51) -- (65,41.1);
\draw (65,38.9) -- (65,3) -- (3,3) -- (3,81) -- (22,81) -- (22,74) -- (10,74) -- (10,10) -- (55,10) -- (55,24) -- (46.1,24);
\draw (43.9,24) -- (41,24) -- (41,29.9);
\draw (41,32.1) -- (41,38.9);
\draw (41,41.1) -- (41,49.9);
\draw (41,52.1) -- (41,56.9);
\draw (41,59.1) -- (41,62) -- (28.1,62);
\draw (25.9,62) -- (20,62) -- (20,20) -- (22.9,20);
\draw (25.1,20) -- (49,20) -- (49,14) -- (14,14) -- (14,69) -- (29,69) -- (29,85) -- (0,85) -- (0,0) -- (69,0) -- (69,38.9);
\draw (69,41.1) -- (69,58) -- (36,58) -- (36,60.9);
\draw (36,63.1) -- (36,66);
\draw[kcMove] (36,66) -- (27,66) -- (27,31) -- (48,31) -- (48,35);
\draw (48,35) -- (42.1,35);
\draw (39.9,35) -- (34,35) -- (34,40) -- (73,40) -- (73,89) -- (15,89) -- (15,86.1);
\end{scope}
}\par\vfill
\kcPanel{36}{\mathrm{F}_1}{(-1,-1) rectangle (74,80)}{%
\begin{scope}[yscale=.88764]
\draw[kcMove] (42.1,43) -- (52,43) -- (52,51);
\draw (52,51) -- (65,51) -- (65,40.1);
\draw (65,37.9) -- (65,3) -- (3,3) -- (3,81) -- (17,81) -- (17,74) -- (10,74) -- (10,10) -- (55,10) -- (55,24) -- (46.1,24);
\draw (43.9,24) -- (41,24) -- (41,29.9);
\draw (41,32.1) -- (41,37.9);
\draw (41,40.1) -- (41,45.9);
\draw (41,48.1) -- (41,56.9);
\draw (41,59.1) -- (41,62) -- (28.1,62);
\draw (25.9,62) -- (20,62) -- (20,20) -- (22.9,20);
\draw (25.1,20) -- (49,20) -- (49,14) -- (14,14) -- (14,69) -- (21,69) -- (21,85) -- (0,85) -- (0,0) -- (69,0) -- (69,37.9);
\draw (69,40.1) -- (69,58) -- (36,58) -- (36,60.9);
\draw (36,63.1) -- (36,66) -- (27,66) -- (27,31) -- (48,31) -- (48,35) -- (42.1,35);
\draw (39.9,35) -- (34,35) -- (34,39) -- (73,39) -- (73,89) -- (13,89) -- (13,86.1);
\draw (13,83.9) -- (13,82.1);
\draw (13,79.9) -- (13,78) -- (7,78) -- (7,7) -- (59,7) -- (59,28) -- (45,28) -- (45,21.1);
\draw (45,18.9) -- (45,17) -- (24,17) -- (24,51) -- (25.9,51);
\draw (28.1,51) -- (39,51);
\draw[kcMove] (39,51) -- (39.9,51);
\draw[kcMove] (42.1,51) -- (45,51) -- (45,47) -- (38,47) -- (38,43) -- (39.9,43);
\end{scope}
}\hfill%
\kcPanel{37}{\mathrm{F}_2}{(-1,-1) rectangle (74,80)}{%
\begin{scope}[yscale=.88764]
\draw (42.1,43) -- (52,43) -- (52,51) -- (65,51) -- (65,40.1);
\draw (65,37.9) -- (65,3) -- (3,3) -- (3,81) -- (17,81) -- (17,74) -- (10,74) -- (10,10) -- (55,10) -- (55,24) -- (46.1,24);
\draw (43.9,24) -- (41,24) -- (41,29.9);
\draw (41,32.1) -- (41,37.9);
\draw (41,40.1) -- (41,45.9);
\draw (41,48.1) -- (41,56.9);
\draw (41,59.1) -- (41,62) -- (28.1,62);
\draw (25.9,62) -- (20,62) -- (20,20) -- (22,20);
\draw[kcMove] (22,20) -- (43.9,20);
\draw[kcMove] (46.1,20) -- (47,20);
\draw (47,20) -- (49,20) -- (49,14) -- (14,14) -- (14,69) -- (21,69) -- (21,85) -- (0,85) -- (0,0) -- (69,0) -- (69,37.9);
\draw (69,40.1) -- (69,58) -- (36,58) -- (36,60.9);
\draw (36,63.1) -- (36,66) -- (27,66) -- (27,31) -- (48,31) -- (48,35) -- (42.1,35);
\draw (39.9,35) -- (34,35) -- (34,39) -- (73,39) -- (73,89) -- (13,89) -- (13,86.1);
\draw (13,83.9) -- (13,82.1);
\draw (13,79.9) -- (13,78) -- (7,78) -- (7,7) -- (59,7) -- (59,28) -- (45,28) -- (45,22);
\draw[kcMove] (45,22) -- (45,17) -- (24,17) -- (24,18.9);
\draw[kcMove] (24,21.1) -- (24,22);
\draw (24,22) -- (24,51) -- (25.9,51);
\draw (28.1,51) -- (39.9,51);
\draw (42.1,51) -- (45,51) -- (45,47) -- (38,47) -- (38,43) -- (39.9,43);
\end{scope}
}\hfill%
\kcPanel{38}{\mathrm{F}_3}{(-1,-1) rectangle (74,80)}{%
\begin{scope}[yscale=.88764]
\draw (13,83.9) -- (13,82.1);
\draw (13,79.9) -- (13,78) -- (7,78) -- (7,7) -- (59,7) -- (59,28) -- (45,28) -- (45,17) -- (24,17) -- (24,18.9);
\draw (24,21.1) -- (24,51) -- (25.9,51);
\draw (28.1,51) -- (39.9,51);
\draw (42.1,51) -- (45,51) -- (45,46) -- (34,46) -- (34,39) -- (39.9,39);
\draw (42.1,39) -- (52,39) -- (52,51) -- (65,51) -- (65,40.1);
\draw (65,37.9) -- (65,3) -- (3,3) -- (3,81) -- (17,81) -- (17,74) -- (10,74) -- (10,10) -- (53,10) -- (53,24) -- (46.1,24);
\draw (43.9,24) -- (41,24) -- (41,44.9);
\draw (41,47.1) -- (41,56.9);
\draw (41,59.1) -- (41,62) -- (28.1,62);
\draw (25.9,62) -- (20,62) -- (20,20) -- (43.9,20);
\draw (46.1,20) -- (49,20) -- (49,14) -- (14,14) -- (14,69) -- (21,69) -- (21,85) -- (0,85) -- (0,0) -- (69,0) -- (69,37.9);
\draw (69,40.1) -- (69,58) -- (36,58) -- (36,60.9);
\draw (36,63.1) -- (36,66) -- (27,66) -- (27,31) -- (39,31);
\draw[kcMove] (39,31) -- (39.9,31);
\draw[kcMove] (42.1,31) -- (58,31) -- (58,39);
\draw (58,39) -- (73,39) -- (73,89) -- (13,89) -- (13,86.1);
\end{scope}
}\par\vfill
\kcPanel{39}{\mathrm{P}}{(-1,-1) rectangle (74,80)}{%
\begin{scope}[yscale=.88764]
\draw (38.1,39) -- (51,39) -- (51,47) -- (65,47) -- (65,40.1);
\draw (65,37.9) -- (65,3) -- (3,3) -- (3,81) -- (17,81) -- (17,75) -- (10,75) -- (10,10) -- (53,10) -- (53,24) -- (44.1,24);
\draw (41.9,24) -- (37,24) -- (37,44.9);
\draw (37,47.1) -- (37,56.9);
\draw (37,59.1) -- (37,62) -- (28.1,62);
\draw (25.9,62) -- (20,62) -- (20,20) -- (41.9,20);
\draw (44.1,20) -- (47,20) -- (47,14) -- (13,14) -- (13,72) -- (20,72) -- (20,85) -- (0,85) -- (0,0) -- (69,0) -- (69,37.9);
\draw (69,40.1) -- (69,58) -- (32,58) -- (32,60.9);
\draw (32,63.1) -- (32,66) -- (27,66) -- (27,31) -- (35.9,31);
\draw (38.1,31) -- (58,31) -- (58,39) -- (73,39) -- (73,89) -- (13,89) -- (13,86.1);
\draw (13,83.9) -- (13,82.1);
\draw (13,79.9) -- (13,78) -- (6,78) -- (6,7) -- (59,7) -- (59,28) -- (43,28) -- (43,17);
\draw[kcMove] (43,17) -- (17,17) -- (17,69) -- (42,69) -- (42,59.1);
\draw[kcMove] (42,56.9) -- (42,46);
\draw (42,46) -- (34,46) -- (34,39) -- (35.9,39);
\end{scope}
}\hfill%
\kcPanel{40}{\mathrm{F}_1}{(-1,-1) rectangle (74,80)}{%
\begin{scope}[yscale=.88764]
\draw[kcMove] (40.9,50) -- (36,50) -- (36,58);
\draw (36,58) -- (28,58) -- (28,60.9);
\draw (28,63.1) -- (28,66) -- (24,66) -- (24,31) -- (30.9,31);
\draw (33.1,31) -- (58,31) -- (58,39) -- (73,39) -- (73,89) -- (13,89) -- (13,86.1);
\draw (13,83.9) -- (13,82.1);
\draw (13,79.9) -- (13,78) -- (6,78) -- (6,7) -- (59,7) -- (59,28) -- (43,28) -- (43,17) -- (17,17) -- (17,69) -- (42,69) -- (42,55.1);
\draw (42,52.9) -- (42,43) -- (29,43) -- (29,39) -- (30.9,39);
\draw (33.1,39) -- (51,39) -- (51,47) -- (65,47) -- (65,40.1);
\draw (65,37.9) -- (65,3) -- (3,3) -- (3,81) -- (17,81) -- (17,75) -- (10,75) -- (10,10) -- (53,10) -- (53,24) -- (44.1,24);
\draw (41.9,24) -- (32,24) -- (32,41.9);
\draw (32,44.1) -- (32,56.9);
\draw (32,59.1) -- (32,62) -- (25.1,62);
\draw (22.9,62) -- (20,62) -- (20,20) -- (41.9,20);
\draw (44.1,20) -- (47,20) -- (47,14) -- (13,14) -- (13,72) -- (20,72) -- (20,85) -- (0,85) -- (0,0) -- (69,0) -- (69,37.9);
\draw (69,40.1) -- (69,58) -- (44,58);
\draw[kcMove] (44,58) -- (43.1,58);
\draw[kcMove] (40.9,58) -- (39,58) -- (39,54) -- (46,54) -- (46,50) -- (43.1,50);
\end{scope}
}\hfill%
\kcPanel{41}{\mathrm{F}_1}{(-1,-1) rectangle (74,80)}{%
\begin{scope}[yscale=.88764]
\draw[kcMove] (60.1,27) -- (66,27) -- (66,39);
\draw (66,39) -- (73,39) -- (73,89) -- (13,89) -- (13,86.1);
\draw (13,83.9) -- (13,82.1);
\draw (13,79.9) -- (13,78) -- (6,78) -- (6,7) -- (53,7) -- (53,28) -- (43,28) -- (43,17) -- (17,17) -- (17,69) -- (42,69) -- (42,55.1);
\draw (42,52.9) -- (42,43) -- (29,43) -- (29,39) -- (30.9,39);
\draw (33.1,39) -- (46,39) -- (46,46) -- (59,46) -- (59,34.1);
\draw (59,31.9) -- (59,3) -- (3,3) -- (3,81) -- (17,81) -- (17,75) -- (10,75) -- (10,10) -- (50,10) -- (50,24) -- (44.1,24);
\draw (41.9,24) -- (32,24) -- (32,41.9);
\draw (32,44.1) -- (32,56.9);
\draw (32,59.1) -- (32,62) -- (25.1,62);
\draw (22.9,62) -- (20,62) -- (20,20) -- (41.9,20);
\draw (44.1,20) -- (47,20) -- (47,14) -- (13,14) -- (13,72) -- (20,72) -- (20,85) -- (0,85) -- (0,0) -- (69,0) -- (69,37.9);
\draw (69,40.1) -- (69,58) -- (43.1,58);
\draw (40.9,58) -- (39,58) -- (39,54) -- (46,54) -- (46,50) -- (43.1,50);
\draw (40.9,50) -- (36,50) -- (36,58) -- (28,58) -- (28,60.9);
\draw (28,63.1) -- (28,66) -- (24,66) -- (24,31) -- (30.9,31);
\draw (33.1,31) -- (53,31) -- (53,39) -- (57,39);
\draw[kcMove] (57,39) -- (57.9,39);
\draw[kcMove] (60.1,39) -- (63,39) -- (63,33) -- (56,33) -- (56,27) -- (57.9,27);
\end{scope}
}\par\vfill
\kcPanel{42}{\mathrm{P}}{(-1,-1) rectangle (74,80)}{%
\begin{scope}[yscale=.88764]
\draw (33.1,39) -- (45,39) -- (45,46) -- (55,46) -- (55,36.1);
\draw (55,33.9) -- (55,32.1);
\draw (55,29.9) -- (55,3) -- (3,3) -- (3,81) -- (17,81) -- (17,75) -- (10,75) -- (10,10) -- (47,10) -- (47,21) -- (32,21) -- (32,41.9);
\draw (32,44.1) -- (32,56.9);
\draw (32,59.1) -- (32,62) -- (25.1,62);
\draw (22.9,62) -- (20,62) -- (20,17) -- (39,17) -- (39,14) -- (13,14) -- (13,71) -- (20,71) -- (20,85) -- (0,85) -- (0,0) -- (69,0) -- (69,37.9);
\draw (69,40.1) -- (69,66) -- (38,66) -- (38,54) -- (45,54) -- (45,50) -- (42.1,50);
\draw (39.9,50) -- (36,50) -- (36,58) -- (28,58) -- (28,60.9);
\draw (28,63.1) -- (28,69) -- (24,69) -- (24,25) -- (30.9,25);
\draw (33.1,25) -- (48,25) -- (48,39) -- (53.9,39);
\draw (56.1,39) -- (57.9,39);
\draw (60.1,39) -- (63,39) -- (63,31) -- (52,31) -- (52,27) -- (53.9,27);
\draw (56.1,27) -- (66,27) -- (66,39) -- (73,39) -- (73,89) -- (13,89) -- (13,86.1);
\draw (13,83.9) -- (13,82.1);
\draw (13,79.9) -- (13,79);
\draw[kcMove] (13,79) -- (13,78) -- (6,78) -- (6,7) -- (50,7) -- (50,35) -- (59,35) -- (59,59) -- (41,59);
\draw (41,59) -- (41,55.1);
\draw (41,52.9) -- (41,43) -- (29,43) -- (29,39) -- (30.9,39);
\end{scope}
}\hfill%
\kcPanel{43}{\mathrm{P}}{(-1,-1) rectangle (74,80)}{%
\begin{scope}[yscale=.88764]
\draw (22.9,62) -- (17,62) -- (17,17) -- (39,17) -- (39,13) -- (10,13) -- (10,71) -- (17,71) -- (17,85) -- (0,85) -- (0,0) -- (69,0) -- (69,37.9);
\draw (69,40.1) -- (69,66) -- (38,66) -- (38,54) -- (46,54) -- (46,50) -- (42.1,50);
\draw (39.9,50) -- (36,50) -- (36,58) -- (28,58) -- (28,60.9);
\draw (28,63.1) -- (28,71) -- (24,71) -- (24,25) -- (47,25) -- (47,39) -- (52.9,39);
\draw (55.1,39) -- (56.9,39);
\draw (59.1,39) -- (62,39) -- (62,29) -- (51,29) -- (51,21) -- (66,21) -- (66,39) -- (73,39) -- (73,89) -- (10,89) -- (10,86.1);
\draw (10,83.9) -- (10,78) -- (3,78) -- (3,7) -- (49,7) -- (49,35) -- (58,35) -- (58,44.9);
\draw (58,47.1) -- (58,59) -- (41,59) -- (41,55.1);
\draw (41,52.9) -- (41,43) -- (29,43) -- (29,36) -- (45,36) -- (45,43) -- (54,43) -- (54,36.1);
\draw (54,33.9) -- (54,30.1);
\draw (54,27.9) -- (54,25);
\draw[kcMove] (54,25) -- (64,25) -- (64,46) -- (43,46) -- (43,40) -- (32,40);
\draw (32,40) -- (32,41.9);
\draw (32,44.1) -- (32,56.9);
\draw (32,59.1) -- (32,62) -- (25.1,62);
\end{scope}
}\hfill%
\kcPanel{44}{\mathrm{P}}{(-1,-1) rectangle (74,80)}{%
\begin{scope}[yscale=.88764]
\draw (32,59.1) -- (32,62) -- (25.1,62);
\draw (22.9,62) -- (19.1,62);
\draw (16.9,62) -- (14,62) -- (14,15) -- (39,15) -- (39,12) -- (7,12) -- (7,71) -- (14,71) -- (14,85) -- (0,85) -- (0,0) -- (69,0) -- (69,37.9);
\draw (69,40.1) -- (69,66) -- (41,66) -- (41,54) -- (50,54) -- (50,49) -- (36,49) -- (36,58) -- (28,58) -- (28,60.9);
\draw (28,63.1) -- (28,71) -- (24,71) -- (24,25) -- (43,25) -- (43,39) -- (56.9,39);
\draw (59.1,39) -- (62,39) -- (62,28) -- (51,28) -- (51,21) -- (66,21) -- (66,39) -- (73,39) -- (73,89) -- (7,89) -- (7,86.1);
\draw (7,83.9) -- (7,78) -- (3,78) -- (3,7) -- (49,7) -- (49,32) -- (58,32) -- (58,44.9);
\draw (58,47.1) -- (58,59) -- (44,59) -- (44,55.1);
\draw (44,52.9) -- (44,51);
\draw[kcMove] (44,51) -- (38,51) -- (38,78) -- (18,78) -- (18,18) -- (46,18) -- (46,36) -- (54,36);
\draw (54,36) -- (54,33.1);
\draw (54,30.9) -- (54,29.1);
\draw (54,26.9) -- (54,25) -- (64,25) -- (64,46) -- (40,46) -- (40,40) -- (32,40) -- (32,56.9);
\end{scope}
}\par\vfill
\kcPanel{45}{\mathrm{P}}{(-1,-1) rectangle (74,80)}{%
\begin{scope}[yscale=.88764]
\draw (54,30.9) -- (54,29.1);
\draw (54,26.9) -- (54,25) -- (64,25) -- (64,47) -- (40,47) -- (40,45) -- (34,45) -- (34,56.9);
\draw (34,59.1) -- (34,62) -- (27.1,62);
\draw (24.9,62) -- (19.1,62);
\draw (16.9,62) -- (14,62) -- (14,15) -- (39,15) -- (39,12) -- (7,12) -- (7,71) -- (14,71) -- (14,85) -- (0,85) -- (0,0) -- (69,0) -- (69,37.9);
\draw (69,40.1) -- (69,66) -- (45,66) -- (45,54) -- (50,54) -- (50,50) -- (38,50) -- (38,58) -- (30,58) -- (30,60.9);
\draw (30,63.1) -- (30,71) -- (26,71) -- (26,25) -- (43,25) -- (43,39) -- (56.9,39);
\draw (59.1,39) -- (62,39) -- (62,28) -- (51,28) -- (51,21) -- (66,21) -- (66,39) -- (73,39) -- (73,89) -- (7,89) -- (7,86.1);
\draw (7,83.9) -- (7,78) -- (3,78) -- (3,7) -- (49,7) -- (49,32) -- (58,32) -- (58,43);
\draw[kcMove] (58,43) -- (27.1,43);
\draw[kcMove] (24.9,43) -- (22,43) -- (22,60.9);
\draw[kcMove] (22,63.1) -- (22,66) -- (18,66);
\draw (18,66) -- (18,18) -- (46,18) -- (46,36) -- (54,36) -- (54,33.1);
\end{scope}
}\hfill%
\kcPanel{46}{\mathrm{P}}{(-1,-1) rectangle (74,80)}{%
\begin{scope}[yscale=.88764]
\draw (69,40.1) -- (69,62) -- (45,62) -- (45,54) -- (50,54) -- (50,50) -- (38,50) -- (38,57) -- (32,57) -- (32,60.9);
\draw (32,63.1) -- (32,71) -- (28,71) -- (28,24) -- (43,24) -- (43,39) -- (56.9,39);
\draw (59.1,39) -- (62,39) -- (62,27) -- (55,27) -- (55,20) -- (66,20) -- (66,39) -- (73,39) -- (73,89) -- (5,89) -- (5,86.1);
\draw (5,83.9) -- (5,78) -- (2,78) -- (2,7) -- (49,7) -- (49,34) -- (58,34) -- (58,43) -- (29.1,43);
\draw (26.9,43) -- (24,43) -- (24,60.9);
\draw (24,63.1) -- (24,66) -- (20,66) -- (20,55);
\draw[kcMove] (20,55) -- (11,55) -- (11,60.9);
\draw[kcMove] (11,63.1) -- (11,78) -- (36,78) -- (36,62);
\draw (36,62) -- (29.1,62);
\draw (26.9,62) -- (21.1,62);
\draw (18.9,62) -- (8,62) -- (8,15) -- (39,15) -- (39,12) -- (5,12) -- (5,71) -- (9,71) -- (9,85) -- (0,85) -- (0,0) -- (69,0) -- (69,37.9);
\end{scope}
}\hfill%
\kcPanel{47}{\mathrm{F}_3}{(-1,-1) rectangle (74,80)}{%
\begin{scope}[yscale=.88764]
\draw (69,40.1) -- (69,55) -- (45,55) -- (45,51) -- (50,51) -- (50,48) -- (38,48) -- (38,55) -- (33,55) -- (33,60.9);
\draw (33,63.1) -- (33,71) -- (28,71) -- (28,24) -- (43,24) -- (43,39) -- (56.9,39);
\draw (59.1,39) -- (62,39) -- (62,27) -- (55,27) -- (55,20) -- (66,20) -- (66,39) -- (73,39) -- (73,89) -- (6,89) -- (6,86.1);
\draw (6,83.9) -- (6,78) -- (3,78) -- (3,7) -- (49,7) -- (49,34) -- (58,34) -- (58,43) -- (29.1,43);
\draw (26.9,43) -- (24,43) -- (24,66) -- (17,66) -- (17,55) -- (13,55) -- (13,78) -- (39,78) -- (39,62) -- (29.1,62);
\draw (26.9,62) -- (26,62);
\draw[kcMove] (26,62) -- (25.1,62);
\draw[kcMove] (22.9,62) -- (21,62) -- (21,48) -- (10,48) -- (10,85);
\draw (10,85) -- (0,85) -- (0,0) -- (69,0) -- (69,37.9);
\end{scope}
}\par\vfill
\kcPanel{48}{\mathrm{P}}{(-1,-1) rectangle (74,80)}{%
\begin{scope}[yscale=.88764]
\draw (69,40.1) -- (69,53) -- (45,53) -- (45,50) -- (50,50) -- (50,47) -- (38,47) -- (38,53) -- (34,53) -- (34,63.9);
\draw (34,66.1) -- (34,71) -- (28,71) -- (28,24) -- (43,24) -- (43,39) -- (56.9,39);
\draw (59.1,39) -- (62,39) -- (62,27) -- (55,27) -- (55,20) -- (66,20) -- (66,39) -- (73,39) -- (73,89) -- (6,89) -- (6,86.1);
\draw (6,83.9) -- (6,78) -- (3,78) -- (3,7) -- (49,7) -- (49,34) -- (58,34) -- (58,43) -- (29.1,43);
\draw (26.9,43) -- (24,43) -- (24,66) -- (17,66) -- (17,55) -- (13,55) -- (13,78) -- (39,78) -- (39,65) -- (31,65);
\draw[kcMove] (31,65) -- (31,56) -- (32.9,56);
\draw[kcMove] (35.1,56) -- (51,56) -- (51,85) -- (10,85);
\draw (10,85) -- (0,85) -- (0,0) -- (69,0) -- (69,37.9);
\end{scope}
}\hfill%
\kcPanel{49}{\mathrm{F}_4}{(-1,-1) rectangle (74,80)}{%
\begin{scope}[yscale=.88764]
\draw (6,83.9) -- (6,78) -- (3,78) -- (3,7) -- (49,7) -- (49,34) -- (58,34) -- (58,43) -- (24,43) -- (24,66) -- (17,66) -- (17,55) -- (12,55) -- (12,73) -- (39,73) -- (39,63) -- (31,63) -- (31,56) -- (51,56) -- (51,85) -- (0,85) -- (0,0) -- (69,0) -- (69,37.9);
\draw (69,40.1) -- (69,51);
\draw[kcMove] (69,51) -- (66,51) -- (66,39);
\draw (66,39) -- (73,39) -- (73,89) -- (6,89) -- (6,86.1);
\end{scope}
}\hfill%
\kcPanel{50}{\mathrm{I}}{(-1,-1) rectangle (74,80)}{%
\begin{scope}[yscale=.88764]
\draw (6,83.9) -- (6,78) -- (3,78) -- (3,7) -- (49,7) -- (49,34) -- (58,34) -- (58,43) -- (24,43) -- (24,66) -- (17,66) -- (17,55) -- (12,55) -- (12,73) -- (39,73) -- (39,63) -- (31,63) -- (31,56) -- (51,56) -- (51,85) -- (0,85) -- (0,0) -- (73,0);
\draw[kcMove] (73,89) -- (73,0);
\draw (73,89) -- (6,89) -- (6,86);
\end{scope}
}\par\vfill
\kcPanel{51}{\mathrm{I}}{(-1,-1) rectangle (74,80)}{%
\begin{scope}[yscale=.88764]
\draw (0,0) -- (74,0) -- (74,80);
\draw[kcMove] (0,0) -- (0,80) -- (74,80);
\end{scope}
}
\par\endgroup

The diagram $D_{51}$ is a simple closed curve without crossings and hence represents the unknot. The sequence contains five transformations of type $\mathrm{F}_1$, seven of type $\mathrm{F}_2$, six of type $\mathrm{F}_3$ and one of type $\mathrm{F}_4$. The remaining thirty-two transformations consist of twenty-seven pass isotopies, two Reidemeister moves of type~I and three Reidemeister moves of type~III. By \Cref{lem:four-move-variants}, each of the nineteen transformations of type $\mathrm{F}_r$ can be realized by a single $4$-move together with Reidemeister moves. Since all remaining transformations preserve the ambient isotopy class of the knot, we conclude that
\[
C_{2,1}(4_1)\sim_4 U
\qquad\text{and}\qquad
u_4\bigl(C_{2,1}(4_1)\bigr)
\leq 5+7+6+1=19.
\]
\end{proof}

The amphichirality of the figure-eight knot, together
with the effect of a $4$-move on the cabling parameter,
allows us to extend \Cref{main} to an infinite family
of cable knots.

\begin{corollary}
\label{cor:odd-cables}
For every odd integer $q$, the cable knot
$C_{2,q}(4_1)$ is $4$-move equivalent to the unknot.
Moreover,
\[
u_4\bigl(C_{2,q}(4_1)\bigr)
\leq 19+\left\lfloor\frac{|q|+1}{4}\right\rfloor.
\]
\end{corollary}

\begin{proof}
Since the standard diagram of the figure-eight knot has writhe zero, its blackboard framing agrees with the preferred framing. Thus, using the braid blocks $A$ and $B$ defined in \Cref{sec:initial-diagram}, we have
\[
C_{2,q}(4_1)
\cong \widehat{(AB)^2\sigma_1^q}.
\]
A single $4$-move in the final two-strand twist
region, followed by Reidemeister moves of type~II
when necessary, changes the exponent $q$ by
$\pm4$.

Since $q$ is odd, there exist unique integers
$k\in\mathbb{Z}$ and $\varepsilon\in\{-1,1\}$
such that $q=4k+\varepsilon$. Consequently,
$|k|$ successive $4$-moves yield
\[
C_{2,q}(4_1)
\sim_4 C_{2,\varepsilon}(4_1).
\]

Let $\overline{K}$ denote the mirror image of a
knot $K$. Since reflection reverses the sign of
the cabling parameter relative to the preferred
longitude, we have
\[
\overline{C_{2,1}(4_1)}
\cong C_{2,-1}(\overline{4_1})
\cong C_{2,-1}(4_1),
\]
where the second equivalence follows from the
amphichirality of the figure-eight knot.

Mirroring a $4$-move unknotting sequence preserves
the number of $4$-moves. Hence, by \Cref{main},
\[
u_4\bigl(C_{2,-1}(4_1)\bigr)
=
u_4\bigl(C_{2,1}(4_1)\bigr)
\leq 19.
\]
Since $|q|=4|k|\pm1$, we have $|k|=\lfloor (|q|+1)/4\rfloor$. It follows that
\[
\begin{aligned}
u_4\bigl(C_{2,q}(4_1)\bigr)
&\leq |k|+u_4\bigl(C_{2,\varepsilon}(4_1)\bigr)\\
&\leq 19+\left\lfloor\frac{|q|+1}{4}\right\rfloor,
\end{aligned}
\]
as required.
\end{proof}

\begin{remark}
The construction in \Cref{main} establishes an upper bound for the $4$-move unknotting number of $C_{2,1}(4_1)$. It would be interesting to determine whether this bound can be improved and, more generally, to determine the exact value of $u_4(C_{2,q}(4_1))$ for odd integers $q$.
\end{remark}

\section*{Tool Use} 
During the preparation of this manuscript, the author used AI for language-related assistance, primarily to identify and correct grammatical errors and to improve the clarity and readability of the mathematical exposition. The author take full responsibility for the content, accuracy, and integrity of the manuscript and remain fully responsible for all parts of it.

\bibliographystyle{unsrt}
\bibliography{References}

@article{Askitas1999Note,
  author  = {Askitas, Nikolaos A.},
  title   = {A Note on {4}-Equivalence},
  journal = {Journal of Knot Theory and Its Ramifications},
  volume  = {8},
  number  = {3},
  pages   = {261--263},
  year    = {1999},
  doi     = {10.1142/S0218216599000171}
}

@article{Askitas1999Tangles,
  author  = {Askitas, Nikolaos A.},
  title   = {On {4}-Equivalent Tangles},
  journal = {Kobe Journal of Mathematics},
  volume  = {16},
  number  = {1},
  pages   = {87--91},
  year    = {1999},
  doi     = {10.24546/E0003679},
  url     = {https://hdl.handle.net/20.500.14094/E0003679}
}

@incollection{Przytycki2002Skein,
  author    = {Przytycki, Jozef H.},
  title     = {Skein Module Deformations of Elementary Moves on Links},
  booktitle = {Invariants of Knots and 3-Manifolds},
  series    = {Geometry \& Topology Monographs},
  volume    = {4},
  pages     = {313--335},
  year      = {2002},
  note      = {Proceedings of the conference Invariants of Knots and 3-Manifolds, Kyoto, 2001},
  url       = {https://www.maths.tcd.ie/EMIS/journals/UW/gt/GTMon4/paper21.abs.html}
}

@article{DabkowskiSahi2007,
  author  = {Dabkowski, Mieczyslaw K. and Sahi, Ramesh K.},
  title   = {New Invariant of {4}-Moves},
  journal = {Journal of Knot Theory and Its Ramifications},
  volume  = {16},
  number  = {10},
  pages   = {1261--1282},
  year    = {2007},
  doi     = {10.1142/S0218216507005798}
}

@article{DabkowskiEtAl2011,
  author  = {Dabkowski, Mieczyslaw K. and Jablan, Slavik and Khan, N. A. and Sahi, Ramesh K.},
  title   = {On {4}-Move Equivalence Classes of Knots and Links of Two Components},
  journal = {Journal of Knot Theory and Its Ramifications},
  volume  = {20},
  number  = {1},
  pages   = {47--90},
  year    = {2011}
}

@article{BrittenhamHermillerTodd2013,
  author  = {Brittenham, Mark and Hermiller, Susan and Todd, Robert},
  title   = {{4}-Moves and the Dabkowski--Sahi Invariant for Knots},
  journal = {Journal of Knot Theory and Its Ramifications},
  volume  = {22},
  number  = {11},
  pages   = {1350069},
  year    = {2013},
  doi     = {10.1142/S0218216513500697}
}

@article{Przytycki2016,
  author  = {Przytycki, Jozef H.},
  title   = {On Slavik Jablan's Work on {4}-Moves},
  journal = {Journal of Knot Theory and Its Ramifications},
  volume  = {25},
  number  = {9},
  pages   = {1641014},
  year    = {2016},
  doi     = {10.1142/S0218216516410145},
  eprint  = {1512.09162},
  archivePrefix = {arXiv},
  primaryClass  = {math.GT}
}

@article{Askitas2026,
  author        = {Askitas, Nikos},
  title         = {The {4}-Move Kills the Alexander Polynomial},
  year          = {2026},
  eprint        = {2606.24268},
  archivePrefix = {arXiv},
  primaryClass  = {math.GT},
  url           = {https://arxiv.org/abs/2606.24268},
  note          = {Preprint, submitted 23 June 2026}
}

@article{bakshi2025,
      title={The Montesinos-Nakanishi 3-move conjecture for links up to 20 crossings}, 
      author={Rhea Palak Bakshi and Benjamin A. Burton and Huizheng Guo and Dionne Ibarra and Gabriel Montoya-Vega and Sujoy Mukherjee and Józef H. Przytycki},
      year={2025},
      eprint={2502.17711},
      archivePrefix={arXiv},
      primaryClass={math.GT},
      url={https://arxiv.org/abs/2502.17711}, 
}

@article{Ali2023Gordian,
  author  = {Ali, Danish and Yang, Zhiqing and Hussain, Abid and Ali, M.},
  title   = {The {G}ordian complexes of knots given by {$4$}-move},
  journal = {Journal of Knot Theory and Its Ramifications},
  volume  = {32},
  number  = {05},
  pages   = {2350034},
  year    = {2023},
  doi     = {10.1142/S0218216523500347}
}

@article{Ali2023Hmove,
  author  = {Ali, Danish and Yang, Zhiqing and Hussain, Abid and Sheikh, Mohd Ibrahim},
  title   = {The {$H(n)$}-move is an unknotting operation for virtual and welded links},
  journal = {Journal of Knot Theory and Its Ramifications},
  volume  = {32},
  number  = {09},
  pages   = {2350061},
  year    = {2023},
  doi     = {10.1142/S021821652350061X}
}

@article{Ali2025Diagonal,
  author  = {Ali, Danish and Yang, Zhiqing and Sheikh, Mohd Ibrahim and Batool, Sidra},
  title   = {A new unknotting operation for classical and welded knots},
  journal = {Bolet{\'i}n de la Sociedad Matem{\'a}tica Mexicana},
  volume  = {31},
  number  = {3},
  pages   = {134},
  year    = {2025},
  doi     = {10.1007/s40590-025-00815-8}
}

\end{document}